\documentclass[11pt]{article}
\usepackage[T1]{fontenc}
\ifdefined\XeTeXversion\else
  \usepackage[utf8]{inputenc}
\fi
\usepackage{lmodern}
\usepackage[margin=1in]{geometry}
\usepackage{amsmath,amssymb,amsthm,mathtools, times, color}
\usepackage{microtype}
\numberwithin{equation}{section}
\usepackage[colorlinks,linkcolor=blue,anchorcolor=blue,citecolor=blue,breaklinks=true]{hyperref}
\newcommand{\beq}{\begin{equation}}
\newcommand{\eeq}{\end{equation}}
\newcommand{\beqn}{\begin{eqnarray}}
\newcommand{\eeqn}{\end{eqnarray}}

\newtheorem{theorem}{Theorem}[section]
\newtheorem{proposition}[theorem]{Proposition}
\newtheorem{lemma}[theorem]{Lemma}
\newtheorem{auxlemma}{Lemma}[subsection]
\newtheorem{corollary}[theorem]{Corollary}
\theoremstyle{definition}

\DeclareMathOperator{\Ric}{Ric}
\DeclareMathOperator{\Rm}{Rm}
\DeclareMathOperator{\tr}{tr}

\DeclareMathOperator{\diam}{diam}

\hypersetup{urlcolor=blue,
  pdftitle={Long-time existence of the Calabi flow on compact K\"ahler surfaces}}
\IfFileExists{rm-lmbx10.tfm}{}{\DeclareMathAlphabet{\mathbf}{OT1}{cmr}{bx}{n}}
\newcommand{\doi}[1]{\href{https://doi.org/#1}{\nolinkurl{doi:#1}}}
\newcommand{\arx}[1]{\href{https://arxiv.org/abs/#1}{\nolinkurl{arXiv:#1}}}

\newcommand{\Aut}{\operatorname{Aut}}
\newcommand{\DF}{\operatorname{DF}}
\newcommand{\GL}{\operatorname{GL}}

\title{Long-time existence of the Calabi flow\\
on compact K\"ahler surfaces}
\author{Xiuxiong Chen, \quad Haozhao Li\footnote{Supported by NSFC grant  No. 12471058 and a research fund from  University of Science and Technology of China.}, \quad Bing Wang\footnote{Supported by NSFC grant No. 12431003 and a research fund from University of Science and Technology of China.} \quad and \quad Kai Zheng
\footnote{Supported by NSFC grant No. 12571091.}}

\date{}
\begin{document}
\maketitle
\vspace{-1.8em}

\begin{abstract}
We prove that on every compact K\"ahler surface the Calabi flow
starting from an arbitrary smooth K\"ahler metric has a unique smooth
solution for all time. This settles the long-time existence
conjecture of the first author in complex dimension two.
As applications, we characterize smooth convergence in fixed symplectic 
coordinates and realize polarized limits as central fibers of test configurations.
\end{abstract}

\begingroup\small
\tableofcontents
\endgroup

\section{Introduction}
\label{sec:intro}

In his seminal work on extremal K\"ahler metrics, Calabi~\cite{Calabi,CalabiII}
introduced a flow that deforms a metric within its K\"ahler class.
Let $\omega_0$ be a K\"ahler form on a compact K\"ahler manifold
$(M,J)$ and let $R(\omega)$ denote the scalar curvature. The Calabi flow
starting from $\omega_0$ is given by
\begin{equation}\label{eq:intro-flow}
 \partial_t\omega=\sqrt{-1}\partial\bar\partial R(\omega),
 \qquad \omega(0)=\omega_0.
\end{equation}
In terms of a K\"ahler potential, we can write \eqref{eq:intro-flow}
as a fourth-order quasilinear parabolic equation.
Chen--He~\cite{CH} proved short-time existence and uniqueness for
initial potentials in the little H\"older space $c^{3,\alpha}$
defining positive metrics, with immediate smoothing.
He--Zeng~\cite{HZ} later established short-time existence for
continuous K\"ahler metrics. How long does the solution remain
smooth? In this paper we address this question on compact K\"ahler
surfaces.

\subsection{Long-time existence on K\"ahler surfaces}
In complex dimension one, Chru\'sciel~\cite{Chrusciel},
Chen~\cite{ChenSurfaces} and Struwe~\cite{Struwe} established
long-time existence and convergence of the Calabi flow. In general dimensions, Chen proposed the following
conjecture (see Chen--He~\cite{CHsurf} and He--Zeng~\cite{HZ}).

\begingroup
\theoremstyle{plain}
\newtheorem*{chenconjecture}{Conjecture}
\begin{chenconjecture}[Chen]
On a compact K\"ahler manifold, the Calabi flow starting from any
smooth K\"ahler metric exists smoothly for all positive time.
\end{chenconjecture}
\endgroup

In higher dimensions, however, the flow can develop singularities
in finite time. In September 2026, OpenAI~\cite{OAI} constructed a
smooth metric in the Fubini--Study class on $\mathbb{CP}^{10}$ for
which the scalar curvature becomes unbounded in finite time. Since
the Fubini--Study metric is stationary, the maximal existence time
can depend on the initial metric even in a class containing a constant
scalar curvature K\"ahler metric. Kitamura~\cite{Kit} subsequently
reported examples on $\mathbb{CP}^7$ with arbitrarily small initial
Calabi energy. By taking products with flat complex tori, we obtain
examples in every complex dimension at least seven. It is therefore
natural to ask the following question.

\medskip
\emph{For which complex dimensions $2\le n\le 6$ does the
Calabi flow exist for all time for every smooth initial metric on
every compact K\"ahler manifold of dimension $n$?}

\medskip

We answer this question affirmatively in complex dimension two.

\begin{theorem}
\label{main}
Let $(M,J)$ be a compact K\"ahler surface. For every smooth
K\"ahler form $\omega_0$, the Calabi flow \eqref{eq:intro-flow}
has a unique smooth solution on $[0,\infty)$.
\end{theorem}

In Theorem~\ref{main} we allow any real
K\"ahler class and impose no a priori bound on the Sobolev constant
along the flow. In fact, on each finite time interval we prove that
the evolving metrics are uniformly equivalent to the initial metric.
The comparison constant may depend on the length of the interval.

\subsection{The main difficulties}

Suppose that the Calabi flow on a compact K\"ahler surface is smooth
on $[0,T)$ with $T<\infty$. To extend the flow past $T$, it would
suffice to bound the scalar curvature uniformly in $L^p$ for some
$p>2$, by Li--Zhang--Zheng~\cite{LZZ}. From the monotonicity of the
Calabi energy and the constancy of the average scalar curvature,
however, we obtain only a uniform $L^2$ bound.

The exponent two is critical in real dimension four. When we
multiply the metric by a constant, we divide the scalar curvature
by the same constant and multiply the volume form by its square.
Thus the integral of the squared scalar curvature over any region
is unchanged. From the global bound alone, we cannot rule out a sequence of
regions whose volumes tend to zero as the terminal time approaches
but on which the integral stays bounded away from zero.

One might try to improve the curvature bound by using the energy
dissipation identity of Calabi~\cite{CalabiII} and Chen--He~\cite{CH}.
There are two obstacles. First, we can control the squared norm of
the $(2,0)$ part of the Hessian of the scalar curvature only after
integrating in space and time. We need an estimate on every time
slice, including those on which the dissipation rate is large.
Second, even on a slice with small dissipation, we have no a priori
uniform bound on the Sobolev constant of the evolving metric.
We therefore cannot use a Sobolev inequality with a fixed constant
to pass from derivative estimates to higher integrability.

To overcome these difficulties, we use the fact that the scalar
curvature minus its average is the velocity of the K\"ahler potential.
By comparing the flow with weak geodesics on intervals ending at a
prescribed time, we obtain a logarithmic improvement of the critical
bound, uniformly in time. In particular, we can make the integral of
the squared scalar curvature over a set uniformly small by taking
its volume sufficiently small. For the elliptic estimates we need
more than this qualitative conclusion. We use the logarithmic rate
of decay to sum the increments in a level iteration and thereby
bound the metric from both sides, without first establishing an
$L^p$ bound for any $p>2$.

\subsection{Outline of the proof}

In this subsection we outline the proof of Theorem~\ref{main}.
Suppose that the maximal existence time $T$ is finite. Our aim is
to compare the evolving metrics with the initial metric uniformly
on $[0,T)$. We write $\Omega=[\omega_0]$, denote the average scalar
curvature by $\underline R$ and let $\nu_t$ be the volume measure of
$\omega(t)$ normalized to have mass one. We normalize the potential by
\begin{equation}\label{zero-flow}
 \omega(t)=\omega_0+\sqrt{-1}\partial\bar\partial\varphi(t),
 \qquad \partial_t\varphi=R-\underline R,\qquad \varphi(0)=0.
\end{equation}

\paragraph{Step 1. Estimates for the K\"ahler potential.}
In Section~\ref{sec:potential} we first estimate the Mabuchi distance
between two time slices. Since the squared speed of the flow is the
Calabi energy, we can bound this distance by a constant times the
elapsed time. For the geodesic comparison in Step~2, we need to
control the change in the potential at each point.

To pass from the distance bound to a pointwise estimate, we first
use weighted volume estimates to bound the volume density
$\omega(t)^2/\omega_0^2$ in $L^p(\nu_0)$ for each $1<p<4/3$ and
the potential uniformly in $L^\infty$ (Proposition~\ref{pos}).
We then estimate the volume of the set on which the two potentials
differ by more than a prescribed amount. By applying the maximum
principle with a barrier on this set, we obtain the modulus
of continuity in time stated in Proposition~\ref{mod},
\[
 \|\varphi(t)-\varphi(t-h)\|_\infty
 \le C\sqrt{h\log(e/h)},\qquad
 0<t<T,\quad 0<h\le\min\{t,1/2\}.
\]

\paragraph{Step 2. Logarithmic moments of the scalar curvature.}
In Section~\ref{sec:moments} we prove the key estimate in our
argument. At a prescribed time we estimate the part of the Calabi
energy where the scalar curvature differs from its average by more
than a given threshold. We call this quantity the curvature tail.

On a short interval ending at the prescribed time, we approximate
the velocity of the potential by a bounded function. By following
a variational minimum along the flow, we reduce the estimate of the
tail to controlling the energy dissipation and the error in truncating
the initial velocity (Proposition~\ref{interval-tail}). We cannot
simply raise the truncation level to reduce this error, since we
also penalize the size of the approximating function.

To keep the penalty small, we compare the flow with a weak geodesic
on a longer interval with the same endpoint. On this interval we
obtain a smaller upper bound for the initial speed of the geodesic
from Step~1 and take this bound as the truncation level. We then
halve the interval successively, comparing midpoints at each stage and initial velocities on the shortest
interval. In this way we bound the initial excess in the variational
estimate by a sum of weighted energy losses (Proposition~\ref{excess}).

It remains to sum the losses on overlapping intervals. Since the
weight vanishes at the common endpoint, we can control the total
contribution of the dissipation near that endpoint when we average
over interval lengths (Lemma~\ref{loss-average}). By taking a
sufficiently wide range of lengths, we bound the tail and the energy
loss on the shorter interval by a fixed fraction of the energy
lost on the preceding time scale, up to an exponentially small error.
Iterating, we obtain exponential decay of the tail in the level index.
Since the logarithmic weights grow only polynomially in this index,
we obtain the following estimate by summing over the levels
(Proposition~\ref{gt-decay}).
\begin{equation}\label{intro-log}
 \sup_{0\le t<T}\int_M R^2\log^q(e+|R|)\,d\nu_t
 \le C(q,\omega_0,T),\qquad q>0 .
\end{equation}

\paragraph{Step 3. Uniform equivalence of the metrics.}
In Section~\ref{sec:metric} we work on a fixed time slice. We use
the potential and volume density bounds from Step~1 together with
\eqref{intro-log} for $q=12$ from Step~2. With the same barrier
as in Step~1, we derive a Dirichlet inequality for functions
supported on sets of small volume. We apply this inequality on
successive superlevel sets and use the logarithmic gain to sum
the level increments. In this way we bound the volume density
from above and below (Proposition~\ref{gt-density}).

We next establish a logarithmic moment bound for the trace of
the background metric with respect to the evolving metric.
Repeating the iteration, we bound the trace pointwise. From the
trace and determinant bounds we obtain, with a constant independent
of the time slice (Proposition~\ref{gt-metric}),
\[
 C^{-1}\omega_0\le\omega(t)\le C\omega_0,\qquad 0\le t<T .
\]
By the extension theorem of He~\cite{He2013}, we can now continue
the flow past $T$, contrary to maximality. In Section~\ref{finiteproof}
we also give a direct proof on K\"ahler surfaces by using the metric
comparison to rule out the maximal bubbles of Chen--He~\cite{CHsurf}.

\subsection{Relation to earlier work}

The Calabi flow has attracted sustained interest in K\"ahler geometry,
particularly in connection with questions of existence, regularity
and convergence.
Chen--He~\cite{CH} established short-time existence and uniqueness
for the Calabi flow and proved stability near cscK metrics.
Huang--Zheng~\cite{HuangZheng} extended the stability theory to
extremal metrics. For less regular initial data, He~\cite{He2013}
and He--Zeng~\cite{HZ} proved short-time existence and smoothing
for H\"older continuous and continuous K\"ahler metrics, respectively.

One approach to long-time existence is to assume that the initial
Calabi energy is small. Under suitable geometric assumptions,
Tosatti--Weinkove~\cite{TosattiWeinkove} proved convergence to a
cscK metric. Li--Zheng~\cite{LiZheng} obtained further results for
small initial energy by combining compactness with eigenvalue
estimates along the flow.

In the presence of symmetry, Chen--He~\cite{ChenHeToric} proved
long-time existence and subsequential convergence to an extremal
metric for a family of toric Fano surfaces. On the standard complex
torus of complex dimension two, Feng--Huang~\cite{FengHuang}
proved long-time existence and convergence to a flat metric for
torus-invariant initial data. For global toric flows,
Sz\'ekelyhidi~\cite{Szekelyhidi} showed that the Calabi energy
tends to its infimum. In the canonical and anticanonical classes,
Berman~\cite{Berman} obtained weak convergence to a K\"ahler--Einstein
metric under suitable hypotheses, assuming long-time existence.

From the variational point of view, Calabi--Chen~\cite{CalChen}
proved that the Mabuchi distance between two smooth solutions is
nonincreasing. Streets~\cite{StreetsMM,StreetsConsistency} constructed
a global weak flow by minimizing movements and showed that it agrees
with the smooth flow as long as the latter exists.
Berman--Darvas--Lu~\cite{BDL} studied the long-time behavior of the
weak flow in the metric completion. In Section~\ref{sec:moments}
we compare the smooth flow with weak geodesics using the convexity
of the Mabuchi functional proved by Berman--Berndtsson~\cite{BB}.

For smooth extension past a finite time, Chen--He~\cite{CH} proved
that a uniform Ricci curvature bound suffices. He~\cite{He2013}
obtained extension under uniform equivalence of the metrics.
Li--Zhang--Zheng~\cite{LZZ} proved the scalar curvature criterion
discussed above, while Li--Zhang~\cite{LiZhangII} gave a space-time
criterion involving the scalar curvature and its Laplacian.
In Section~\ref{sec:metric} we follow Chen--Cheng~\cite{CC} and
Li--Zhang--Zheng~\cite{LZZ} in studying the coupled equations for
the potential and the logarithm of the volume density. Here we use
the logarithmic improvement \eqref{intro-log} at the critical exponent.

On K\"ahler surfaces, Chen--He~\cite{CHsurf} analyzed the formation
of scalar-flat ALE bubbles under a uniform Sobolev bound. Under
the same assumption, Huang~\cite{Huang} bounded the potential on
finite time intervals in the toric setting. Li--Wang--Zheng~\cite{LWZsob}
proved that a uniform Sobolev bound alone suffices for extension
on a compact K\"ahler surface. In proving Theorem~\ref{main}, we
derive this bound on each finite time interval and use the
blow-up analysis of Chen--He~\cite{CHsurf} to rule out such bubbles.
For the study of smooth limits in Section~\ref{further}, we also
draw on the work of Chen--Sun~\cite{CS} on the uniqueness of
adjacent cscK metrics.

\subsection{Applications to convergence}

Donaldson~\cite{DonConj} described four possible behaviors of the
Calabi flow as time tends to infinity, assuming that the flow exists
for all time. In view of Theorem~\ref{main}, we can now ask which
of these possibilities occurs for a given K\"ahler class $\Omega$
on a compact K\"ahler surface $(M,J)$ and whether the answer depends
on the initial metric.

In the first two cases, $\Omega$ contains an extremal metric.
To apply the convergence theorem of Li--Wang--Zheng~\cite{LWZscale},
we join the extremal metric to any other metric in $\Omega$ by a
straight line segment of K\"ahler forms. By Theorem~\ref{main},
the flow exists for all time from every point of this segment.
We conclude in Corollary~\ref{origconv} that the modified Calabi
flow converges smoothly to the extremal metric up to a holomorphic
automorphism. If the extremal metric has constant scalar curvature,
no modification is needed and the convergence is exponential.

In the third case, $\Omega$ contains no extremal metric on $(M,J)$.
How can the flow nevertheless converge to a smooth extremal limit?
Following Donaldson~\cite{DonConj}, we pull back the evolving
K\"ahler forms by diffeomorphisms so that the symplectic form remains
fixed and the complex structure varies. At each finite time the
resulting complex manifold is biholomorphic to $(M,J)$, but the
limiting complex structure may define a different K\"ahler surface.

To describe the possible limits, we call a K\"ahler structure
\emph{adjacent} to $\Omega$ if it is a smooth limit of pullbacks
of $(\omega_i,J)$ by diffeomorphisms, where $\omega_i\in\Omega$.
For an integral class, Chen--Sun~\cite{CS} proved uniqueness of
an adjacent cscK structure up to isomorphism. For a real K\"ahler
class on a surface, we consider adjacent structures whose Calabi
energy equals the infimum in $\Omega$.

In Theorem~\ref{thmA} we prove that such a smooth minimizing
structure exists if and only if for some flow in $\Omega$ both
the curvature and the diameter remain bounded along a sequence of
times tending to infinity. Under either condition, every flow in $\Omega$
converges smoothly in the coordinates of \eqref{symp}, and all the
limits are extremal and isomorphic as K\"ahler structures.
In particular, if there is an adjacent cscK structure, every flow
in the class converges to it up to K\"ahler isomorphism
(Corollary~\ref{adjcsc}).

For a polarized K\"ahler surface, we can also describe the smooth
limit algebraically. Adapting the projective arguments of
Chen--Sun--Wang~\cite{CSW} for the K\"ahler--Ricci flow and
Li--Wang--Zheng~\cite{LWZpol} for the Calabi flow, we realize the
limit, with a suitable power of its induced polarization, as the
central fiber of an ample test configuration (Theorem~\ref{thmB}).
In the third case this configuration is necessarily nonproduct.

Finally, if there is no smooth minimizing adjacent structure,
we prove that the sum of the supremum norm of the curvature tensor
and the diameter tends to infinity along every flow in $\Omega$.
In this case it remains open how to construct the singular limit
envisaged by Donaldson~\cite{DonConj} and realize it as the central
fiber of a test configuration.

\paragraph{Organization of the paper.}
After fixing notation in Section~\ref{sec:notation}, we establish a
modulus of continuity in time for the K\"ahler potential in
Section~\ref{sec:potential}. In Section~\ref{sec:moments} we use this
estimate to compare the flow with weak geodesics. Combining this
comparison with a variational estimate for the curvature tail, we
bound the logarithmic moments of the scalar curvature. We use these
bounds in Section~\ref{sec:metric} to prove uniform equivalence of the
metrics and complete the proof of Theorem~\ref{main} in
Section~\ref{finiteproof}. Finally, in Section~\ref{further} we study
convergence and describe the smooth limits when the complex
structure is allowed to vary. In the polarized case we realize
these limits as central fibers of test configurations.\\

\medskip\noindent
\textbf{AI Declaration.}
The authors developed the ideas for this paper and prepared the initial draft.
They used ChatGPT (GPT-6.3 Astra) to assist with the proof, to check the mathematical arguments throughout
the manuscript, and to review and refine the English writing.
The authors checked ChatGPT's contributions for accuracy and take full
responsibility for the contents of the paper.

\section{Preliminaries}\label{sec:notation}

\subsection{K\"ahler potentials and the Mabuchi distance}

Let $(M,J,g)$ be a  connected compact K\"ahler surface with fixed background
K\"ahler form $\omega_g=g(J\cdot,\cdot)$.  For a smooth real function $\varphi$ on $M$, set
\[
 \omega_\varphi=\omega_g+\sqrt{-1}\partial\bar\partial \varphi,\qquad
 \mathcal H_{\omega_g}=\{\varphi\in C^\infty(M,\mathbb R):\ \omega_\varphi>0\}.
\]
For $\varphi\in\mathcal H_{\omega_g}$, let $g_\varphi=\omega_\varphi(\cdot,J\cdot)$.
By Stokes' theorem
the volume $V=\int_M\omega_g^2=\int_M\omega_\varphi^2$ is independent of $\varphi$.
The corresponding probability measures are given, for each
measurable set $A\subset M$, by
\[
 \nu_g(A)=\frac{1}{V}\int_A\omega_g^2,\qquad
 \nu_\varphi(A)=\frac{1}{V}\int_A\omega_\varphi^2 .
\]
For $1\le p<\infty$ the corresponding norms are
\[
 \|h\|_{p,\nu_g}^p=\frac{1}{V}\int_M |h|^p\,\omega_g^2,\qquad
 \|h\|_{p,\nu_\varphi}^p=\frac{1}{V}\int_M |h|^p\,\omega_\varphi^2 .
\]

We keep additive constants in $\mathcal H_{\omega_g}$. Positivity of
$\omega_\varphi$ is an open condition, so $T_\varphi\mathcal H_{\omega_g}$ consists
of all smooth real functions $v$ on $M$. The Mabuchi distance
$d_2$ is the path distance associated to the norm
$\|v\|_{2,\nu_\varphi}$ at $\varphi$ introduced by Mabuchi~\cite{MabGeom}. For a smooth curve
$\varphi:[a,b]\to\mathcal H_{\omega_g}$ its length is
\[
 \int_a^b \|\dot \varphi(t)\|_{2,\nu_{\varphi(t)}}\,dt
 =\int_a^b\left(\frac{1}{V}\int_M |\dot \varphi(t)|^2
               \,\omega_{\varphi(t)}^2\right)^{1/2}\,dt .
\]

\subsection{Curvature and integration on K\"ahler surfaces}

For $\varphi\in\mathcal H_{\omega_g}$ we write
$\omega_\varphi=\sqrt{-1}\,(g_\varphi)_{k\bar l}\,dz^k\wedge d\bar z^l$.
Our conventions are
\[
 \Delta_\varphi=(g_\varphi)^{i\bar j}\partial_i\partial_{\bar j},\qquad
 \Ric_\varphi=-\sqrt{-1}\partial\bar\partial\log\det((g_\varphi)_{k\bar l}),
 \qquad R(\omega_\varphi)=\tr_\varphi\Ric_\varphi .
\]
We write $\Delta^{\mathrm R}_\varphi=2\Delta_\varphi$ for the real Laplacian
and $\Ric^{\mathrm R}_\varphi$ for the real Ricci tensor corresponding
to the Ricci form $\Ric_\varphi$. For the background metric we use the analogous notation
$\Delta_g$, $\Ric_g$ and $\Ric^{\mathrm R}_g$.
A real $(1,1)$ form
$\sqrt{-1}B_{i\bar j}dz^i\wedge d\bar z^j$ is identified with its
Hermitian coefficient tensor when evaluating it on complex
vectors, taking its Hermitian norm or raising an index.
The associated real symmetric tensor has squared norm twice
the Hermitian squared norm. The real scalar curvature is $2R(\omega_\varphi)$.
Indeed, in a unitary frame diagonalizing the form $B$ with eigenvalues
$\lambda_1,\lambda_2$, each $\lambda_j$ occurs twice in the
associated real endomorphism. Thus its real trace is
$2(\lambda_1+\lambda_2)$ and its squared norm is
$2(\lambda_1^2+\lambda_2^2)$. In the corresponding real coordinates, with $z^j=x^j+i y^j$, the metric at the point is $g_\varphi=2\sum_j((dx^j)^2+(dy^j)^2)$.
Consequently the Riemannian volume form is $\omega_\varphi^2/2$ and
\[
 |\partial u|_\varphi^2=\tfrac14\sum_j (u_{x^j}^2+u_{y^j}^2)
                      =\tfrac12|\nabla u|_\varphi^2 .
\]

For real $(1,1)$ forms $B,C$ on a K\"ahler surface $(M,\omega_\varphi)$,
\begin{equation}\label{wedge-trace}
 \begin{aligned}
  2B\wedge\omega_\varphi&=(\operatorname{tr}_\varphi B)\omega_\varphi^2,\\
  2B\wedge C&=\big((\operatorname{tr}_\varphi B)(\operatorname{tr}_\varphi C)
                        -\langle B,C\rangle_\varphi\big)\omega_\varphi^2 .
 \end{aligned}
\end{equation}
Indeed, in a unitary frame diagonalizing $B$ the coefficient of
$2B\wedge C$ relative to $\omega_\varphi^2$ is
$B_{1\bar1}C_{2\bar2}+B_{2\bar2}C_{1\bar1}$. The first identity is the special case $C=\omega_\varphi$. If $B$ is closed, we may integrate by parts to obtain
\begin{equation}\label{closed-parts}
 \int_M u\,\sqrt{-1}\partial\bar \partial v\wedge B
 =-\int_M \sqrt{-1}\partial u\wedge\bar\partial v\wedge B
 =\int_M v\,\sqrt{-1}\partial\bar \partial u\wedge B.
\end{equation}
To obtain the two equalities, we integrate $\partial(u\bar\partial v\wedge B)$
and $\bar\partial(v\partial u\wedge B)$, respectively.
We shall also use the pointwise estimate
\begin{equation}\label{wedge-gradient}
 2|\sqrt{-1}\partial u\wedge\bar\partial v\wedge B|
 \le |B|_\varphi\,|\partial u|_\varphi\,|\partial v|_\varphi\,\omega_\varphi^2 .
\end{equation}
For real $u,v$, the coefficient of $2\sqrt{-1}\partial u\wedge\bar\partial v
\wedge B$ relative to $\omega_\varphi^2$ in this frame is $B_{2\bar2}u_1\overline{v_1}+B_{1\bar1}u_2\overline{v_2}$.
For the estimate, we use Cauchy--Schwarz and
$\max_j|B_{j\bar j}|\le |B|_\varphi$.

In particular, for $B=\Ric_\varphi$ the first identity in \eqref{wedge-trace} reads $R(\omega_\varphi)\omega_\varphi^2=2\Ric_\varphi\wedge\omega_\varphi$. Since
$[\Ric_\varphi]=2\pi c_1(M)$, the average scalar curvature depends
only on the class $[\omega_g]$. For every $\omega_\varphi\in[\omega_g]$,
\[
 \underline R=\frac{1}{V}\int_M R(\omega_\varphi)\,\omega_\varphi^2
   =\frac{2}{V}\int_M\Ric_g\wedge\omega_g
   =\frac{4\pi}{V}\,c_1(M)\cdot[\omega_g] .
\]

\subsection{The potential equation and the Calabi energy}

Let $\varphi_0\in\mathcal H_{\omega_g}$. For a solution of the metric equation in Section~\ref{sec:intro} with $\omega_0=\omega_{\varphi_0}$, we integrate in time to obtain
\[
 \omega(t)-\omega_{\varphi_0}=\sqrt{-1}\partial\bar\partial
             \int_0^t R(\omega(s))\,ds .
\]
The metric is unchanged if we subtract $t\underline R$ from the time integral. Thus
\[
 \varphi(x,t)=\varphi_0(x)+\int_0^t\big(R(\omega(s))(x)-\underline R\big)\,ds
\]
satisfies
\beq\label{flow-pot}
 \omega(t)=\omega_\varphi=\omega_g+\sqrt{-1}\partial\bar\partial\varphi,\qquad
 \partial_t\varphi=R-\underline R,\qquad \varphi(x,0)=\varphi_0(x).
\eeq
Along the flow, we write $\omega_\varphi=\omega_{\varphi(t)}$,
$\nu_\varphi=\nu_{\varphi(t)}$, $R=R(\omega_\varphi)$ and put
\[
 f=R-\underline R,\qquad
 \rho=\frac{\omega_\varphi^2}{\omega_g^2},\qquad F=\log\rho .
\]
For $\omega_g=\omega_0$ and $\varphi_0=0$ this agrees with
\eqref{zero-flow}. In particular $\nu_t=\nu_{\varphi(t)}$ in
\eqref{intro-log}. Throughout Sections~\ref{sec:potential}--\ref{sec:metric},
$e$ in logarithms and exponentials denotes Euler's number.

On each time slice $g_\varphi$ denotes the evolving metric
$g_{\varphi(t)}$. The two rows
\[
 \begin{array}{ccccc}
 |\nabla f|_g & \langle\nabla u,\nabla v\rangle_g & \Delta_g & \Ric_g & \tr_g\\
 |\nabla f|_\varphi & \langle\nabla u,\nabla v\rangle_\varphi &
 \Delta_\varphi & \Ric_\varphi & \tr_\varphi
 \end{array}
\]
refer to $g$ and $g_\varphi$, respectively. The same convention
applies to Hermitian norms and pairings. Unless otherwise indicated,
covariant derivatives on a slice are taken with respect to $g_\varphi$
and $L=-\Delta^{\mathrm R}_\varphi=-2\Delta_\varphi$.
For $1\le p<\infty$ we indicate the measure in the subscript of
each $L^p$ norm. In particular,
for real tensors $U,W$ of the same type,
\[
 \begin{aligned} \|U\|_{p,\nu_\varphi}^p&=\frac{1}{V}\int_M |U|_\varphi^p\,\omega_\varphi^2,\\
 \langle U,W\rangle_{\nu_\varphi}&=\frac{1}{V}\int_M \langle U,W\rangle_\varphi\,\omega_\varphi^2 . \end{aligned}
\]
For smooth real functions $u,v$, we integrate by parts with respect to the normalized measure and obtain
\begin{equation}\label{basic-dirichlet}
 \begin{aligned}
 \langle u,Lv\rangle_{\nu_\varphi}
   =\frac{1}{V}\int_M \langle\nabla u,\nabla v\rangle_\varphi\,\omega_\varphi^2
   =\frac{2}{V}\int_M \operatorname{Re}\langle\partial u,\partial v\rangle_\varphi\,\omega_\varphi^2 .
 \end{aligned}
\end{equation}

In local holomorphic coordinates we write,
\[
 v_{,ij}=\nabla_i\nabla_jv
 =\partial_i\partial_jv-\Gamma^k_{ij}\partial_kv,\qquad
 v_{,i\bar j}=\partial_i\partial_{\bar j}v .
\]
We write $\nabla^{2,0}v$ for the tensor with components $v_{,ij}$.
Its Hermitian norm is given by
\[
 |\nabla^{2,0}v|_\varphi^2
 =(g_\varphi)^{i\bar k}(g_\varphi)^{j\bar l}v_{,ij}v_{,\bar k\bar l}
 =\sum_{i,j}|v_{,ij}|^2
\]
for real $v$, where the last equality holds in a unitary frame.
We use the same normalized integral for Hermitian tensor norms.
In this frame the real Hessian has squared norm
\[
 |\nabla^2v|_\varphi^2
 =2\sum_{i,j}\big(|v_{,ij}|^2+|v_{,i\bar j}|^2\big),
\]
since each component occurs together with its conjugate.
Along \eqref{flow-pot}
we denote the Calabi energy by $E(t)$ and its instantaneous
dissipation by $\mathcal S(t)$, or simply $\mathcal S$ on a fixed slice.
Our conventions are
\begin{equation}\label{energy-def}
 \begin{aligned}
 E(t)=\frac{1}{V}\int_M (R-\underline R)^2\,\omega_\varphi^2,\quad
 \mathcal S(t)=\frac{2}{V}\int_M |\nabla^{2,0}R|_\varphi^2\,\omega_\varphi^2 .
 \end{aligned}
\end{equation}
By the definition of the Mabuchi metric and \eqref{flow-pot},
\[
 \|\partial_t\varphi\|_{2,\nu_\varphi}^2=\|R-\underline R\|_{2,\nu_\varphi}^2=E(t).
\]
Since $R-\underline R$ has mean zero, the cross term vanishes upon integration. Thus
\[
 \frac1V\int_M R^2\,\omega_\varphi^2=E(t)+\underline R^{\,2}.
\]
As we shall see in Proposition~\ref{material}, $E'(t)=-\mathcal S(t)\le0$. Thus the $L^2$ norm of the scalar curvature is uniformly bounded, as asserted in the introduction.

We write $x_+=\max\{x,0\}$ and use natural logarithms. Unless a parameter is specified explicitly, $C,c$ denote positive
constants that may change from line to line. They may depend on
the smooth initial data and a finite upper time bound.

\section{Energy estimates and bounds for the K\"ahler potential}\label{sec:potential}

In this section we bound the K\"ahler potential and establish its modulus of continuity in time for a smooth solution of \eqref{flow-pot} on $[0,T)$ with $0<T<\infty$.  Starting from the Calabi energy identity, we estimate the Mabuchi distance between time slices. To pass from this estimate to a uniform pointwise bound on the change in the potential, we use weighted volume estimates and a barrier on sets of small volume.

\subsection{Calabi energy and the Mabuchi distance}\label{sec:energy}

In this subsection we estimate the Mabuchi distance between time
slices and the supremum of the K\"ahler potential. We derive the
Calabi energy identity of Calabi~\cite{CalabiII} and Chen--He~\cite{CH} in coordinates
that keep the volume form fixed, following the method of Moser~\cite{Moser}.
Since the Calabi energy is the squared speed in the Mabuchi metric and is nonincreasing, we can estimate the distance traveled in terms of the initial energy.

To pass from this distance bound to an estimate for the potential,
we use the following comparison theorem of Darvas.

\begin{auxlemma}\label{lem:darvas-endpoint}
There is a constant $C>0$ such that for any two bounded
$\omega_g$-plurisubharmonic functions $\varphi,\psi$ on $M$,
\begin{equation}\label{endpoint}
  \|\varphi-\psi\|_{2,\nu_\varphi+\nu_\psi}\le C d_2(\varphi,\psi).
\end{equation}
Here $d_2$ denotes the extended Mabuchi distance on the metric
completion of $\mathcal H_{\omega_g}$.
\end{auxlemma}
\begin{proof}
For bounded potentials the measures of Bedford--Taylor~\cite{BT}
have full mass and the potentials belong to the finite energy
class $\mathcal E^2$. For the quadratic weight, Darvas~\cite[Theorem~5.5]{Dar} proved that the sum of the two endpoint $L^2$ norms is at most $C d_2(\varphi,\psi)$. Since the two norms are nonnegative, we obtain \eqref{endpoint} by taking the square root of the sum of their squares.
\end{proof}

To estimate the mean of the evolving potential with respect to the background measure, we apply Lemma~\ref{lem:darvas-endpoint} with one endpoint equal to the zero potential. For the remaining upper bound in Proposition~\ref{material}, we use the Green representation formula.

\begin{proposition}\label{material}
Let $\varphi$ be a smooth solution of \eqref{flow-pot} on a
compact K\"ahler surface for $0\le t<T$. Here $E,\mathcal S$
are defined by \eqref{energy-def}. On any compact subinterval we pull the flow
back by the velocity $-\nabla R/2$. In these coordinates the
pulled-back volume form $\omega_\varphi^2$ is fixed. For a fixed
smooth real test $v$ one has, in holomorphic normal coordinates
for the pulled-back structure at each point of the slice,
\begin{align}
  \langle\partial_t f,v\rangle_{\nu_\varphi}
  &=-\frac1V\int_M\operatorname{Re}\sum_{i,j}R_{,ij}v_{,\bar i\bar j}\,\omega_\varphi^2,
                                                     \label{material-s}\\
   \partial_t\int_M |\nabla v|_\varphi^2\,\omega_\varphi^2
   &=2\int_M\operatorname{Re}\sum_{i,j}R_{,ij}v_{,\bar i}v_{,\bar j}\,\omega_\varphi^2 .
                                                      \label{material-g}
\end{align}
Moreover
\begin{equation}\label{gt-data}
 \begin{aligned}
 &-E'(t)=\mathcal S(t),\qquad \int_0^T \mathcal S(t)\,dt\le E(0),\\
 &\sup_{t<T}\big(\|f\|_{2,\nu_\varphi}+\|\Ric^{\mathrm R}_\varphi\|_{2,\nu_\varphi}\big)\le C.
 \end{aligned}
\end{equation}
In the original complex coordinates we have
\begin{equation}\label{speed}
 d_2(\varphi(x),\varphi(y))\le\int_x^y\sqrt{E(t)}\,dt
                         \le\sqrt{E(0)}(y-x),\qquad 0\le x\le y<T .
\end{equation}
If $T<\infty$, then $\sup_{t<T}(\|\varphi(t)\|_{2,\nu_g}+|\sup_M\varphi(t)|)\le C$,
with $C$ depending only on $M,g,\varphi_0$ and $T$.
\end{proposition}
\begin{proof}
Let $\Psi_t$ solve $\dot\Psi_t=(-\nabla R/2)\circ\Psi_t$ with
initial map the identity. On the compact manifold this smooth time-dependent vector field generates diffeomorphisms throughout the chosen interval. We pull back
$g_\varphi,J,R,f$ together and suppress $\Psi_t^*$ in the notation.
\paragraph{Step 1.}
In holomorphic normal coordinates before pullback,
$\partial_t (g_\varphi)_{k\bar l}=\partial_k\partial_{\bar l}R=
(\nabla^2 R)_{k\bar l}$, and the pure type components of
$\partial_t g_\varphi$ vanish. For the velocity of the pullback,
\[
 (\mathcal L_{-\nabla R/2}g_\varphi)_{ab}
 =-\tfrac12(\nabla_a\nabla_bR+\nabla_b\nabla_aR)=-\nabla_a\nabla_bR
\]
for both holomorphic and antiholomorphic indices. Thus in
$\Psi_t^*(\partial_tg_\varphi+\mathcal L_{-\nabla R/2}g_\varphi)$
the mixed components cancel. Writing $h$ for this derivative,
we find in coordinates holomorphic for $\Psi_t^*J$ at the chosen time
\[
 h_{i\bar j}=0,\qquad h_{ij}=-R_{,ij},\qquad
 h_{\bar i\bar j}=-R_{,\bar i\bar j}.
\]
Here the derivative is taken before choosing the frame.
Since the metric and the Ricci tensor have only mixed components,
$\operatorname{tr}_\varphi h=0$ and $\langle\Ric^{\mathrm R}_\varphi,h\rangle_\varphi=0$
pointwise. The pulled-back K\"ahler volume is twice the Riemannian volume. Differentiating $\sqrt{\det g_\varphi}$, we therefore find
$\partial_t(\omega_\varphi^2)=\tfrac12\operatorname{tr}_\varphi h\,\omega_\varphi^2=0$.

\paragraph{Step 2.}
In real indices the scalar curvature variation formula of Besse~\cite[formula~(1.174e)]{Besse} is
\[
  2\partial_t R=\operatorname{div}_\varphi \operatorname{div}_\varphi h+
                 L\operatorname{tr}_\varphi h-\langle\Ric^{\mathrm R}_\varphi,h\rangle_\varphi .
\]
Both contractions vanish by Step~1. Since $\partial_t f=\partial_t R$, we can pair the remaining term with a fixed test function and integrate by parts twice. Thus
\begin{align*}
 2\langle\partial_t f,v\rangle_{\nu_\varphi}
 &=\frac{1}{V}\int_M v\,\nabla_k\nabla^i h_i{}^k\,\omega_\varphi^2=-\frac{1}{V}\int_M (\nabla_k v)\nabla^i h_i{}^k\,\omega_\varphi^2\\
 &=\frac{1}{V}\int_M h^{ik}\nabla_i\nabla_k v\,\omega_\varphi^2=-\frac2V\int_M\operatorname{Re}\sum_{i,j}R_{,ij}v_{,\bar i\bar j}\,\omega_\varphi^2 .
\end{align*}
Indeed in holomorphic normal coordinates $h^{\bar i\bar j}=-R_{,ij}$
and $h^{ij}=-R_{,\bar i\bar j}$. For the same test function, the variation of the squared gradient is
\[
 \partial_t|\nabla v|_\varphi^2
 =-h^{ab}\partial_a v\partial_b v
 =2\operatorname{Re}\sum_{i,j}R_{,ij}v_{,\bar i}v_{,\bar j}.
\]
Since the volume is fixed, we obtain \eqref{material-g}.
Equation \eqref{material-s} uses the normalized measure,
whereas \eqref{material-g} is written with the full
volume form. For the normalized Dirichlet integral below, we divide the latter identity by $V$.

\paragraph{Step 3.}
Since the volume is fixed, $E'=2\langle\partial_t f,f\rangle_{\nu_\varphi}$.
At each time use $v=f(t)$ as a frozen test in \eqref{material-s}.
Since $\underline R$ is constant, $f_{,ij}=R_{,ij}$ and
$E'=-2\|\nabla^{2,0}R\|_{2,\nu_\varphi}^2=-\mathcal S$,
in agreement with Chen--He~\cite[Section~2.2]{CH}.
If the Hermitian Ricci eigenvalues are $\lambda_1,\lambda_2$, then
$R=\lambda_1+\lambda_2$,
$|\Ric^{\mathrm R}_\varphi|_\varphi^2=2(\lambda_1^2+\lambda_2^2)$ and
$\Ric_\varphi\wedge\Ric_\varphi=\lambda_1\lambda_2\omega_\varphi^2$. Hence
\begin{equation}\label{chern}
  |\Ric^{\mathrm R}_\varphi|_\varphi^2\omega_\varphi^2
       =2R^2\omega_\varphi^2-4\Ric_\varphi\wedge
                                      \Ric_\varphi.
\end{equation}
The Ricci form represents $2\pi c_1(M)$, and hence
\[
 \int_M \Ric_\varphi\wedge\Ric_\varphi=(2\pi)^2c_1(M)^2 .
\]
Since $\frac{1}{V}\int_M f\,\omega_\varphi^2=0$ and $\int_M \omega_\varphi^2=V$,
\begin{align*}
 \frac{1}{V}\int_M R^2\,\omega_\varphi^2
   &=\frac{1}{V}\int_M (f+\underline R)^2\,\omega_\varphi^2=E(t)+\underline R^{\,2},\\
 \|\Ric^{\mathrm R}_\varphi\|_{2,\nu_\varphi}^2
   &=2E(t)+2\underline R^{\,2}-\frac{16\pi^2}{V}c_1(M)^2 .
\end{align*}
Now $E(b)+\int_0^b\mathcal S(t)\,dt=E(0)$ for $b<T$.
Both terms are nonnegative and hence bounded by the initial energy. As $b\uparrow T$, we obtain \eqref{gt-data} by monotone convergence.

\paragraph{Step 4.}
On returning to the original complex coordinates, we retain the bound in \eqref{gt-data} because the energy is invariant under pullback.
The Mabuchi norm of $\dot\varphi$ is $\|R-\underline R\|_{2,\nu_\varphi}
=\sqrt{E(t)}$. To prove \eqref{speed}, we bound the distance by the length of this path and use $E(t)\le E(0)$ from Step~3.
For $T<\infty$, we apply \eqref{endpoint} to $0$ and $\varphi(t)$.
At the zero potential we integrate against $\nu_g$ and at the initial potential against $\nu_{\varphi_0}$. By the triangle inequality
and \eqref{speed},
\[
 \|\varphi(t)\|_{2,\nu_g}\le \|\varphi(t)\|_{2,\nu_g+\nu_\varphi}
 \le C d_2(0,\varphi(t))
 \le C d_2(0,\varphi_0)+CT\sqrt{E(0)} .
\]
We shift the Green kernel $G_g$ of $-\Delta_g$ for $\nu_g$ so that
$G_g\ge0$ and $\sup_{x\in M}\int_M G_g(x,y)\,\omega_g^2(y)<\infty$.
Indeed the mean-zero Green kernel is bounded below on the fixed
compact background, with a positive, locally integrable singularity
on the diagonal. Its integral after the shift is constant in $x$.
We may make this shift in the representation formula since
$\int_M\Delta_g\varphi\,\omega_g^2=0$. Moreover
$\Delta_g\varphi=\operatorname{tr}_g
\omega_\varphi-2\ge-2$. Since the shifted kernel is nonnegative,
\[
 \varphi(x)-\frac{1}{V}\int_M\varphi\,\omega_g^2
 =\frac{1}{V}\int_M G_g(x,y)(-\Delta_g\varphi)(y)\,\omega_g^2(y)\le C .
\]
The supremum is at least the mean and at most the mean plus $C$.
The absolute value of the mean is bounded by $\|\varphi(t)\|_{2,\nu_g}$.
\end{proof}

\subsection{Integrability of the volume density and bounds for the potential}\label{sec:pre}

In this subsection we obtain a uniform bound for the K\"ahler potential.
By estimating a sum of weighted volumes, we show that the volume density
is uniformly integrable to a power greater than one. We can then apply Ko{\l}odziej's estimate to bound the oscillation of the potential. Its mean is already bounded by the preceding subsection.

We begin with the time derivative of a single weighted volume. By integrating twice by parts, we eliminate the mixed terms involving the gradient and Hessian of the logarithm of the weight. In complex dimension two the coefficient of the squared norm of the complex Hessian remains positive after we apply the trace inequality. Throughout the next two proofs we use Hermitian tensor norms.

\begin{auxlemma}\label{fixed-weight}
Along \eqref{flow-pot}, we fix $0<a<1/3$, $c<0$ and a smooth real function
$b$ independent of time. On each time slice let
\[
 G=F+c\varphi+b,\qquad
 P=\Ric_g-c\omega_g+\sqrt{-1}\partial\bar\partial b,\qquad
 N_b=\frac1V\int_M e^{aG}\,\omega_\varphi^2 .
\]
For $X=\nabla^{1,0}G$ we introduce the tensor
\[
 \mathcal T(G)=e^{-aG}\bar\partial(e^{aG}X)
              =\bar\partial X+a\bar\partial G\otimes X .
\]
If $P\ge0$, then
\begin{equation}\label{fixed-weight-ineq}
 \begin{aligned}
 N_b'&+\frac{\eta_a}{V}\int_M
     \bigl(|\sqrt{-1}\partial\bar\partial G|_\varphi^2+|\mathcal T(G)|_\varphi^2\bigr)
                   e^{aG}\,\omega_\varphi^2\\
 &\le C_{a,c}N_b+\frac{C_a}{V}\int_M |P|_\varphi^2 e^{aG}\,\omega_\varphi^2 .
 \end{aligned}
\end{equation}
Here $\eta_a>0$ and $C_a$ are independent of $c,b$ and the slice.
The coefficient $C_{a,c}$ may also depend on $\underline R$.
\end{auxlemma}
\begin{proof}
Using $\sqrt{-1}\partial\bar \partial\varphi=\omega_\varphi-\omega_g$ we have
\[
 \sqrt{-1}\partial\bar \partial G=\Ric_g-\Ric_\varphi
         +c(\omega_\varphi-\omega_g)+\sqrt{-1}\partial\bar \partial b
      =c\omega_\varphi+P-\Ric_\varphi.
\]
\paragraph{Step 1.}
We first compute the two weighted Hessian integrals. Write
$X^i=(g_\varphi)^{i\bar j}G_{\bar j}$ and sum over repeated indices.
For any closed real $(1,1)$ form $B$, we have by Stokes' theorem and the chain rule
\begin{align*}
 0&=\frac{2}{aV}\int_M B\wedge \sqrt{-1}\partial\bar\partial e^{aG}\\
  &=\frac2V\int_M e^{aG} B\wedge
       (\sqrt{-1}\partial\bar\partial G+a\,\sqrt{-1}\partial G\wedge\bar\partial G).
\end{align*}
In a unitary frame the trace of $\sqrt{-1}\partial G\wedge\bar\partial G$
is $\sum_j|G_j|^2=|\partial G|_\varphi^2$, and its inner product
with $B$ is $\sum_{i,j}B_{i\bar j}G_{\bar i}G_j=B(X,\bar X)$.
Thus, by \eqref{wedge-trace},
\begin{align*}
 &\frac1V\int_M(\tr_\varphi B)(\Delta_\varphi G+a|\partial G|_\varphi^2)
                                      e^{aG}\,\omega_\varphi^2\\
 &\qquad=\frac1V\int_M
       \big(\langle B,\sqrt{-1}\partial\bar\partial G\rangle_\varphi
                         +a B(X,\bar X)\big)e^{aG}\,\omega_\varphi^2 .
\end{align*}
With $B=\sqrt{-1}\partial\bar\partial G$, we can solve for the weighted integral of the squared norm of the complex Hessian as follows.
\begin{align*}
 &\frac1V\int_M |\sqrt{-1}\partial\bar\partial G|_\varphi^2 e^{aG}\,\omega_\varphi^2\\
 &\qquad=\frac1V\int_M
   \big((\Delta_\varphi G)^2+a\,\Delta_\varphi G\,|\partial G|_\varphi^2
     -aG_{i\bar j}X^i\overline{X^j}\big)e^{aG}\,\omega_\varphi^2 .
\end{align*}
For $B=P$ the identity takes the form
\begin{align*}
 &\frac1V\int_M(\tr_\varphi P)(\Delta_\varphi G+a|\partial G|_\varphi^2)
                                      e^{aG}\,\omega_\varphi^2\\
 &\qquad=\frac1V\int_M
   \big(\langle P,\sqrt{-1}\partial\bar\partial G\rangle_\varphi
                       +aP(X,\bar X)\big)e^{aG}\,\omega_\varphi^2 .
\end{align*}

We next use $e^{aG}\mathcal T(G)=\bar\partial(e^{aG}X)$.
In unitary normal coordinates subscripts denote covariant
derivatives. The conjugate factor in
the squared norm has components $G_{ij}+aG_iG_j$. Its divergence is
\[
 \sum_j\nabla_{\bar j}(G_{ij}+aG_iG_j)
 =\partial_i\Delta_\varphi G+\sum_k(\Ric_\varphi)_{i\bar k}G_k
                  +a\sum_jG_{i\bar j}G_j+aG_i\Delta_\varphi G .
\]
In these coordinates the term from the connection in
$\sum_j\nabla_{\bar j}G_{ij}$ is
\[
 -\sum_{j,k}(\partial_{\bar j}\Gamma^k_{ij})G_k
 =-\sum_{j,k}(\partial_{\bar j}\partial_i (g_\varphi)_{j\bar k})G_k
 =-\sum_{j,k}(\partial_{\bar k}\partial_i (g_\varphi)_{j\bar j})G_k
 =\sum_k(\Ric_\varphi)_{i\bar k}G_k .
\]
For the middle equality we use the K\"ahler symmetry and for the last, $\partial g_\varphi=0$ at the chosen point. We may now integrate by parts in the tensor contraction to obtain
\begin{align*}
 &\frac1V\int_M|\mathcal T(G)|_\varphi^2 e^{aG}\,\omega_\varphi^2\\
 &\quad=\frac1V\int_M\sum_{i,j}
     \nabla_{\bar j}(e^{aG}G_{\bar i})(G_{ij}+aG_iG_j)\,\omega_\varphi^2\\
 &\quad=-\frac1V\int_M\big(X(\Delta_\varphi G)+\Ric_\varphi(X,\bar X)\big)
                                      e^{aG}\,\omega_\varphi^2\\
 &\qquad\quad-\frac aV\int_M
      \big(G_{i\bar j}X^i\overline{X^j}+|\partial G|_\varphi^2\Delta_\varphi G\big)
                                      e^{aG}\,\omega_\varphi^2 .
\end{align*}
Here the sums in unitary frames represent global contractions.
Since $\nabla_i(e^{aG}X^i)=e^{aG}(\Delta_\varphi G+a|\partial G|_\varphi^2)$,
we can integrate by parts once more to obtain
\[
 -\frac1V\int_M X(\Delta_\varphi G)e^{aG}\,\omega_\varphi^2
 =\frac1V\int_M \Delta_\varphi G\,(\Delta_\varphi G+a|\partial G|_\varphi^2)
                                     e^{aG}\,\omega_\varphi^2 .
\]
After cancelling the two terms containing $a\,\Delta_\varphi G\,|\partial G|_\varphi^2$, we substitute $\Ric_\varphi=c\omega_\varphi+P-\sqrt{-1}\partial\bar\partial G$ and $|X|_\varphi^2=|\partial G|_\varphi^2$ to obtain
\begin{align*}
 &\frac1V\int_M|\mathcal T(G)|_\varphi^2 e^{aG}\,\omega_\varphi^2\\
 &\quad=\frac1V\int_M\big((\Delta_\varphi G)^2-\Ric_\varphi(X,\bar X)
                -aG_{i\bar j}X^i\overline{X^j}\big)e^{aG}\,\omega_\varphi^2\\
 &\quad=\frac1V\int_M\big((\Delta_\varphi G)^2+(1-a)G_{i\bar j}X^i\overline{X^j}\big)
                                     e^{aG}\,\omega_\varphi^2\\
 &\qquad\quad-\frac1V\int_M\big(c|\partial G|_\varphi^2+P(X,\bar X)\big)
                                     e^{aG}\,\omega_\varphi^2 .
\end{align*}

\paragraph{Step 2.}
We add $\kappa=a/(1-a)$ times the last identity to the one for
$|\sqrt{-1}\partial\bar\partial G|_\varphi^2$. The coefficient of
$G_{i\bar j}X^i\overline{X^j}$ is $-a+\kappa(1-a)=0$.
We therefore have, after moving $\kappa(\Delta_\varphi G)^2$ to the other side,
\begin{align*}
 &\frac1V\int_M\Delta_\varphi G\,(\Delta_\varphi G+a|\partial G|_\varphi^2)
                                      e^{aG}\,\omega_\varphi^2\\
 &\quad=\frac1V\int_M\big(|\sqrt{-1}\partial\bar\partial G|_\varphi^2
            -\kappa(\Delta_\varphi G)^2+\kappa|\mathcal T(G)|_\varphi^2\big)
                                      e^{aG}\,\omega_\varphi^2\\
 &\qquad\quad+\frac{\kappa}{V}\int_M
           \big(c|\partial G|_\varphi^2+P(X,\bar X)\big)e^{aG}\,\omega_\varphi^2 .
\end{align*}
By Jacobi's formula for the determinant,
$\dot F=(g_\varphi)^{i\bar j}\partial_i\partial_{\bar j}R=\Delta_\varphi R$
and $\partial_t(\omega_\varphi^2)=(\Delta_\varphi R)\omega_\varphi^2$.
We are in the original complex coordinates. In particular
$\dot G=\Delta_\varphi R+c(R-\underline R)$ because $b$ is fixed.
To differentiate $N_b$ we move the Laplacian from $R$ to the
exponential. Indeed, on each fixed slice,
\begin{align*}
 \Delta_\varphi e^{aG}
 &=(g_\varphi)^{i\bar j}\partial_i(ae^{aG}G_{\bar j})
 =ae^{aG}(\Delta_\varphi G+a|\partial G|_\varphi^2),\\
 \int_M e^{aG}\Delta_\varphi R\,\omega_\varphi^2
 &=-\int_M\operatorname{Re}\langle\partial e^{aG},\partial R\rangle_\varphi
                          \,\omega_\varphi^2
 =\int_M R\,\Delta_\varphi e^{aG}\,\omega_\varphi^2 .
\end{align*}
By the product rule, the derivative of the weighted volume is
\begin{align*}
 N_b'&=\frac{1+a}{V}\int_M \Delta_\varphi R\,e^{aG}\,\omega_\varphi^2
       +\frac{ac}{V}\int_M(R-\underline R)e^{aG}\,\omega_\varphi^2\\
     &=\frac{a(1+a)}{V}\int_M R(\Delta_\varphi G+a|\partial G|_\varphi^2)
                    e^{aG}\,\omega_\varphi^2
       +\frac{ac}{V}\int_M(R-\underline R)e^{aG}\,\omega_\varphi^2 .
\end{align*}
Since the integral of $\Delta_\varphi e^{aG}$ vanishes,
\[
 \frac1V\int_M\Delta_\varphi G\,e^{aG}\,\omega_\varphi^2
 =-\frac aV\int_M|\partial G|_\varphi^2 e^{aG}\,\omega_\varphi^2 .
\]
Thus the constant term in $R=2c+\tr_\varphi P-\Delta_\varphi G$ drops out
of the first integral in the last line for $N_b'$.
Using the identity for $P$ in Step~1 and the preceding cancellation
of the Hessian terms, we find
\begin{align*}
 &\frac1V\int_M R(\Delta_\varphi G+a|\partial G|_\varphi^2)e^{aG}\,\omega_\varphi^2\\
 &\quad=\frac1V\int_M\big(\langle P,\sqrt{-1}\partial\bar\partial G\rangle_\varphi
                      +(a-\kappa)P(X,\bar X)\big)e^{aG}\,\omega_\varphi^2\\
 &\qquad\quad-\frac1V\int_M
      \big(|\sqrt{-1}\partial\bar\partial G|_\varphi^2-\kappa(\Delta_\varphi G)^2
                   +\kappa|\mathcal T(G)|_\varphi^2\big)e^{aG}\,\omega_\varphi^2\\
 &\qquad\quad-\frac{\kappa c}{V}\int_M
                       |\partial G|_\varphi^2 e^{aG}\,\omega_\varphi^2 .
\end{align*}
For the other integral we use the same trace formula. Since $\Delta_\varphi e^{aG}$ has integral zero,
\begin{align*}
 \frac{ac}{V}\int_M(R-\underline R)e^{aG}\,\omega_\varphi^2
 &=ac(2c-\underline R)N_b
   +\frac{ac}{V}\int_M \tr_\varphi P\,e^{aG}\,\omega_\varphi^2\\
 &\quad+\frac{a^2c}{V}\int_M|\partial G|_\varphi^2 e^{aG}\,\omega_\varphi^2 .
\end{align*}
The coefficient of the normalized weighted integral of $|\partial G|_\varphi^2$
is $a^2c-a(1+a)\kappa c=-2a^3c/(1-a)$. Since $a-\kappa=-a\kappa$, we conclude that
\begin{align*}
 N_b'&+\frac{a(1+a)}V\int_M
       \big(|\sqrt{-1}\partial\bar\partial G|_\varphi^2-\kappa(\Delta_\varphi G)^2
             +\kappa|\mathcal T(G)|_\varphi^2\big)e^{aG}\,\omega_\varphi^2\\
 &=\frac{a(1+a)}V\int_M
     \big(\langle P,\sqrt{-1}\partial\bar\partial G\rangle_\varphi-a\kappa P(X,\bar X)\big)
                        e^{aG}\,\omega_\varphi^2\\
 &\quad-\frac{2a^3c}{(1-a)V}\int_M|\partial G|_\varphi^2 e^{aG}\,\omega_\varphi^2\\
 &\quad+\frac{ac}V\int_M\tr_\varphi P\,e^{aG}\,\omega_\varphi^2
                          +ac(2c-\underline R)N_b .
\end{align*}

\paragraph{Step 3.}
Since $P\ge0$ and $c<0$, the contributions of $P(X,\bar X)$
and $\tr_\varphi P$ are nonpositive. In complex dimension two,
$(\Delta_\varphi G)^2\le2|\sqrt{-1}\partial\bar\partial G|_\varphi^2$, so pointwise
\begin{align*}
 |\sqrt{-1}\partial\bar\partial G|_\varphi^2-\kappa(\Delta_\varphi G)^2+\kappa|\mathcal T(G)|_\varphi^2
 &\ge(1-2\kappa)|\sqrt{-1}\partial\bar\partial G|_\varphi^2+\kappa|\mathcal T(G)|_\varphi^2 ,
\end{align*}
where $1-2\kappa=(1-3a)/(1-a)>0$. By Cauchy--Schwarz,
\begin{align*}
 \frac1V\int_M|\partial G|_\varphi^2 e^{aG}\,\omega_\varphi^2
 &=-\frac{1}{aV}\int_M\Delta_\varphi G\, e^{aG}\,\omega_\varphi^2\\
 &\le\frac1a\left(\frac{2N_b}{V}\int_M
          |\sqrt{-1}\partial\bar\partial G|_\varphi^2 e^{aG}\,\omega_\varphi^2\right)^{1/2}.
\end{align*}
The coefficient available for $|\sqrt{-1}\partial\bar\partial G|_\varphi^2$
is $b_a=a(1+a)(1-2\kappa)>0$. To estimate the mixed product with
$P$, we use Cauchy--Schwarz pointwise followed by
$xy\le b_a x^2/4+y^2/b_a$. In particular,
\begin{align*}
 &\frac{a(1+a)}{V}\left|\int_M
       \langle P,\sqrt{-1}\partial\bar\partial G\rangle_\varphi e^{aG}\,\omega_\varphi^2\right|\\
 &\quad\le\frac{a(1+a)}{V}\int_M |P|_\varphi\,|\sqrt{-1}\partial\bar\partial G|_\varphi
                                 e^{aG}\,\omega_\varphi^2\\
 &\quad\le\frac{b_a}{4V}\int_M |\sqrt{-1}\partial\bar\partial G|_\varphi^2 e^{aG}\,\omega_\varphi^2
         +\frac{a^2(1+a)^2}{b_a V}\int_M |P|_\varphi^2 e^{aG}\,\omega_\varphi^2 .
\end{align*}
For the gradient term we use the same Young inequality to obtain
\begin{align*}
 &\frac{2a^3|c|}{(1-a)V}\int_M|\partial G|_\varphi^2 e^{aG}\,\omega_\varphi^2\\
 &\quad\le\frac{2\sqrt2\,a^2|c|\sqrt{N_b}}{1-a}
       \left(\frac1V\int_M |\sqrt{-1}\partial\bar\partial G|_\varphi^2
                                         e^{aG}\,\omega_\varphi^2\right)^{1/2}\\
 &\quad\le\frac{b_a}{4V}\int_M |\sqrt{-1}\partial\bar\partial G|_\varphi^2 e^{aG}\,\omega_\varphi^2
              +\frac{8a^4 c^2}{(1-a)^2 b_a}N_b .
\end{align*}
Each estimate uses $b_a/4$, leaving $b_a/2$ on the left. With
\[
 C_a=\frac{a^2(1+a)^2}{b_a},\qquad
 C_{a,c}=|ac(2c-\underline R)|+\frac{8a^4 c^2}{(1-a)^2 b_a}
\]
we thus obtain \eqref{fixed-weight-ineq} for
$\eta_a=\min\{b_a/2,a(1+a)\kappa\}$. In particular $C_a$ depends only on $a$.
\end{proof}

The error term in Lemma~\ref{fixed-weight} involves the inverse metric,
which we cannot yet bound pointwise. We choose local corrections that
make each weight small where its error occurs. To absorb the errors, we take second differences with respect to the corrections and sum over the charts.

\begin{proposition}\label{pos}
Let $\varphi$ solve \eqref{flow-pot} on a compact K\"ahler surface,
$0\le t<T<\infty$, and put $\rho=\omega_\varphi^2/\omega_g^2$.
For every fixed $0<a<1/3$,
\begin{equation}\label{gt-positive}
  \sup_{0\le t<T}\left(\frac{1}{V}\int_M\rho^{1+a}\,\omega_g^2+
                          \|\varphi(t)\|_\infty\right)<\infty .
\end{equation}
\end{proposition}
\begin{proof}
We fix $a\in(0,1/3)$ and take the constants $\eta_a,C_a$ from
Lemma~\ref{fixed-weight} before choosing the spatial corrections.

\paragraph{Step 1.}
We take $c=-K_0$ with $K_0$ large enough that
$\Ric_g+K_0\omega_g\ge0$. On a relatively compact
coordinate ball about each point we choose potentials $\psi_i,r_i$
for $\omega_g,\Ric_g$, smooth up to the boundary.
By adding a pluriharmonic function, we may remove the constant, linear and pure quadratic terms from the Taylor expansion of $\psi_i$.
In coordinates centred at the point we then have
$\psi_i(z)=g_{k\bar l}(0)z^k\bar z^l+O(|z|^3)$.
For $r$ sufficiently small, the remainder is bounded in absolute value by half the smallest eigenvalue times $|z|^2$. Thus $c_i|z|^2\le\psi_i\le C_i|z|^2$ on the ball.
For $0<t_i<c_i r^2/12$, $\psi_i>3t_i$ on $r/2\le|z|\le r$,
while $\{\psi_i<t_i\}$ contains the centre. The inner sets thus cover the manifold. We select a finite subcover and fix $0<\delta\le\min_i t_i$. On each ball we set
\begin{align*}
 b=b_{i,\xi}&=-\delta K_0+\sigma(s_{i,\xi}),\qquad
 s_{i,\xi}=K_0(t_i-\psi_i+\delta)-r_i+\xi,\\
 \xi&\in\{0,\pm\xi_1,\pm\xi_2\},\qquad \xi_j=\operatorname{Re} z^j,
\end{align*}
and extend $b$ by $-\delta K_0$. Here $\sigma$ is the convolution
of the positive part with a nonnegative even smooth mollifier of
mass one supported in $(-1,1)$. It is convex, has derivative in
$[0,1]$ and agrees with the positive part outside $[-1,1]$.
Indeed, for the mollifier $\zeta$,
$\sigma'(s)=\int_{-\infty}^s\zeta(y)\,dy$ and
$\sigma''(s)=\zeta(s)$, and $\int_{\mathbb R} y\zeta(y)\,dy=0$.
On the collar $t_i-\psi_i+\delta\le-t_i$, so $s_{i,\xi}<-1$ for
all large $K_0$ and the constant extension is smooth. In the chart,
$\sqrt{-1}\partial\bar \partial s_{i,\xi}=-K_0\omega_g-\Ric_g$
because $\xi$ is pluriharmonic. By the chain rule,
$\sqrt{-1}\partial\bar \partial b=\sigma'\sqrt{-1}\partial\bar \partial s_{i,\xi}+
i\sigma''\partial s_{i,\xi}\wedge\bar\partial s_{i,\xi}$, whence
\[
  P=(1-\sigma')(\Ric_g+K_0\omega_g)
            +i\sigma''\partial s_{i,\xi}\wedge\bar\partial s_{i,\xi}\ge0.
\]
The derivatives of $s_{i,\xi}$ through order two are $O(1+K_0)$
relative to $\omega_g$. Since $0\le\sigma'\le1$ and
$0\le\sigma''\le\|\zeta\|_\infty$, we have
\[
 |P|_g\le |\Ric_g|_g
    +\sqrt2 K_0+\|\zeta\|_\infty|\partial s_{i,\xi}|_g^2
 \le C(1+K_0)^2 .
\]
If $s_{i,\xi}\ge1$, then $\sigma'=1$ and $\sigma''=0$, so $P=0$.
Thus wherever $P\ne0$ in the chart we have $b\le-\delta K_0+\sigma(1)$,
and outside the chart $b=-\delta K_0$. On the inner set
$\{\psi_i<t_i\}$ we have $s_{i,\xi}\ge\delta K_0-C>1$, whence
$b=K_0(t_i-\psi_i)-r_i+\xi\ge-C$. All constants here are uniform
over the finite collection of shifts and charts.

\paragraph{Step 2.}
On the inner set let $G$ correspond to the zero shift on the chosen
chart. There the shift $s\xi_j$ replaces $G$ by $G+s\xi_j$ for
$s=0,\pm1$. In the notation of Lemma~\ref{fixed-weight}, the tensor after the shift has the expansion
\begin{align*}
 \mathcal T(G+s\xi_j)
 &=\mathcal T(G)+s\bar\partial\nabla^{1,0}\xi_j\\
 &\quad+as\big(\bar\partial\xi_j\otimes\nabla^{1,0}G
                +\bar\partial G\otimes\nabla^{1,0}\xi_j\big)
       +as^2\bar\partial\xi_j\otimes\nabla^{1,0}\xi_j .
\end{align*}
In the second difference we can omit the constant and linear parts, so
\[
 \mathcal T(G+\xi_j)+\mathcal T(G-\xi_j)-2\mathcal T(G)
       =2a\bar\partial\xi_j\otimes\nabla^{1,0}\xi_j .
\]
All the weights have the common factor $e^{a(F-K_0\varphi)}$.
We compare the remaining factors $e^{ab}$ first.
Since $|\nabla^{1,0}\xi_j|_\varphi=|\partial\xi_j|_\varphi$,
$1^2+1^2+(-2)^2=6$ and $b_{i,s\xi_j}\ge-C$ on the inner set,
\begin{align*}
 4a^2|\partial\xi_j|_\varphi^4
 &\le6\sum_{s=0,\pm1}|\mathcal T(G+s\xi_j)|_\varphi^2\\
 &\le6e^{aC}\sum_{s=0,\pm1} e^{ab_{i,s\xi_j}}|\mathcal T(G+s\xi_j)|_\varphi^2 .
\end{align*}
Since $\partial\xi_j=dz^j/2$, the two covectors
$\partial\xi_1,\partial\xi_2$ form a uniformly conditioned basis
relative to $\omega_g$. In particular, after taking the $\omega_\varphi$-trace we have
\[
    \Xi^2\le C\sum_{j=1}^2|\partial\xi_j|_\varphi^4,\qquad
                            \Xi=\operatorname{tr}_\varphi\omega_g .
\]
Indeed $\omega_g\le C\sum_{j=1}^2 \sqrt{-1}\partial\xi_j\wedge\bar\partial\xi_j$,
so we obtain the asserted bound by taking the trace and using $(x+y)^2\le2(x^2+y^2)$.
In the sum over $j=1,2$, the zero shift occurs twice.
The inner sets cover $M$. At each point, we choose one of the charts
whose inner set contains it and enlarge the sum to all charts
and shifts. We conclude that
\[
 \Xi^2\le C_a'\sum_b e^{ab}|\mathcal T(G)|_\varphi^2 ,
\]
where in each summand $G=F-K_0\varphi+b$ and $P$ below is the
form associated with the same correction $b$.
In an $\omega_\varphi$-unitary frame diagonalizing $\omega_g$ with eigenvalues
$\lambda_i$, the two norms are related by
\[
 \sum_{i,j}\frac{|P_{i\bar j}|^2}{\lambda_i\lambda_j}
   =|P|_g^2\le C(1+K_0)^4,\qquad
 |P|_\varphi^2\le C(1+K_0)^4\sum_{i,j}\lambda_i\lambda_j
              =C(1+K_0)^4\Xi^2 .
\]
On the complement of the chart the correction is constant and
$P=\Ric_g+K_0\omega_g$, so the same bound holds there.
Wherever $P\ne0$, we have $e^{ab}\le e^a e^{-a\delta K_0}$ by Step~1.
At each point we can find an inner chart in which all five shifts satisfy $b\ge-C$, independently of $K_0$.
Thus, summing over the fixed finite family of corrections,
\begin{align*}
 \sum_b e^{ab}|P|_\varphi^2
 &\le C(1+K_0)^4e^{-a\delta K_0}\Xi^2\\
 &\le C_a''(1+K_0)^4e^{-a\delta K_0}
                   \sum_b e^{ab}|\mathcal T(G)|_\varphi^2 .
\end{align*}
\paragraph{Step 3.}
All constants in the last pointwise comparison are independent of
$K_0$. Since $4\log(1+K_0)-a\delta K_0\to-\infty$, we can
impose all the lower bounds in Step~1 and also choose
\[
 C_a C_a''(1+K_0)^4e^{-a\delta K_0}\le\eta_a/2 ,
\]
where $C_a$ is the coefficient in \eqref{fixed-weight-ineq}. With
this single choice of $K_0$ the corrections are fixed in time.
After multiplication by $e^{a(F-K_0\varphi)}$, the weight in each summand is $e^{aG}$. We integrate the resulting inequality to obtain
\[
 \frac{C_a}{V}\sum_b\int_M |P|_\varphi^2 e^{aG}\,\omega_\varphi^2
 \le\frac{\eta_a}{2V}\sum_b\int_M|\mathcal T(G)|_\varphi^2 e^{aG}\,\omega_\varphi^2 .
\]
After absorption we may also replace the coefficient of $|\sqrt{-1}\partial\bar\partial G|_\varphi^2$ by $\eta_a/2$. It follows that
\begin{align*}
 \frac{d}{dt}\sum_b N_b
 &+\frac{\eta_a}{2V}\sum_b\int_M
     \bigl(|\sqrt{-1}\partial\bar\partial G|_\varphi^2+|\mathcal T(G)|_\varphi^2\bigr)
                                      e^{aG}\,\omega_\varphi^2
 \le C_{a,K_0}\sum_b N_b .
\end{align*}
We discard the nonnegative term and use the integrating factor $e^{-C_{a,K_0}t}$ to obtain
\[
 \frac{d}{dt}\left(e^{-C_{a,K_0}t}\sum_b N_b(t)\right)\le0,\qquad
 \sum_b N_b(t)\le e^{C_{a,K_0}T}\sum_b N_b(0) .
\]
Each initial value
\[
 N_b(0)=\frac1V\int_M
 \exp\!\big(a(F(0)-K_0\varphi_0+b)\big)\,\omega_{\varphi_0}^2,
 \qquad F(0)=\log\frac{\omega_{\varphi_0}^2}{\omega_g^2},
\]
is finite by smoothness and compactness. On the inner sets
$-K_0\varphi+b\ge-C_{K_0}$ by Proposition~\ref{material}, hence
\[
 \frac{1}{V}\int_M \rho^{1+a}\,\omega_g^2=\frac{1}{V}\int_M e^{aF}\,\omega_\varphi^2
                    \le C_{a,K_0}\sum_b N_b .
\]
We can now apply Ko{\l}odziej~\cite{Kol} with exponent $1+a$ to obtain $\|\varphi-\sup_M\varphi\|_\infty\le C$.
With $\nu_g$ a probability measure,
\[
 \|\varphi\|_\infty
 \le\operatorname{osc}_M\varphi+
       \left|\frac{1}{V}\int_M\varphi\,\omega_g^2\right|
 \le\operatorname{osc}_M\varphi+\|\varphi\|_{2,\nu_g}.
\]
For the last term we appeal to Proposition~\ref{material}.
\end{proof}

\subsection{A modulus of continuity in time for the potential}\label{sec:aux}

In this subsection we estimate how much the potential can change
over a short time interval. For this purpose we combine the Mabuchi distance estimate with a barrier on sets of small volume. In Subsection~\ref{sec:time} we shall use the resulting modulus of continuity to choose the truncation level.

Following the auxiliary equation method of Guo--Phong--Tong~\cite{GPT}
and the local volume comparison of Guo--Song~\cite{GS},
we concentrate mass on a compact subset of a small open set.
This makes the trace of the auxiliary metric large on the compact
set while the height of its potential grows only logarithmically.
We will use the same barrier in Subsection~\ref{sec:levels}.

\begin{auxlemma}\label{small-barrier}
Let $\omega_\varphi$ be a smooth K\"ahler metric with
$\|\rho\|_{p_0,\nu_g}+\operatorname{osc}\varphi\le K$, $p_0>1$.
Let $S\subset\Omega\subset M$ with $S$ compact, $\Omega$ open,
and $\nu_\varphi(\Omega)\le m$ for some $0<m\le1/8$.
There is a smooth function $B$ on $M$ such that
\begin{equation}\label{small-barrier-est}
 1\le B\le C\log(e/m)\quad\text{on }M,\qquad
 -\Delta_\varphi B\ge \frac{1}{\sqrt{2m}}\quad\text{on }S,
\end{equation}
where $C=C(M,\omega_g,p_0,K)$.
\end{auxlemma}
\begin{proof}
We first estimate the height of an auxiliary potential, then
choose its density to obtain the lower bound for $-\Delta_\varphi B$.

\paragraph{Step 1.}
For the given $p_0>1$, let $k>0$
be smooth with $\frac{1}{V}\int_M k\,\omega_g^2=1$, and let
$\omega_\psi^2=k\omega_g^2$, $\omega_\psi>0$, $\sup_M\psi=0$.
Then, with $C$ depending only on $(M,\omega_g)$ and $p_0$,
\begin{equation}\label{gt-height}
          \|\psi\|_\infty\le C(1+\log\|k\|_{p_0,\nu_g}).
\end{equation}
By exponential integrability we can choose $\lambda$ so that the restriction of $k$ to $\{\psi<-\lambda\}$ has bounded $L^{p'}$ norm for some $1<p'<p_0$. On this set we increase the density and construct a bounded comparison potential to estimate the minimum of $\psi$ from below. More precisely, by Tian~\cite{Tian} in the fixed-class formulation of Li~\cite[Theorem~1.1]{Li}, we have
$\frac{1}{V}\int_M e^{-\gamma\psi}\omega_g^2\le C$ for uniform
$\gamma>0$ and $C\ge1$. On $\{\psi<-\lambda\}$ the integrand is at
least $e^{\gamma \lambda}$, hence $\nu_g\{\psi<-\lambda\}\le Ce^{-\gamma \lambda}$.
With $p'=(1+p_0)/2$, we apply H\"older's inequality with exponents $p_0/p'$ and $p_0/(p_0-p')$ and take the $p'$-th root to obtain
\[
  \|k\mathbf1_{\{\psi<-\lambda\}}\|_{p',\nu_g}
     \le \|k\|_{p_0,\nu_g}(Ce^{-\gamma \lambda})^{1/p'-1/p_0}.
\]
Since $\|k\|_{p_0,\nu_g}\ge\|k\|_{1,\nu_g}=1$ and $1/p'-1/p_0>0$, we may choose
\[
 \lambda=\frac{\log C}{\gamma}
       +\frac{\log(8\|k\|_{p_0,\nu_g})}{\gamma(1/p'-1/p_0)}
\]
so that the right-hand side is $1/8$ and
$\lambda\le C_{p_0}(1+\log\|k\|_{p_0,\nu_g})$.
Let $0\le\chi\le1$ be a smooth cutoff supported in $\psi<-\lambda$
and equal to one on $\psi\le-\lambda-1$. The density
$k'=1-\frac{4}{V}\int_M\chi k\,\omega_g^2+4\chi k$ has mass one, is at least
$1/2$ and satisfies $\|k'\|_{p',\nu_g}\le1+4/8$, since
$\|\chi k\|_{1,\nu_g}\le\|\chi k\|_{p',\nu_g}\le1/8$. By the theorem of Yau~\cite{Yau} and the estimate of Ko{\l}odziej~\cite{Kol},
the solution $\omega_\zeta^2=k'\omega_g^2$, $\sup_M\zeta=0$, satisfies
$-C\le\zeta\le0$. At a minimum of $\psi-\zeta$ we have
$\sqrt{-1}\partial\bar \partial(\psi-\zeta)\ge0$. The two eigenvalues of
$\omega_\psi$ relative to $\omega_\zeta$ are therefore at least
one, so $k/k'\ge1$.
If $\psi\le-\lambda-1$ there, then $k'\ge1/2+4k>k$, a contradiction.
Since $\zeta\le0$, we have $\min_M(\psi-\zeta)\ge-\lambda-1$,
and so $\psi\ge-\lambda-1-C$. This proves \eqref{gt-height}.

\paragraph{Step 2.}
We choose a smooth function $0\le\chi\le1$ supported in $\Omega$
and equal to one near $S$. For this cutoff we set
\[
 s=\frac{1}{V}\int_M\chi\,\omega_\varphi^2,\qquad
 k=1+\frac{\chi\rho-s}{2m}.
\]
Since $0\le s\le m$ and $\frac{1}{V}\int_M\chi\rho\,\omega_g^2=s$,
\[
 \frac{1}{V}\int_M k\,\omega_g^2=1+\frac{s-s}{2m}=1,\qquad
 k\ge1-\frac{s}{2m}\ge\frac12,\qquad
 \|k\|_{p_0,\nu_g}\le 1+\frac{K}{2m}.
\]
By Yau~\cite{Yau} we can take the smooth solution of
$\omega_\psi^2=k\omega_g^2$ with $\omega_\psi>0$ and
$\sup_M\psi=0$. The desired barrier is
$B=1+\sup_M(\psi-\varphi)-(\psi-\varphi)$. By \eqref{gt-height},
\[
 1\le B\le1+\operatorname{osc}\psi+\operatorname{osc}\varphi
 \le C\big(1+\log(1+K/(2m))\big)\le C'\log(e/m).
\]
Since $-\sqrt{-1}\partial\bar \partial B=\omega_\psi-\omega_\varphi$,
we take the trace and apply the arithmetic--geometric mean inequality to the two eigenvalues of $\omega_\varphi^{-1}\omega_\psi$. On $S$ we obtain
\[
 -\Delta_\varphi B=\operatorname{tr}_\varphi\omega_\psi-2
       \ge 2\sqrt{k/\rho}-2
       \ge \frac{\sqrt2-2\sqrt m}{\sqrt m}\ge\frac1{\sqrt{2m}} .
\]
Indeed $\chi=1$ on $S$, so $k/\rho\ge1/(2m)$, and
$2\sqrt m\le1/\sqrt2$ for $m\le1/8$.
\end{proof}

By Darvas's comparison we can estimate the volume of the set where the difference of two potentials exceeds a prescribed level. On this set we subtract a multiple of the barrier and apply the maximum principle to bound the excess. The reverse inequality follows by interchanging the potentials.

\begin{proposition}\label{mod}
Let $\omega_\varphi,\omega_\psi$ be smooth K\"ahler metrics in $[\omega_g]$
with densities $\rho_\eta=\omega_\eta^2/\omega_g^2$ satisfying
$\|\rho_\eta\|_{p_0,\nu_g}\le K$ for $\eta=\varphi,\psi$ and some $p_0>1$.
We write $\delta=\|\psi-\varphi\|_{2,\nu_\varphi+\nu_\psi}$. If $0<\delta\le1/2$, then
\begin{equation}\label{two-slice-est}
 \|\psi-\varphi\|_\infty\le C\sqrt{\delta\log(e/\delta)},
 \qquad C=C(M,\omega_g,p_0,K).
\end{equation}
In particular, if $\varphi$ solves \eqref{flow-pot} on a compact
K\"ahler surface for $0\le t<T<\infty$, then for $0<h\le1/2$
and $0\le t<t+h<T$,
\begin{equation}\label{modulus}
    \|\varphi(t+h)-\varphi(t)\|_\infty\le C\sqrt{h\log(e/h)} .
\end{equation}
Here the constant in \eqref{modulus} depends only on $M,g,\varphi_0$ and $T$.
\end{proposition}
\begin{proof}
We first estimate the difference between the two potentials at an
arbitrary level. To apply this estimate to two time slices of the
flow, we choose the level so that the error from the barrier is
of the same order as the level itself.

\paragraph{Step 1.}
For $\eta=\varphi,\psi$, subtracting $\sup_M\eta$ leaves
$\omega_\eta$ and $\rho_\eta$ unchanged. Since
$\frac1V\int_M\rho_\eta\,\omega_g^2=1$, we may apply Ko{\l}odziej~\cite{Kol} or \eqref{gt-height} to the normalized potential. In either case,
\[
 \operatorname{osc}_M\eta
 =\|\eta-\sup_M\eta\|_\infty
 \le C(M,\omega_g,p_0)(1+\log K).
\]
Thus both metrics satisfy the hypotheses of Lemma~\ref{small-barrier}
with a common constant depending only on $M,\omega_g,p_0,K$.
We use the original potentials in all differences below, since
normalizing them separately could change $\delta$.

By definition,
\[
 \delta^2=\frac1V\int_M(\psi-\varphi)^2\,\omega_\varphi^2
          +\frac1V\int_M(\psi-\varphi)^2\,\omega_\psi^2 .
\]
We fix $\lambda>0$ such that $m=\delta^2/\lambda^2\le1/8$, and set
\[
 \Omega=\{\psi-\varphi>\lambda\},\qquad
 S=\{\psi-\varphi\ge2\lambda\}.
\]
By continuity, $S$ is a compact subset of the open set $\Omega$.
Moreover,
\[
 \lambda^2\nu_\varphi(\Omega)
 \le\frac1V\int_\Omega(\psi-\varphi)^2\,\omega_\varphi^2
 \le\delta^2 .
\]
Hence $\nu_\varphi(\Omega)\le m$. If $S$ is empty, the stronger
upper bound $\sup_M(\psi-\varphi)\le2\lambda$ already holds.
Otherwise we use the barrier $B$ from Lemma~\ref{small-barrier}
for the metric $\omega_\varphi$ and the sets $S\subset\Omega$.

The $g_\varphi$-trace of $\sqrt{-1}\partial\bar\partial(\psi-\varphi)=\omega_\psi-\omega_\varphi$ satisfies
\[
 \Delta_\varphi(\psi-\varphi)
 =\operatorname{tr}_\varphi\omega_\psi-2\ge-2,
\]
since $\omega_\psi$ is positive and the complex dimension is two.
By \eqref{small-barrier-est}, on $S$ we therefore have
\[
 \Delta_\varphi(\psi-\varphi-3\sqrt{2m}\,B)
 \ge -2+3\sqrt{2m}\,\frac1{\sqrt{2m}}=1 .
\]
At a maximum on $M$ the complex Laplacian is nonpositive.
Consequently every maximum point of the modified difference lies
outside $S$, where $\psi-\varphi<2\lambda$ and $B\ge1$. It follows
that for every $x\in M$,
\begin{align*}
 (\psi-\varphi)(x)
 &\le \max_M(\psi-\varphi-3\sqrt{2m}\,B)+3\sqrt{2m}\,B(x)\\
 &\le 2\lambda+C\sqrt m\log(e/m).
\end{align*}
For the reverse inequality we use the second integral in $\delta^2$ to obtain
\[
 \nu_\psi\{\varphi-\psi>\lambda\}
 \le\frac{1}{V\lambda^2}\int_M(\varphi-\psi)^2\,\omega_\psi^2
 \le m .
\]
Since $\Delta_\psi(\varphi-\psi)=\operatorname{tr}_\psi\omega_\varphi-2
\ge-2$, we obtain the same bound for $\sup_M(\varphi-\psi)$ by using the barrier for $\omega_\psi$. Thus
\[
 \|\psi-\varphi\|_\infty
 \le 2\lambda+C\frac{\delta}{\lambda}
       \log\!\left(\frac{e\lambda^2}{\delta^2}\right)
 \qquad\text{whenever }\delta^2/\lambda^2\le1/8 .
\]

\paragraph{Step 2.}
For $0<\delta\le1/8$ we choose
\[
 \lambda=\sqrt{\delta\log(e/\delta)},\qquad
 m=\frac{\delta}{\log(e/\delta)}\le\delta\le1/8 .
\]
Since $\log(e/\delta)\ge1$ and $\log x\le x$ for $x>0$,
\begin{align*}
 \sqrt m\log(e/m)
 &=\sqrt{\frac{\delta}{\log(e/\delta)}}
   \big(\log(e/\delta)+\log\log(e/\delta)\big)\\
 &\le2\sqrt{\delta\log(e/\delta)}=2\lambda .
\end{align*}
Thus \eqref{two-slice-est} follows from Step~1 in this range.

For $1/8<\delta\le1/2$, we use $\nu_\varphi(M)=1$ to write
\[
 \min_M|\psi-\varphi|^2
 \le\frac1V\int_M|\psi-\varphi|^2\,\omega_\varphi^2\le\delta^2 .
\]
Let $x_0$ be a point realizing this minimum. For every $x\in M$,
\begin{align*}
 |(\psi-\varphi)(x)|
 &\le |(\psi-\varphi)(x_0)|+|\psi(x)-\psi(x_0)|
                         +|\varphi(x)-\varphi(x_0)|\\
 &\le\delta+\operatorname{osc}_M\psi+\operatorname{osc}_M\varphi
 \le C .
\end{align*}
Since $\sqrt{\delta\log(e/\delta)}\ge1/\sqrt8$, the estimate \eqref{two-slice-est} holds throughout the stated range after an increase in the constant.

\paragraph{Step 3.}
From Proposition~\ref{pos} with $a=1/4$, we obtain, on raising the integral in \eqref{gt-positive} to the power $4/5$,
\[
 \sup_{0\le s<T}\|\rho_{\varphi(s)}\|_{5/4,\nu_g}
 =\sup_{0\le s<T}
 \left(\frac1V\int_M\rho_{\varphi(s)}^{5/4}\,\omega_g^2\right)^{4/5}
 \le K .
\]
We may therefore use the same constant in \eqref{two-slice-est}
for all pairs of time slices. For $0<h\le1/2$ and $0\le t<t+h<T$,
we have by Lemma~\ref{lem:darvas-endpoint} and \eqref{speed}
\begin{align*}
 \delta
 &=\|\varphi(t+h)-\varphi(t)\|_{2,\nu_{\varphi(t)}+\nu_{\varphi(t+h)}}\\
 &\le C d_2(\varphi(t),\varphi(t+h))
 \le C\int_t^{t+h}\sqrt{E(s)}\,ds
 \le C\sqrt{E(0)}\,h .
\end{align*}
For convenience we take $C_0=\max\{1,C\sqrt{E(0)}\}$. If $\delta=0$, the potentials
agree everywhere by continuity and positivity of the volume forms.
If $0<\delta\le C_0h\le1/2$, the function $x\mapsto x\log(e/x)$
is increasing on $(0,1]$ because its derivative is $-\log x$.
Consequently, by \eqref{two-slice-est},
\begin{align*}
 \|\varphi(t+h)-\varphi(t)\|_\infty^2
 &\le C\delta\log(e/\delta)\\
 &\le CC_0h\log(e/(C_0h))\le CC_0h\log(e/h).
\end{align*}
Finally, if $C_0h>1/2$, then $h\log(e/h)\ge h>1/(2C_0)$.
Using the uniform potential bound in Proposition~\ref{pos}, we get
\[
 \|\varphi(t+h)-\varphi(t)\|_\infty
 \le 2\sup_{0\le s<T}\|\varphi(s)\|_\infty
 \le C\sqrt{2C_0}\sqrt{h\log(e/h)} .
\]
This proves \eqref{modulus} with a constant depending only on
$M,g,\varphi_0$ and $T$.
\end{proof}

\section{Logarithmic moments of the scalar curvature}\label{sec:moments}

In this section we bound all logarithmic moments of the scalar
curvature uniformly along a smooth solution of \eqref{flow-pot}
on $[0,T)$, where $0<T<\infty$, without assuming a smooth limit at $T$. To control the curvature tail, we combine a variational estimate with a comparison to weak geodesics. The desired decay follows after averaging over intervals with a common endpoint.

\subsection{A variational estimate for the curvature tail}\label{sec:variational}
In this subsection we bound the curvature tail at the end of a short
interval in terms of the initial excess and the energy lost along the
flow. To do so, we estimate the time variation of a variational minimum
and bound its initial value by weighted truncation.

For the variational argument, we first record the contraction properties
of the resolvent and two equivalent formulas for the quadratic penalty.

\begin{auxlemma}\label{resolvent-slice}
On a fixed smooth time slice we write
\[
 \mathcal B_t(u,v)=\frac{1}{V}\int_M
      \langle\nabla u,\nabla v\rangle_\varphi\,\omega_\varphi^2,
 \qquad \mathcal B_t(v)=\mathcal B_t(v,v).
\]
For every $A>0$ and $v\in L^2(\nu_\varphi)$, there exists a unique
$u=\mathcal R_Av\in W^{1,2}(M)$ satisfying
\begin{equation}\label{res-eqn}
 \langle u,z\rangle_{\nu_\varphi}+A^{-1}\mathcal B_t(u,z)
                  =\langle v,z\rangle_{\nu_\varphi}\qquad(z\in W^{1,2}(M)).
\end{equation}
The operator $\mathcal R_A=(I+L/A)^{-1}$ is self-adjoint on
$L^2(\nu_\varphi)$ and satisfies
\begin{equation}\label{resolvent-bounds}
 \|u\|_{2,\nu_\varphi}^2+A^{-1}\mathcal B_t(u)
 \le\|v\|_{2,\nu_\varphi}^2,\qquad
 \|u\|_\infty\le\|v\|_\infty\quad\text{if }v\in L^\infty(M).
\end{equation}
For $v\in W^{1,2}(M)$ we define
\begin{equation}\label{penalty}
 P_A(v)=\|v-\mathcal R_Av\|_{2,\nu_\varphi}^2
          +A^{-1}\mathcal B_t(v-\mathcal R_Av).
\end{equation}
Then
\begin{equation}\label{penalty-id}
 P_A(v)=A^{-1}\mathcal B_t(v,v-u)
       =A^{-1}\mathcal B_t(v)-\langle v,v-u\rangle_{\nu_\varphi}.
\end{equation}
\end{auxlemma}
\begin{proof}
On this slice the form on the left of \eqref{res-eqn} is continuous
and its value on $(z,z)$ is at least
\[
 \min\{1,A^{-1}\}
 \big(\|z\|_{2,\nu_\varphi}^2+\|\nabla z\|_{2,\nu_\varphi}^2\big).
\]
The right side is continuous by Cauchy--Schwarz. By the Lax--Milgram theorem there is a unique weak solution, which satisfies $Lu=A(v-u)$ in distributions. For $v_1,v_2\in L^2(\nu_\varphi)$
we put $u_i=\mathcal R_Av_i$. We test the two equations against $u_2$ and $u_1$, respectively, and obtain
\[
 \langle v_1,u_2\rangle_{\nu_\varphi}
 =\langle u_1,u_2\rangle_{\nu_\varphi}+A^{-1}\mathcal B_t(u_1,u_2)
 =\langle u_1,v_2\rangle_{\nu_\varphi}.
\]
With $z=u$ in \eqref{res-eqn} we obtain
\[
 \|u\|_{2,\nu_\varphi}^2+A^{-1}\mathcal B_t(u)
      =\langle v,u\rangle_{\nu_\varphi}\le\|v\|_{2,\nu_\varphi}\|u\|_{2,\nu_\varphi} .
\]
Since the Dirichlet term is nonnegative,
$\|u\|_{2,\nu_\varphi}\le\|v\|_{2,\nu_\varphi}$, including when $u=0$.
On substitution we obtain the first bound in \eqref{resolvent-bounds}. By the symmetry identity above, the resolvent is self-adjoint.

For bounded $v$, we may use the Sobolev chain rule to justify the test
$z=(u-\|v\|_\infty)_+$. Its gradient equals $\nabla u$ on
$\{u>\|v\|_\infty\}$ and vanishes almost everywhere elsewhere.
Thus $\mathcal B_t(u,z)=\mathcal B_t(z)$ and $(u-v)z\ge z^2$.
Consequently
\[
 0=\langle u-v,z\rangle_{\nu_\varphi}+A^{-1}\mathcal B_t(u,z)
   \ge\|z\|_{2,\nu_\varphi}^2+A^{-1}\mathcal B_t(z).
\]
Thus $u\le\|v\|_\infty$. With $-v$ in place of $v$, we similarly obtain
$u\ge-\|v\|_\infty$.

For $v\in W^{1,2}(M)$ both $v-u$ and $v$ are admissible tests.
With $v-u$ and $v$ as successive tests in \eqref{res-eqn}, we find
\[
 A^{-1}\mathcal B_t(u,v-u)=\|v-u\|_{2,\nu_\varphi}^2,\qquad
 A^{-1}\mathcal B_t(u,v)=\langle v-u,v\rangle_{\nu_\varphi}.
\]
Consequently,
\begin{align*}
 P_A(v)
 &=A^{-1}\big(\mathcal B_t(u,v-u)+\mathcal B_t(v-u,v-u)\big)\\
 &=A^{-1}\mathcal B_t(v,v-u)\\
 &=A^{-1}\mathcal B_t(v)-\langle v,v-u\rangle_{\nu_\varphi},
\end{align*}
as claimed.
\end{proof}

For $A\ge1$ we consider the minimum
\begin{equation}\label{minimum}
 Y_A(t)=\inf_{v\in W^{1,2}(M)\cap L^\infty(M)}
    \left\{\|f-v\|_{2,\nu_\varphi}^2+P_A(v)+A^{-2}\|v\|_\infty^2\right\}.
\end{equation}
Here $P_A$ and $\mathcal R_A$ are evaluated on the slice at time $t$.
We compare this minimum with the part of the Calabi energy above
a threshold $\lambda>0$,
\[
 Q(\lambda,t)=\frac{1}{V}\int_{\{|f(t)|>\lambda\}}
              f(t)^2\,\omega_{\varphi(t)}^2 .
\]
For $0\le s\le t<T$, we denote the energy lost over $[s,t]$ by
$\Lambda(s,t)=E(s)-E(t)=\int_s^t\mathcal S(r)\,dr$.

We control the size of the minimizer directly through the supremum penalty. To estimate its Laplacian as well, we vary the minimizer toward a resolvent average.
To estimate the change in the minimum we hold the optimizing
function fixed and differentiate the resolvent through its
Dirichlet form.

\begin{auxlemma}\label{propagation}
For $A\ge1$ the infimum in \eqref{minimum} is attained at a unique
$v\in W^{2,2}(M)\cap L^\infty(M)$. With $C_0=2(1+\sqrt{E(0)})$,
\begin{align}
 Q(C_0A,t)&\le4Y_A(t),\qquad 0\le Y_A(t)\le E(t),\label{tail-min}\\
 \|v\|_\infty&\le A\sqrt{Y_A(t)},\qquad
 \|Lv\|_{2,\nu_\varphi}\le2A\sqrt{Y_A(t)} .\label{min-reg}
\end{align}
For $0\le s\le t<T$ and $A\ge1$ fixed, we have
\begin{equation}\label{propagation-est}
 \sqrt{Y_A(t)+\Lambda(s,t)}
 \le \sqrt{Y_A(s)}+CA\int_s^t\sqrt{\mathcal S(r)}\,dr .
\end{equation}
The constant is independent of $A,s,t$.
\end{auxlemma}
\begin{proof}
To estimate the derivative of $E-Y_A$, we first establish the
required bounds for a minimizing test.

\paragraph{Step 1.}
On a fixed time slice we write $u=\mathcal R_Av$ for each competitor
$v$. By Lemma~\ref{resolvent-slice}, \eqref{penalty-id} holds. For the zero test the objective equals the energy, so $0\le Y_A\le\|f\|_{2,\nu_\varphi}^2=E$.
We choose a minimizing sequence
with objective at most $E+1$. Each member $v$ satisfies
\begin{align*}
 \|v\|_{2,\nu_\varphi}&\le\sqrt E+\sqrt{E+1},\qquad
 \|v\|_\infty\le A\sqrt{E+1},\\
 A^{-1}\mathcal B_t(v)
 &=P_A(v)+\langle v,v-u\rangle_{\nu_\varphi}
   \le E+1+\|v\|_{2,\nu_\varphi}\sqrt{E+1},
\end{align*}
where $\|v-u\|_{2,\nu_\varphi}^2\le P_A(v)$. Thus we have a weakly convergent
subsequence in $W^{1,2}$ for fixed $A$. Since $A\ge1$, it follows from \eqref{resolvent-bounds} after multiplication by $A$ that
\[
 \|\mathcal R_Av\|_{2,\nu_\varphi}^2+
 \|\nabla\mathcal R_Av\|_{2,\nu_\varphi}^2
 \le A\|v\|_{2,\nu_\varphi}^2 .
\]
Thus $v\mapsto v-\mathcal R_Av$ is bounded and linear on $W^{1,2}$,
so the sum of squares in \eqref{penalty} is weakly lower
semicontinuous. The sublevels of the extended $L^\infty$ norm are
convex and closed in $L^2$, since any strongly convergent sequence
has a subsequence converging almost everywhere. They are therefore
weakly closed in $L^2$, and weak convergence in $W^{1,2}$ implies
weak convergence in $L^2$.
By weak compactness and lower semicontinuity the minimum is attained. The minimizer is unique
by strict convexity of $\|f-v\|_{2,\nu_\varphi}^2$. Now $Y_A\le E\le E(0)$ and
$\|v\|_\infty\le A\sqrt{Y_A}\le A\sqrt{E(0)}$. On
$\{|f|>C_0A\}$ we have $|v|\le |f|/2$, so
\[
 Q(C_0A,t)\le\frac4V\int_{\{|f|>C_0A\}}|f-v|^2\,\omega_\varphi^2
           \le4\|f-v\|_{2,\nu_\varphi}^2\le4Y_A .
\]

We take $h\in W^{1,2}$ with $\|h\|_\infty\le\|v\|_\infty$ and let
$v_\theta=v+\theta(h-v)$, $0\le\theta\le1$.
Since $\|v_\theta\|_\infty\le\|v\|_\infty$, we have by minimality
$\|f-v_\theta\|_{2,\nu_\varphi}^2+P_A(v_\theta)\ge\|f-v\|_{2,\nu_\varphi}^2+P_A(v)$.
For the penalty, linearity and self-adjointness imply
\begin{align*}
 \left.\frac12\frac{d}{d\theta}\right|_{0+}
 \langle v_\theta,(I-\mathcal R_A)v_\theta\rangle_{\nu_\varphi}
 &=\tfrac12\langle h-v,v-u\rangle_{\nu_\varphi}
 +\tfrac12\langle v,(I-\mathcal R_A)(h-v)\rangle_{\nu_\varphi}\\
 &=\langle v-u,h-v\rangle_{\nu_\varphi}.
\end{align*}
By \eqref{penalty-id}, we need only differentiate the two quadratic terms. Thus
\begin{align*}
 0&\le\left.\frac12\frac{d}{d\theta}\right|_{0+}
       \big(\|f-v_\theta\|_{2,\nu_\varphi}^2+P_A(v_\theta)\big)\\
  &=\langle v-f,h-v\rangle_{\nu_\varphi}
    +A^{-1}\mathcal B_t(v,h-v)-\langle v-u,h-v\rangle_{\nu_\varphi}\\
  &=A^{-1}\mathcal B_t(v,h-v)-\langle f-u,h-v\rangle_{\nu_\varphi}.
\end{align*}
In particular,
\[
 \mathcal B_t(v,v-h)\le A\langle f-u,v-h\rangle_{\nu_\varphi}.
\]
In particular, we may take $h=(I+\epsilon L)^{-1}v=\mathcal R_{1/\epsilon}v$ for
$\epsilon>0$. Lemma~\ref{resolvent-slice} applies even when
$1/\epsilon<1$, and $\|h\|_\infty\le\|v\|_\infty$ makes this test
admissible. Since $v-h=\epsilon Lh$
and $Lh=(v-h)/\epsilon\in W^{1,2}$, we have
\[
 \epsilon^{-1}\mathcal B_t(v,v-h)
 =\mathcal B_t(h,Lh)+\epsilon\mathcal B_t(Lh)
 =\|Lh\|_{2,\nu_\varphi}^2+\epsilon\mathcal B_t(Lh).
\]
On the right we write $f-u=(f-v)+(v-u)$ and estimate
\[
 \|Lh\|_{2,\nu_\varphi}^2+\epsilon\mathcal B_t(Lh)
 \le A\big(\|f-v\|_{2,\nu_\varphi}+\|v-u\|_{2,\nu_\varphi}\big)\|Lh\|_{2,\nu_\varphi}
 \le 2A\sqrt{Y_A}\,\|Lh\|_{2,\nu_\varphi} .
\]
Thus $\|Lh\|_{2,\nu_\varphi}\le2A\sqrt{Y_A}$, including the case $Lh=0$.
In particular, $\|h-v\|_{2,\nu_\varphi}=\epsilon\|Lh\|_{2,\nu_\varphi}
\le2\epsilon A\sqrt{Y_A}\to0$ as $\epsilon\downarrow0$.
By weak compactness in $L^2$ we may choose $\epsilon_j\downarrow0$ so
that $Lh_j\rightharpoonup w$ for $h_j=(I+\epsilon_j L)^{-1}v$.
Then, for each smooth $\eta$,
\[
 \langle w,\eta\rangle_{\nu_\varphi}
 =\lim_{j\to\infty}\langle h_j,L\eta\rangle_{\nu_\varphi}
 =\langle v,L\eta\rangle_{\nu_\varphi}.
\]
Hence $Lv=w$ distributionally, and \eqref{min-reg} follows by lower semicontinuity. By elliptic regularity on this fixed smooth slice, $v\in W^{2,2}$.

\paragraph{Step 2.}
Let $v$ be the minimizer on a fixed slice and put $u=\mathcal R_Av$.
For $b\in\{v,u\}$ we have
$\|b\|_\infty\le A\sqrt{Y_A}$ and $\|Lb\|_{2,\nu_\varphi}\le2A\sqrt{Y_A}$,
by \eqref{min-reg} and \eqref{resolvent-bounds}, since
\[
 \|Lu\|_{2,\nu_\varphi}=A\|v-u\|_{2,\nu_\varphi}
 \le A\sqrt{P_A(v)}\le A\sqrt{Y_A}.
\]
For smooth $b$, we have by the product rule
\begin{align*}
 \operatorname{div}_\varphi(b|\nabla b|_\varphi^2\nabla b)
 &=|\nabla b|_\varphi^4+b|\nabla b|_\varphi^2\Delta^{\mathrm R}_\varphi b
 +2b\nabla^2b(\nabla b,\nabla b).
\end{align*}
We integrate over the closed manifold and apply Cauchy--Schwarz to obtain
\begin{align*}
 \|\nabla b\|_{4,\nu_\varphi}^4
 &=-\frac{1}{V}\int_M b\big(|\nabla b|_\varphi^2\Delta^{\mathrm R}_\varphi b+
                   2\nabla^2b(\nabla b,\nabla b)\big)\,\omega_\varphi^2\\
 &\le 4\|b\|_\infty\|\nabla b\|_{4,\nu_\varphi}^2\|\nabla^2 b\|_{2,\nu_\varphi} ,
\end{align*}
where $|\Delta^{\mathrm R}_\varphi b|\le2|\nabla^2 b|_\varphi$ in real dimension four.
On the other hand, by the integrated real Bochner formula,
\[
 \|\nabla^2 b\|_{2,\nu_\varphi}^2=\|Lb\|_{2,\nu_\varphi}^2-
   \frac{1}{V}\int_M\Ric^{\mathrm R}_\varphi(\nabla b,\nabla b)\,\omega_\varphi^2
 \le\|Lb\|_{2,\nu_\varphi}^2+C\|\nabla b\|_{4,\nu_\varphi}^2
\]
by \eqref{gt-data}. If $\|\nabla b\|_{4,\nu_\varphi}^2$ is positive, we divide the first estimate by this quantity to obtain
\[
 \|\nabla b\|_{4,\nu_\varphi}^2\le4A\sqrt{Y_A}\,\|\nabla^2 b\|_{2,\nu_\varphi} .
\]
The bound is immediate if $\|\nabla b\|_{4,\nu_\varphi}=0$. We now substitute it into the integrated Bochner formula and apply Young's inequality. Thus
\begin{align*}
 \|\nabla^2 b\|_{2,\nu_\varphi}^2
 &\le4A^2Y_A+4CA\sqrt{Y_A}\,\|\nabla^2 b\|_{2,\nu_\varphi}\\
 &\le\tfrac12\|\nabla^2 b\|_{2,\nu_\varphi}^2+(4+8C^2)A^2Y_A .
\end{align*}
After absorption, we return to the gradient estimate and conclude that
\begin{equation}\label{min-hessian}
 \|\nabla^2 b\|_{2,\nu_\varphi}\le CA\sqrt{Y_A},\qquad
 \|\nabla b\|_{4,\nu_\varphi}^2\le CA^2Y_A .
\end{equation}
To justify these calculations for either test, we first apply them
to $b_\epsilon=e^{-\epsilon L}b$. By the maximum principle, $\|b_\epsilon\|_\infty\le\|b\|_\infty$, while by the spectral theorem,
\[
 \|Lb_\epsilon\|_{2,\nu_\varphi}=\|e^{-\epsilon L}Lb\|_{2,\nu_\varphi}\le\|Lb\|_{2,\nu_\varphi},\qquad
 \|b_\epsilon-b\|_{2,\nu_\varphi}+\|Lb_\epsilon-Lb\|_{2,\nu_\varphi}\longrightarrow0 .
\]
Thus the same bounds hold for $b_\epsilon$. On this fixed slice the convergence holds in $W^{2,2}$ by elliptic regularity. After passing to a subsequence along which the gradients converge almost everywhere, we obtain the second estimate in \eqref{min-hessian} by Fatou's lemma.

\paragraph{Step 3.}
It is convenient to work with $F_A(t)=E(t)-Y_A(t)$. For any admissible $v$, we expand the square and use \eqref{penalty-id} to obtain
\begin{align*}
 E(t)-\|f-v\|_{2,\nu_\varphi}^2-P_A(v)
 &=2\langle f,v\rangle_{\nu_\varphi}-\|v\|_{2,\nu_\varphi}^2
     -A^{-1}\mathcal B_t(v)\\
 &\quad+\langle v,v-\mathcal R_Av\rangle_{\nu_\varphi}.
\end{align*}
After cancelling the squared norm, we see that $F_A(t)$ is the maximum over
the tests in \eqref{minimum} of
\[
 \Phi_t(v)=2\langle f,v\rangle_{\nu_\varphi}-A^{-1}\mathcal B_t(v)
     -\langle v,\mathcal R_Av\rangle_{\nu_\varphi}-A^{-2}\|v\|_\infty^2 .
\]
We now use the pullback in Proposition~\ref{material} on a compact
time interval. This leaves the value of the minimum unchanged.
Indeed, composition with the diffeomorphism is a bijection on
$W^{1,2}\cap L^\infty$ and preserves both norms and the Dirichlet
form when the measure and metric are pulled back as well.
If we pull back both arguments in \eqref{res-eqn}, the pullback of the original solution satisfies the transformed equation. By uniqueness the resolvent commutes with pullback.
The penalty is therefore preserved as well. In these coordinates the measure
and the essential supremum of any fixed test are independent of time.
For a fixed test $v$ we write $u_r=\mathcal R_A(r)v$. In the equation
at time $t$ we test with $u_r$, and in the equation at time $r$ with $u_t$. Thus
\begin{align*}
 \langle v,u_r\rangle_{\nu_\varphi}
   &=\langle u_t,u_r\rangle_{\nu_\varphi}+A^{-1}\mathcal B_t(u_t,u_r),\\
 \langle v,u_t\rangle_{\nu_\varphi}
   &=\langle u_r,u_t\rangle_{\nu_\varphi}+A^{-1}\mathcal B_r(u_r,u_t).
\end{align*}
The mixed pairings cancel when we subtract the two identities. Hence
\[
 \langle v,u_r-u_t\rangle_{\nu_\varphi}
      =-A^{-1}(\mathcal B_r-\mathcal B_t)(u_r,u_t).
\]

We fix a compact subinterval $J_0\subset[0,T)$ and use a fixed
$W^{1,2}$ norm there. On $J_0$ the metric varies smoothly, so its inverse and the time derivative of its inverse are bounded relative to any one slice in
$J_0$. We subtract the two instances of \eqref{res-eqn} at $r$ and
$t$ with the common test $u_r-u_t$. By coercivity and the bound on the time derivative of the coefficients,
\begin{align*}
 c_{J_0,A}\|u_r-u_t\|_{W^{1,2}}^2
 &\le\|u_r-u_t\|_{2,\nu_{\varphi(r)}}^2+A^{-1}\mathcal B_r(u_r-u_t)\\
 &=A^{-1}(\mathcal B_t-\mathcal B_r)(u_t,u_r-u_t)\\
 &\le C_{J_0,A}|t-r|\,\|u_t\|_{W^{1,2}}\|u_r-u_t\|_{W^{1,2}} .
\end{align*}
Here $c_{J_0,A}>0$. After division when $u_r\ne u_t$, we obtain
\[
 \|u_r-u_t\|_{W^{1,2}}\le C_{J_0,A}|r-t|\,\|u_t\|_{W^{1,2}}.
\]
In particular, $u_r\to u_t$ strongly in $W^{1,2}$.
The difference quotient of the forms converges in bilinear form
norm, since the coefficients do so uniformly in space. We divide the mixed pairing identity by $r-t$ and pass to the limit to obtain
\[
 \frac{d}{dt}\langle v,\mathcal R_A(t)v\rangle_{\nu_\varphi}
       =-A^{-1}\dot{\mathcal B}_t(u_t,u_t).
\]
A dot on a form means differentiation with its arguments held
fixed. In particular,
\[
 \partial_t\Phi_t(v)=2\langle\partial_t f,v\rangle_{\nu_\varphi}
       -A^{-1}\dot{\mathcal B}_t(v)+A^{-1}\dot{\mathcal B}_t(u_t).
\]
By \eqref{resolvent-bounds} and uniform equivalence of the metrics
on $J_0$, $\|u_t\|_{W^{1,2}}\le C_{J_0,A}\|v\|_{2,\nu_\varphi}$.
By smoothness on $J_0$ we have
$|\dot{\mathcal B}_t(b)|\le C_{J_0}\|b\|_{W^{1,2}}^2$ and a uniform
bound there for $\|\partial_t f\|_{2,\nu_\varphi}$. Hence
\[
 |\partial_t\Phi_t(v)|\le C_{J_0,A}
 \big(\|v\|_{2,\nu_\varphi}+\|v\|_{W^{1,2}}^2\big).
\]
The maximizing tests $v_t$ are bounded in this norm by the estimate
of Step~1 and $Y_A\le E(0)$. In particular
\begin{align*}
 \Phi_r(v_t)-\Phi_t(v_t)
 &\le F_A(r)-F_A(t)\\
 &\le \Phi_r(v_r)-\Phi_t(v_r).
\end{align*}
In each difference the test is fixed in time. Integrating the preceding derivative bound, we obtain $|F_A(r)-F_A(t)|\le C_{J_0,A}|r-t|$.
This establishes local absolute continuity without differentiating
the map $t\mapsto v_t$. The constants depending on $J_0$ are used
only for this local argument.
Whenever the maximum is differentiable at $t$, we fix a maximizer $v$ at $t$.
The function $r\mapsto F_A(r)-\Phi_r(v)$ has a minimum of zero at
$t$, so $F_A'(t)=\partial_t\Phi_t(v)$.

\paragraph{Step 4.}
Equations \eqref{material-s} and \eqref{material-g} extend to the
tests above by smooth approximation in $W^{2,2}$ on a fixed slice.
Indeed, the first identity uses second derivatives in $L^2$ and the
second only requires convergence of gradients in $L^2$. In
a unitary frame the difference of the quadratic products of the
first derivatives of $b_j$ and $b$ is bounded in $L^1(\nu_\varphi)$ by
\[
 C\|\nabla(b_j-b)\|_{2,\nu_\varphi}
  \big(\|\nabla b_j\|_{2,\nu_\varphi}+\|\nabla b\|_{2,\nu_\varphi}\big).
\]
The coefficient $\nabla^{2,0}R$ is smooth on the chosen slice.
For the estimates uniform in time we instead use the $L^4$ bound
in \eqref{min-hessian}. For either $b=v$ or $b=u_t$,
\begin{align*}
 |2\langle\partial_t f,v\rangle_{\nu_\varphi}|
 &\le\sqrt{2\mathcal S}\,\|\nabla^{2,0}v\|_{2,\nu_\varphi},\\
 |\dot{\mathcal B}_t(b)|
 &\le\frac1V\int_M |\nabla^{2,0}R|_\varphi|\nabla b|_\varphi^2\,\omega_\varphi^2
 \le\sqrt{\mathcal S}\,\|\nabla b\|_{4,\nu_\varphi}^2 .
\end{align*}
Here $\sum_i|b_{,\bar i}|^2=|\nabla b|_\varphi^2/2$ in a unitary frame.
By \eqref{min-hessian}, $\|\nabla^{2,0}v\|_{2,\nu_\varphi}\le CA\sqrt{Y_A}$ and
$A^{-1}\|\nabla b\|_{4,\nu_\varphi}^2\le CAY_A\le CA\sqrt{E(0)}\sqrt{Y_A}$.
Hence, with a constant independent of $J_0$ and $A$, we obtain
almost everywhere
\[
 \begin{aligned} |F_A'|&\le\sqrt{\mathcal S}\left(\sqrt2\|\nabla^{2,0}v\|_{2,\nu_\varphi}+
       A^{-1}(\|\nabla v\|_{4,\nu_\varphi}^2+\|\nabla u_t\|_{4,\nu_\varphi}^2)\right)\\
 &\le CA\sqrt{\mathcal S}\sqrt{Y_A}. \end{aligned}
\]
For $s\le r\le t$ we have
$E(s)-F_A(r)=Y_A(r)+\Lambda(s,r)\ge Y_A(r)\ge0$.
For $\epsilon>0$ we have almost everywhere by the chain rule
\begin{align*}
 \left|\frac{d}{dr}\sqrt{E(s)-F_A(r)+\epsilon}\right|
 &=\frac{|F_A'(r)|}{2\sqrt{E(s)-F_A(r)+\epsilon}}\\
 &\le CA\sqrt{\mathcal S(r)}
     \frac{\sqrt{Y_A(r)}}{\sqrt{E(s)-F_A(r)+\epsilon}}
 \le CA\sqrt{\mathcal S(r)} .
\end{align*}
The function under the square root is bounded below by $\epsilon$,
so the composition is absolutely continuous on $[s,t]$. Since $\Lambda(s,s)=0$, we obtain upon integration
\[
 \sqrt{Y_A(t)+\Lambda(s,t)+\epsilon}
 \le\sqrt{Y_A(s)+\epsilon}+CA\int_s^t\sqrt{\mathcal S(r)}\,dr .
\]
We recover \eqref{propagation-est} as $\epsilon\downarrow0$, even
when the initial minimum vanishes.
\end{proof}

To bound the initial minimum, we test with a truncation of the
curvature deviation. We use the same weight in this test and in
the integral identity for the Killing operator. Since the weight decays where the gradient is large, we can control the Ricci term by integrating by parts a second time.

\begin{auxlemma}\label{gt-H}
On a compact K\"ahler surface we assume $\|\Ric^{\mathrm R}_\varphi\|_{2,\nu_\varphi}\le B$. For a
smooth real function $f$, $m>0$ and $A\ge1$, let
\[
 w=\left(1+\frac{|\nabla f|_\varphi^2}{m^2A}\right)^{-2/3},\qquad
 b_m=\|(|f|-m)_+\|_{2,\nu_\varphi} .
\]
Then
\begin{equation}\label{weighted-slice}
 \|\sqrt w\,\nabla^2 f\|_{2,\nu_\varphi}+\frac1m\|\sqrt w\,\nabla f\|_{4,\nu_\varphi}^2
 \le C(B)\big(\|\nabla^{2,0}f\|_{2,\nu_\varphi}+m+A b_m\big).
\end{equation}
Along a smooth solution of \eqref{flow-pot} on $[0,T)$ with $T<\infty$,
we take $f=R-\underline R$ and write $b_m(t)$ for the excess $b_m$
on the slice at time $t$. Then
\begin{equation}\label{gt-Y}
 Y_A(t)\le C\left(b_m(t)^2+\frac{\mathcal S(t)+m^2}{A^2}\right).
\end{equation}
The constant is independent of $t,m,A$.
\end{auxlemma}
\begin{proof}
The second term in \eqref{weighted-slice} comes from the Ricci
contraction. Indeed,
\[
 \big\|w|\nabla f|_\varphi^2\big\|_{2,\nu_\varphi}^2
 =\frac1V\int_M w^2|\nabla f|_\varphi^4\,\omega_\varphi^2
 =\|\sqrt w\,\nabla f\|_{4,\nu_\varphi}^4 .
\]
We estimate this integral and the weighted Hessian integral by
two integrations by parts, then construct a test for $Y_A$.
\paragraph{Step 1.}
Let $X=J\nabla f$ and let $K$ be the symmetric part of
$\nabla X$, lowering the vector index. By the K\"ahler condition, $\nabla X=J\nabla^2 f$ after raising an index. Hence
$|\nabla X|_\varphi=|\nabla^2 f|_\varphi$ and $|X|_\varphi=|\nabla f|_\varphi$.
In holomorphic normal coordinates,
\[
 X^i=\sqrt{-1}\,f_{,\bar i},\qquad X_i=-\sqrt{-1}\,f_{,i}.
\]
As $\nabla J=0$, we obtain
\[
 K_{ij}=-\sqrt{-1}\,f_{,ij},\quad
 K_{\bar i\bar j}=\sqrt{-1}\,f_{,\bar i\bar j},\quad
 2K_{i\bar j}=\sqrt{-1}(f_{,i\bar j}-f_{,\bar j i})=0 .
\]
Thus $\operatorname{div}_\varphi X=\operatorname{tr}_\varphi K=0$
and $|K|_\varphi^2=2\sum_{i,j}|f_{,ij}|^2$.
We use a weighted form of the integral identity for
the Killing operator (see Yano~\cite{Yano} for the classical integral
formulas). We integrate the divergence of $2K$ against $wX$ to obtain
\begin{equation}\label{gt-Killing}
 \begin{aligned}
 &\frac{1}{V}\int_M w|\nabla^2 f|_\varphi^2\,\omega_\varphi^2
    +\frac{1}{2V}\int_M \langle\nabla w,\nabla|\nabla f|_\varphi^2\rangle_\varphi\,\omega_\varphi^2\\
 &\qquad=\frac{4}{V}\int_M w|\nabla^{2,0}f|_\varphi^2\,\omega_\varphi^2+\frac{2}{V}\int_M K(\nabla w,X)\,\omega_\varphi^2
                +\frac{1}{V}\int_M w\Ric^{\mathrm R}_\varphi(X,X)\,\omega_\varphi^2 .
 \end{aligned}
\end{equation}
Indeed, in real indices $2K_{ij}=\nabla_i X_j+\nabla_j X_i$ and
\[
 \nabla^i\nabla_j X_i=\nabla_j(\operatorname{div}_\varphi X)
                 +(\Ric^{\mathrm R}_\varphi)_{jk}X^k
                 =(\Ric^{\mathrm R}_\varphi)_{jk}X^k.
\]
Consequently $2\nabla^iK_{ij}=\nabla^i\nabla_i X_j+
(\Ric^{\mathrm R}_\varphi)_{jk}X^k$. On the other hand,
\begin{align*}
 \frac{2}{V}\int_M wX^j\nabla^i K_{ij}\,\omega_\varphi^2
 &=-\frac{2}{V}\int_M wK_{ij}\nabla^i X^j\,\omega_\varphi^2-\frac{2}{V}\int_M K(\nabla w,X)\,\omega_\varphi^2\\
 &=-\frac{2}{V}\int_M w|K|_\varphi^2\,\omega_\varphi^2-\frac{2}{V}\int_M K(\nabla w,X)\,\omega_\varphi^2 ,
\end{align*}
since the skew part of $\nabla X$ is orthogonal to $K$.
For the rough Laplacian one obtains
\[
 \frac{1}{V}\int_M wX^j\nabla^i\nabla_i X_j\,\omega_\varphi^2
 =-\frac{1}{V}\int_M w|\nabla X|_\varphi^2\,\omega_\varphi^2
   -\frac{1}{2V}\int_M \langle\nabla w,\nabla |X|_\varphi^2\rangle_\varphi\,\omega_\varphi^2 .
\]
Combining these identities, we recover \eqref{gt-Killing}.

\paragraph{Step 2.}
To compute the contraction in holomorphic normal coordinates, we need only the pure components of $K$. In fact,
\[
 K(\nabla w,X)=2\operatorname{Re}\sum_{i,j}w_{,\bar i} f_{,ij} f_{,\bar j}.
\]
By metric compatibility,
\begin{align*}
 (|\nabla f|_\varphi^2)_{,i}
 &=2\sum_j(f_{,ij}f_{,\bar j}+f_{,i\bar j}f_{,j}),\\
 w_{,i}&=-\frac{2w}{3(m^2A+|\nabla f|_\varphi^2)}
                   (|\nabla f|_\varphi^2)_{,i}.
\end{align*}
We substitute the last formula into the real gradient pairing and obtain
\begin{align*}
 &2K(\nabla w,X)-\tfrac12\langle\nabla w,\nabla|\nabla f|_\varphi^2\rangle_\varphi\\
 &=2\operatorname{Re}\sum_{i,j}w_{,\bar i}
          (f_{,ij}f_{,\bar j}-f_{,i\bar j}f_{,j})\\
 &=\frac{8w}{3(m^2A+|\nabla f|_\varphi^2)}
 \sum_i\left(\left|\sum_j f_{,i\bar j}f_{,j}\right|^2
             -\left|\sum_j f_{,ij}f_{,\bar j}\right|^2\right).
\end{align*}
We can cancel the cross terms because
$\operatorname{Re}((\bar a+\bar b)(a-b))=|a|^2-|b|^2$.
By Cauchy--Schwarz,
\[
 \sum_i\left|\sum_j f_{,i\bar j}f_{,j}\right|^2
 \le\sum_{i,j}|f_{,i\bar j}|^2\sum_k|f_{,k}|^2
 \le\tfrac14|\nabla^2f|_\varphi^2|\nabla f|_\varphi^2 .
\]
Omitting the negative square, we obtain an upper bound of $\tfrac23 w|\nabla^2 f|_\varphi^2$ for the weight terms.
For the Ricci term we have
\[
 \frac1V\int_M w|\Ric^{\mathrm R}_\varphi(X,X)|\,\omega_\varphi^2
 \le\|\Ric^{\mathrm R}_\varphi\|_{2,\nu_\varphi}\|\sqrt w\,\nabla f\|_{4,\nu_\varphi}^2\le B\|\sqrt w\,\nabla f\|_{4,\nu_\varphi}^2 .
\]
Since $0<w\le1$, it follows from \eqref{gt-Killing} that
\[
 \|\sqrt w\,\nabla^2 f\|_{2,\nu_\varphi}^2
 \le 4\|\nabla^{2,0}f\|_{2,\nu_\varphi}^2+\tfrac23\|\sqrt w\,\nabla^2 f\|_{2,\nu_\varphi}^2+B\|\sqrt w\,\nabla f\|_{4,\nu_\varphi}^2 .
\]
We absorb the middle term into the left-hand side and multiply by three. The resulting estimate is
\[
 \|\sqrt w\,\nabla^2 f\|_{2,\nu_\varphi}^2\le12\|\nabla^{2,0}f\|_{2,\nu_\varphi}^2+3B\|\sqrt w\,\nabla f\|_{4,\nu_\varphi}^2 .
\]

\paragraph{Step 3.}
By the formula for $\nabla w$, we have $|\nabla f|_\varphi\,|\nabla w|_\varphi\le Cw|\nabla^2 f|_\varphi$.
Using $|\nabla(|\nabla f|_\varphi^2)|_\varphi\le2|\nabla f|_\varphi\,|\nabla^2 f|_\varphi$ and
$|\Delta^{\mathrm R}_\varphi f|\le2|\nabla^2 f|_\varphi$ in the product rule, we obtain
\begin{align*}
 &|\operatorname{div}_\varphi(w^2|\nabla f|_\varphi^2\nabla f)|\\
 &\quad\le2w|\nabla f|_\varphi^3|\nabla w|_\varphi
    +w^2|\nabla f|_\varphi\,|\nabla(|\nabla f|_\varphi^2)|_\varphi+w^2|\nabla f|_\varphi^2|\Delta^{\mathrm R}_\varphi f|\\
 &\quad\le Cw^2|\nabla f|_\varphi^2|\nabla^2 f|_\varphi.
\end{align*}
On integrating by parts, the product $w^2|\nabla f|_\varphi^2|\nabla^2 f|_\varphi$ splits as
$\sqrt w\,|\nabla^2 f|_\varphi$ times $w^{3/2}|\nabla f|_\varphi^2$. Thus
\begin{align*}
 \|\sqrt w\,\nabla f\|_{4,\nu_\varphi}^4
 &=-\frac1V\int_M f\operatorname{div}_\varphi(w^2|\nabla f|_\varphi^2\nabla f)\,\omega_\varphi^2\\
 &\le C\|\sqrt w\,\nabla^2 f\|_{2,\nu_\varphi}\,\big\|f w^{3/2}|\nabla f|_\varphi^2\big\|_{2,\nu_\varphi}\\
 &\le C\|\sqrt w\,\nabla^2 f\|_{2,\nu_\varphi}\big(m\|\sqrt w\,\nabla f\|_{4,\nu_\varphi}^2+m^2A b_m\big).
\end{align*}
For the last inequality we use $|f|\le m+(|f|-m)_+$, since
$w^{3/2}\le w$ and
\[
 w^{3/2}|\nabla f|_\varphi^2=\frac{m^2 A\,|\nabla f|_\varphi^2}{m^2 A+|\nabla f|_\varphi^2}\le m^2 A .
\]
In particular,
\begin{align*}
 \big\|f w^{3/2}|\nabla f|_\varphi^2\big\|_{2,\nu_\varphi}
 &\le m\big\|w|\nabla f|_\varphi^2\big\|_{2,\nu_\varphi}
    +m^2A\|(|f|-m)_+\|_{2,\nu_\varphi}\\
 &=m\|\sqrt w\,\nabla f\|_{4,\nu_\varphi}^2+m^2A b_m .
\end{align*}
Here the exponent in the definition of $w$ is essential. The power $3/2$ of $w$ is precisely the reciprocal of
$1+|\nabla f|_\varphi^2/(m^2A)$. We divide the fourth moment estimate by $m^2$ and apply Young's inequality twice to obtain
\begin{align*}
 \frac{\|\sqrt w\,\nabla f\|_{4,\nu_\varphi}^4}{m^2}
 &\le C\|\sqrt w\,\nabla^2 f\|_{2,\nu_\varphi}\frac{\|\sqrt w\,\nabla f\|_{4,\nu_\varphi}^2}{m}
                +C\|\sqrt w\,\nabla^2 f\|_{2,\nu_\varphi} A b_m\\
 &\le\frac{\|\sqrt w\,\nabla f\|_{4,\nu_\varphi}^4}{2m^2}+C'\|\sqrt w\,\nabla^2 f\|_{2,\nu_\varphi}^2+C'A^2 b_m^2 .
\end{align*}
Thus $m^{-1}\|\sqrt w\,\nabla f\|_{4,\nu_\varphi}^2\le C(\|\sqrt w\,\nabla^2 f\|_{2,\nu_\varphi}+A b_m)$.
Substituting this bound into the estimate of Step~2, we obtain
\begin{align*}
 \|\sqrt w\,\nabla^2 f\|_{2,\nu_\varphi}^2
 &\le 12\|\nabla^{2,0}f\|_{2,\nu_\varphi}^2+C(B)m\big(\|\sqrt w\,\nabla^2 f\|_{2,\nu_\varphi}+A b_m\big)\\
 &\le\tfrac12\|\sqrt w\,\nabla^2 f\|_{2,\nu_\varphi}^2+C'(B)(\|\nabla^{2,0}f\|_{2,\nu_\varphi}^2+m^2+A^2b_m^2).
\end{align*}
Here the two products were estimated using
\begin{align*}
 C(B)m\|\sqrt w\,\nabla^2 f\|_{2,\nu_\varphi}
 &\le \tfrac12\|\sqrt w\,\nabla^2 f\|_{2,\nu_\varphi}^2
         +\tfrac12 C(B)^2m^2,\\
 C(B)mA b_m&\le\tfrac12 C(B)(m^2+A^2b_m^2).
\end{align*}
We absorb half the squared Hessian norm into the left-hand side and take square roots. It follows that
\[
 \|\sqrt w\,\nabla^2 f\|_{2,\nu_\varphi}
 \le C(B)\big(\|\nabla^{2,0}f\|_{2,\nu_\varphi}+m+A b_m\big).
\]
We now substitute into the estimate for $m^{-1}\|\sqrt w\,\nabla f\|_{4,\nu_\varphi}^2$ to obtain
\eqref{weighted-slice}.

\paragraph{Step 4.}
We now multiply a smooth truncation of $f$ by $w$. In \eqref{penalty-id} we integrate by parts only in the term involving the derivative of the truncation. In the other term the derivative stays on $w$, so no third derivatives of $f$
are needed.
For $f=R-\underline R$ we have $\|\nabla^{2,0}f\|_{2,\nu_\varphi}=\sqrt{\mathcal S/2}$,
and by Proposition~\ref{material} we have the uniform Ricci bound in
\eqref{weighted-slice}. We choose a smooth even $0\le\chi\le1$ equal
to one on $[-1,1]$ and zero outside $[-2,2]$. For this cutoff we define
\[
 q(s)=\int_0^s\chi(r/m)\,dr .
\]
Then $|q|\le2m$, $|q'|\le1$, $m|q''|\le\|\chi'\|_\infty$ and
\[
 |f-q(f)|=\int_0^{|f|}(1-\chi(r/m))\,dr\le(|f|-m)_+ .
\]
The function $\psi=wq(f)$ is smooth and bounded, so it is admissible in \eqref{minimum}.
For $x\ge0$ we have $(1+x)^{2/3}\le1+x$. Consequently
\[
 1-w=w\left(\left(1+\frac{|\nabla f|_\varphi^2}{m^2A}\right)^{2/3}-1\right)
      \le\frac{w|\nabla f|_\varphi^2}{m^2A}.
\]
Since $|q(f)|\le2m$, we obtain the following norm estimate.
\[
 \|(1-w)q(f)\|_{2,\nu_\varphi}
 \le \frac{2}{mA}\big\|w|\nabla f|_\varphi^2\big\|_{2,\nu_\varphi}
 =\frac{2}{mA}\|\sqrt w\,\nabla f\|_{4,\nu_\varphi}^2 .
\]
Thus $|\psi|\le2m$ and by \eqref{weighted-slice},
\begin{align*}
 \|f-\psi\|_{2,\nu_\varphi}
 &\le\|f-q(f)\|_{2,\nu_\varphi}+\|(1-w)q(f)\|_{2,\nu_\varphi}\\
 &\le b_m+\frac{2}{mA}\|\sqrt w\,\nabla f\|_{4,\nu_\varphi}^2
 \le C\left(b_m+\frac{\sqrt{\mathcal S}+m}{A}\right).
\end{align*}
We estimate the two terms of
$\nabla\psi=wq'(f)\nabla f+q(f)\nabla w$ separately.
By $2m\sqrt A\,|\nabla f|_\varphi\le m^2A+|\nabla f|_\varphi^2$ and the formula for $\nabla w$,
\[
 |\nabla w|_\varphi\le\frac{4w|\nabla f|_\varphi\,|\nabla^2 f|_\varphi}{3(m^2A+|\nabla f|_\varphi^2)}
        \le\frac{2w|\nabla^2 f|_\varphi}{3m\sqrt A},\qquad
 |\nabla f|_\varphi\,|\nabla w|_\varphi\le\tfrac43 w|\nabla^2 f|_\varphi .
\]
We estimate the divergence of the first term as follows.
\begin{align*}
 \operatorname{div}_\varphi(wq'(f)\nabla f)
 &=wq'(f)\Delta^{\mathrm R}_\varphi f+q'(f)\langle\nabla w,\nabla f\rangle_\varphi
                                      +wq''(f)|\nabla f|_\varphi^2 ,\\
 |\operatorname{div}_\varphi(wq'(f)\nabla f)|
 &\le |q'(f)|\big(w|\Delta^{\mathrm R}_\varphi f|+|\nabla f|_\varphi\,|\nabla w|_\varphi\big)
                    +w|q''(f)||\nabla f|_\varphi^2\\
 &\le C(w|\nabla^2 f|_\varphi+w|\nabla f|_\varphi^2/m).
\end{align*}
Since $w\le\sqrt w$, we conclude from \eqref{weighted-slice} that
\begin{align*}
 \|\operatorname{div}_\varphi(wq'(f)\nabla f)\|_{2,\nu_\varphi}
 &\le C\big(\|\sqrt w\,\nabla^2 f\|_{2,\nu_\varphi}+m^{-1}\|\sqrt w\,\nabla f\|_{4,\nu_\varphi}^2\big)\\
 &\le C(\sqrt{\mathcal S}+m+A b_m),\\
 \|q(f)\nabla w\|_{2,\nu_\varphi}
 &\le\frac{4}{3\sqrt A}\|\sqrt w\,\nabla^2 f\|_{2,\nu_\varphi}
 \le\frac C{\sqrt A}(\sqrt{\mathcal S}+m+A b_m).
\end{align*}
For $z=\psi-\mathcal R_A\psi$, we have by \eqref{penalty}
$\|z\|_{2,\nu_\varphi}\le\sqrt{P_A(\psi)}$ and
$\|\nabla z\|_{2,\nu_\varphi}\le\sqrt{A P_A(\psi)}$. In \eqref{penalty-id} we integrate by parts only in the first term. Thus
\begin{align*}
 A P_A(\psi)
 &=\mathcal B_t(\psi,z)\\
 &=\frac1V\int_M\big(-z\operatorname{div}_\varphi(wq'(f)\nabla f)
              +q(f)\langle\nabla w,\nabla z\rangle_\varphi\big)\,\omega_\varphi^2\\
 &\le\|\operatorname{div}_\varphi(wq'(f)\nabla f)\|_{2,\nu_\varphi}\|z\|_{2,\nu_\varphi}
                         +\|q(f)\nabla w\|_{2,\nu_\varphi}\|\nabla z\|_{2,\nu_\varphi}\\
 &\le C(\sqrt{\mathcal S}+m+A b_m)\sqrt{P_A(\psi)} .
\end{align*}
If $P_A(\psi)>0$, we divide by $A\sqrt{P_A(\psi)}$ to obtain
$\sqrt{P_A(\psi)}\le C(b_m+(\sqrt{\mathcal S}+m)/A)$.
This holds also when $P_A(\psi)=0$. After cancelling the two factors of $\sqrt A$ in the second product and dividing, we obtain the same power of $A$ in both terms. Finally, by \eqref{minimum} and $(x+y+z)^2\le3(x^2+y^2+z^2)$,
\begin{align*}
 Y_A&\le \|f-\psi\|_{2,\nu_\varphi}^2+P_A(\psi)+A^{-2}\|\psi\|_\infty^2\\
    &\le C\left(b_m+\frac{\sqrt{\mathcal S}+m}{A}\right)^2
                +\frac{4m^2}{A^2}
     \le C'\left(b_m^2+\frac{\mathcal S+m^2}{A^2}\right),
\end{align*}
as required for \eqref{gt-Y}.
\end{proof}

To estimate the curvature tail at the final time, we give less weight to dissipation near that time. For $0<\ell\le t<T$, we denote the weighted energy loss by
\begin{equation}\label{loss-weight}
 I_\ell(t)=\int_{t-\ell}^t\sqrt{\frac{t-r}{\ell}}\,\mathcal S(r)\,dr .
\end{equation}
The weight decreases from one to zero over the interval. In the next proposition we combine the two estimates for the minimum. By choosing the variational parameter according to the interval length, we can bound the time integral by the weighted loss. The truncation level remains free for the geodesic comparison below.

\begin{proposition}\label{interval-tail}
Let $\varphi$ solve \eqref{flow-pot} on a compact K\"ahler surface
for $0\le t<T<\infty$. We set $C_0=2(1+\sqrt{E(0)})$.
For $0<t<T$, $0<\ell\le\min(t,1)$ and $m>0$,
\begin{equation}\label{interval-tail-est}
 Q(C_0\ell^{-1/2},t)+\Lambda(t-\ell,t)
 \le C\big(b_m(t-\ell)^2+\ell\mathcal S(t-\ell)+\ell m^2+I_\ell(t)\big).
\end{equation}
The constant $C$ is independent of $m,\ell,t$.
\end{proposition}
\begin{proof}
Keep $A=\ell^{-1/2}$ fixed on $[t-\ell,t]$. Since $\ell\le1$, we have $A\ge1$, while $\ell\le t$, the initial slice is defined. We use \eqref{tail-min} and
\eqref{propagation-est} in Lemma~\ref{propagation} with $s=t-\ell$.
Since $\Lambda(t-\ell,t)\ge0$, we may multiply the loss by four
along with the minimum. We square the propagation estimate and use $(x+y)^2\le2x^2+2y^2$ and $A^2=1/\ell$ to obtain
\begin{align*}
 Q(C_0A,t)+\Lambda(t-\ell,t)
 &\le 4\big(Y_A(t)+\Lambda(t-\ell,t)\big)\\
 &\le 4\left(\sqrt{Y_A(t-\ell)}
          +CA\int_{t-\ell}^t\sqrt{\mathcal S(r)}\,dr\right)^2\\
 &\le 8Y_A(t-\ell)+\frac{8C^2}{\ell}
           \left(\int_{t-\ell}^t\sqrt{\mathcal S(r)}\,dr\right)^2 .
\end{align*}
For the time integral we apply Cauchy--Schwarz with reciprocal powers of $(t-r)/\ell$.
By \eqref{loss-weight},
\begin{align*}
 &\frac1\ell\left(\int_{t-\ell}^t\sqrt{\mathcal S(r)}\,dr\right)^2\\
 &\quad=\frac1\ell\left(\int_{t-\ell}^t
     \left(\frac{\ell}{t-r}\right)^{1/4}
     \left(\frac{t-r}{\ell}\right)^{1/4}\sqrt{\mathcal S(r)}\,dr\right)^2\\
 &\quad\le\frac1\ell
       \left(\int_{t-\ell}^t\sqrt{\frac{\ell}{t-r}}\,dr\right)
       \left(\int_{t-\ell}^t\sqrt{\frac{t-r}{\ell}}\,\mathcal S(r)\,dr\right)
 =2I_\ell(t).
\end{align*}
Indeed, with $x=(t-r)/\ell$ we have
\[
 \int_{t-\ell}^t\sqrt{\frac{\ell}{t-r}}\,dr
 =\ell\int_0^1x^{-1/2}\,dx=2\ell .
\]
Thus the first factor in Cauchy--Schwarz is finite despite the
singularity at $t$. The other squared factor integrates to
$I_\ell(t)$, which is finite since $0\le I_\ell(t)\le\Lambda(t-\ell,t)$.
It follows that
\[
 Q(C_0A,t)+\Lambda(t-\ell,t)
 \le 8Y_A(t-\ell)+16C^2 I_\ell(t).
\]
At the initial slice, by \eqref{gt-Y} in Lemma~\ref{gt-H},
\begin{align*}
 Y_A(t-\ell)
 &\le C\left(b_m(t-\ell)^2+
               \frac{\mathcal S(t-\ell)+m^2}{A^2}\right)\\
 &= C\big(b_m(t-\ell)^2+\ell\mathcal S(t-\ell)+\ell m^2\big).
\end{align*}
We substitute this bound and $C_0A=C_0\ell^{-1/2}$ to obtain
\eqref{interval-tail-est}.
\end{proof}

\subsection{A geodesic estimate for the initial excess}\label{sec:time}

In this subsection we estimate the initial excess by comparing the flow with a weak geodesic on a longer interval. Since the Mabuchi functional is convex along geodesics, we can estimate both the difference between the initial velocities and the distance between the midpoints. At each successive halving of the interval we compare the midpoints. Only on the shortest interval do we need to compare velocities. Here we adopt the gradient flow interpretation of the Calabi flow in Streets~\cite{StreetsMM} and Berman--Darvas--Lu~\cite{BDL}.

We begin with the comparison properties of weak geodesics. For the order comparison the endpoints need only be bounded. Whenever we differentiate a geodesic, both endpoints will be smooth.

\begin{auxlemma}\label{geodesic-comparison}
Let $\varphi,\psi$ be bounded $\omega_g$-plurisubharmonic potentials
on $M$. The weak geodesic $\gamma$ joining them on $[0,1]$ is the
unique constant-speed segment in the $d_2$ completion. In particular,
\begin{equation}\label{geodesic-distance}
 d_2(\gamma(r),\gamma(s))=|r-s|\,d_2(\varphi,\psi)
 \qquad(0\le r,s\le1).
\end{equation}
It is nondecreasing in each endpoint and satisfies
\begin{equation}\label{pub:barrier}
 \varphi-s\|\psi-\varphi\|_\infty\le\gamma(s)\le(1-s)\varphi+s\psi .
\end{equation}
If the endpoints are replaced by $\varphi+c_0$ and $\psi+c_1$,
the corresponding segment is
$\gamma(s)+(1-s)c_0+sc_1$.

If $\varphi,\psi\in\mathcal H_{\omega_g}$, the geodesic is
$C^{1,1}$ up to both endpoints. When parametrized affinely on
$[a,b]$, $a<b$, it satisfies
\begin{equation}\label{pub:speed}
  \|\dot\gamma(a+)\|_{2,\nu_{\gamma(a)}}=
       \frac{d_2(\gamma(a),\gamma(b))}{b-a} .
\end{equation}
\end{auxlemma}
\begin{proof}
For bounded endpoints the Bedford--Taylor measures have full
mass and both potentials have finite energy of order two.
By the completion theorem of Darvas~\cite[Theorem~1]{Cat} the weak
geodesic is the metric segment, giving \eqref{geodesic-distance}.
By nonpositive curvature, there is only one such geodesic.

For the comparison of endpoints we use the envelope description of Darvas~\cite{Dar,Cat}. On the strip $0<\operatorname{Re}z<1$, we obtain the weak geodesic by taking the supremum of all admissible subgeodesics depending only on $s=\operatorname{Re}z$ and $x\in M$ and then taking its upper semicontinuous regularization. For admissibility, we require each competitor to be plurisubharmonic on the product after addition of a local potential of $\omega_g$. Its boundary upper limits before this addition must be bounded above by $\varphi$ and $\psi$, respectively.
If either endpoint increases, the admissible family can only grow. The two families for the original and shifted endpoints are in bijection under addition of $(1-s)c_0+sc_1$, since this function is pluriharmonic on the strip. Both comparisons persist under
upper semicontinuous regularization.

At each fixed point of $M$, we obtain the upper bound in \eqref{pub:barrier} by convexity in $s$ on the strip.
For the lower bound, $\varphi-s\|\psi-\varphi\|_\infty$ is an
admissible subgeodesic. It starts at $\varphi$ and at $s=1$
it is at most $\psi$. In particular all intermediate slices are
bounded.

For smooth strictly positive endpoints the weak geodesic of
Chen~\cite{Chen} is $C^{1,1}$ up to the boundary by
Chu--Tosatti--Weinkove~\cite[Theorem~1.1]{CTW}.
On $[0,1]$ the speed identity follows from Darvas~\cite[Theorem~3.5]{Dar} for the
quadratic weight. On $[a,b]$ the parameter is $s=(t-a)/(b-a)$,
so the initial velocity is divided by $b-a$ while the initial
measure is unchanged. This proves \eqref{pub:speed}.
\end{proof}

We normalize the Mabuchi functional $\mathcal M$ by dividing the
usual first variation by the volume and taking $\mathcal M(0)=0$.
Along the flow we use its first variation, while along a weak
geodesic we need the one-sided slope inequality at the initial
endpoint. In this way we avoid differentiating the scalar curvature of a possibly degenerate intermediate metric.

\begin{auxlemma}\label{mabuchi-endpoint}
For $\varphi\in\mathcal H_{\omega_g}$ and $v\in C^\infty(M,\mathbb R)$,
\begin{equation}\label{pub:first}
 \delta\mathcal M(\varphi)[v]=-\frac{1}{V}\int_M
          v\big(R(\omega_\varphi)-\underline R\big)\omega_\varphi^2 .
\end{equation}
For the weak geodesic $\gamma$ on $[a,b]$ joining
$\varphi,\psi\in\mathcal H_{\omega_g}$, the function
$t\mapsto\mathcal M(\gamma(t))$ is convex and satisfies
\begin{equation}\label{pub:slope}
 \left.\frac{d}{dt}\right|_{a+}\mathcal M(\gamma(t))
 \ge -\frac{1}{V}\int_M \dot\gamma(a+)
            \big(R(\omega_\varphi)-\underline R\big)\omega_\varphi^2 .
\end{equation}
\end{auxlemma}
\begin{proof}
Formula \eqref{pub:first} is the defining variation of the K-energy
introduced by Mabuchi~\cite{Mab}. For smooth strictly positive endpoints,
Berman--Berndtsson~\cite[Theorem~1.1 and Lemma~3.5]{BB}
proved convexity and the initial slope bound on $[0,1]$, respectively.
To pass to the given interval, we apply both results to $s\mapsto\gamma(a+s(b-a))$. Under this reparametrization the derivative of the functional and the initial velocity are both multiplied by $b-a$. After dividing by this factor and normalizing both sides by $V$, we obtain \eqref{pub:slope}.
\end{proof}

Along the flow the Mabuchi functional decreases at a rate equal to the Calabi energy. We can therefore compute its total decrease by integrating the energy in time. Along the geodesic joining the same endpoints, the functional is convex, so we can also bound this decrease in terms of its initial slope. Finally, the length of the geodesic cannot exceed that of the flow segment. Combining these comparisons, we obtain the following estimate for the initial velocities.

\begin{auxlemma}\label{initial-speed}
Let $\varphi$ solve \eqref{flow-pot} and let $0\le x<z<T$. We parametrize the weak geodesic $\gamma_{xz}$ from $\varphi(x)$ to $\varphi(z)$ on $[x,z]$. With $v_{xz}=\dot\gamma_{xz}(x+)$ and $\bar e=(z-x)^{-1}\int_x^z E(t)\,dt$, we have
\[
 \langle f(x),v_{xz}\rangle_{\nu_{\varphi(x)}}\ge\bar e\ge\|v_{xz}\|_{2,\nu_{\varphi(x)}}^2 .
\]
Moreover,
\begin{equation}\label{departure}
 \begin{aligned}
 \|v_{xz}-f(x)\|_{2,\nu_{\varphi(x)}}^2+\bar e-\|v_{xz}\|_{2,\nu_{\varphi(x)}}^2
 &\le E(x)-\bar e\\
 &=\int_x^z\frac{z-r}{z-x}\mathcal S(r)\,dr .
 \end{aligned}
\end{equation}
In particular, for $x=t-s$, $z=t$ and $0<s\le t<T$,
\begin{equation}\label{geodesic-weighted-loss}
 \|v_{xz}-f(x)\|_{2,\nu_{\varphi(x)}}^2+
 \bar e-\|v_{xz}\|_{2,\nu_{\varphi(x)}}^2\le I_s(t).
\end{equation}
Both summands, the squared velocity difference and the difference
between the mean energy and the squared geodesic speed, are
nonnegative.
\end{auxlemma}
\begin{proof}
By \eqref{flow-pot} and \eqref{pub:first} in Lemma~\ref{mabuchi-endpoint},
\[
 \frac{d}{dt}\mathcal M(\varphi(t))
   =-\frac{1}{V}\int_M\dot\varphi(t)f(t)\,\omega_{\varphi(t)}^2
   =-E(t).
\]
Integrating along the flow, we find
\[
 \mathcal M(\varphi(z))-\mathcal M(\varphi(x))
 =-\int_x^z E(t)\,dt=-(z-x)\bar e .
\]
For $0<r<z-x$, we have by convexity along $\gamma_{xz}$
\[
 \mathcal M(\gamma_{xz}(x+r))
 \le\left(1-\frac r{z-x}\right)\mathcal M(\varphi(x))
    +\frac r{z-x}\mathcal M(\varphi(z)).
\]
Subtracting the initial value, dividing by $r$ and letting
$r\downarrow0$, we obtain from \eqref{pub:slope}
\[
 -\langle f(x),v_{xz}\rangle_{\nu_{\varphi(x)}}
 \le \left.\frac{d}{dt}\right|_{x+}\mathcal M(\gamma_{xz}(t))
 \le \frac{\mathcal M(\varphi(z))-\mathcal M(\varphi(x))}{z-x}
 =-\bar e .
\]
The first inequality follows by reversing signs. For the second, we recall from Lemma~\ref{geodesic-comparison} that the initial speed equals the distance divided by the elapsed time. By \eqref{speed} and Cauchy--Schwarz,
\[
  \|v_{xz}\|_{2,\nu_{\varphi(x)}}^2=
   \frac{d_2(\varphi(x),\varphi(z))^2}{(z-x)^2}
   \le\frac{\big(\int_x^z\sqrt{E(t)}\,dt\big)^2}{(z-x)^2}
   \le\frac{\int_x^z E(t)\,dt}{z-x}=\bar e .
\]
In particular both terms on the left of \eqref{departure} are
nonnegative. Upon expanding the square, we find
\begin{align*}
 \|v_{xz}-f(x)\|_{2,\nu_{\varphi(x)}}^2+\bar e-\|v_{xz}\|_{2,\nu_{\varphi(x)}}^2
 &=E(x)-2\langle f(x),v_{xz}\rangle_{\nu_{\varphi(x)}}+\bar e\\
 &\le E(x)-\bar e .
\end{align*}
By \eqref{gt-data}, $E(x)-E(s)=\int_x^s\mathcal S(r)\,dr$.
We integrate over the triangle $x\le r\le s\le z$ to obtain
\begin{align*}
 E(x)-\bar e
 &=\frac1{z-x}\int_x^z\big(E(x)-E(s)\big)\,ds\\
 &=\frac1{z-x}\int_x^z\int_x^s\mathcal S(r)\,dr\,ds\\
 &=\frac1{z-x}\int_x^z\mathcal S(r)\int_r^z ds\,dr
 =\int_x^z\frac{z-r}{z-x}\mathcal S(r)\,dr .
\end{align*}
For $x=t-s$ and $z=t$, the ratio $(t-r)/s$ lies in $[0,1]$.
Since $\mathcal S$ is nonnegative, we may increase this ratio
to its square root. Thus
\[
 \int_{t-s}^t\frac{t-r}{s}\mathcal S(r)\,dr
 \le\int_{t-s}^t\sqrt{\frac{t-r}{s}}\mathcal S(r)\,dr=I_s(t),
\]
which proves \eqref{geodesic-weighted-loss}.
\end{proof}

We compare the flow with a fixed geodesic by repeatedly halving
the time interval. At each stage we use the modulus of continuity of the potential to bound the displacement along the geodesic. To pass from this bound to an estimate for the initial excess, we use the order property of weak geodesics.

\begin{proposition}\label{excess}
Let $\varphi$ solve \eqref{flow-pot} on a compact K\"ahler surface
for $0\le t<T<\infty$.
There are uniform constants $C,C_1>0$ such that for every
$0<t<T$, every integer $k\ge0$ and every $\ell>0$ satisfying
$h=2^k\ell\le\min(t,1/2)$,
\begin{equation}\label{gt-time}
 b_m(t-\ell)^2\le C(k+1)\sum_{j=0}^k I_{2^j\ell}(t)
 \quad\text{if}\quad m\ge C_1\sqrt{\frac{\log(e/h)}h}.
\end{equation}
\end{proposition}
\begin{proof}
We choose $C_1$ at least as large as the constant in
\eqref{modulus}. Since $h\le t$, all intervals
used below lie in $[0,t]$. For $0<s\le h$ we write
$x_s=\varphi(t-s)$ and let $\gamma_s$
be the weak geodesic from $x_s$ to $\varphi(t)$ parametrized on
$[t-s,t]$. Its initial velocity is
\[
 v_s=\left.\frac{d}{dr}\right|_{r=0+}\gamma_s(t-s+r)
     =\lim_{r\downarrow0}\frac{\gamma_s(t-s+r)-x_s}{r} .
\]
For the comparison with $\gamma_h$ we set
\[
 p_s=\gamma_h(t-s),\qquad \delta_s=\frac{d_2(x_s,p_s)}s .
\]
In particular $p_h=x_h$ and $\delta_h=0$.

\paragraph{Step 1.}
To bound $\delta_\ell$, we compare midpoints. On the two half intervals we have by \eqref{speed} and Cauchy--Schwarz
\begin{align*}
 d_2(x_s,x_{s/2})^2
 &\le\left(\int_{t-s}^{t-s/2}\sqrt{E(r)}\,dr\right)^2
   \le\frac{s}{2}\int_{t-s}^{t-s/2}E(r)\,dr,\\
 d_2(x_{s/2},\varphi(t))^2
 &\le\left(\int_{t-s/2}^t\sqrt{E(r)}\,dr\right)^2
   \le\frac{s}{2}\int_{t-s/2}^t E(r)\,dr .
\end{align*}
By Calabi--Chen~\cite{CalChen} and Darvas~\cite[Theorem~1]{Cat},
the completion is a $\mathrm{CAT}(0)$ space. We apply triangle comparison
to $\gamma_s$ with opposite vertex $x_{s/2}$. In the Euclidean
comparison triangle the squared median length is half the sum of
the squares of the adjacent sides minus one quarter of the squared
base length. The coefficient of the integral
over each half is $s/4$. By \eqref{pub:speed},
$d_2(x_s,\varphi(t))=s\|v_s\|_{2,\nu_{\varphi(t-s)}}$.
We use the second nonnegative summand in \eqref{geodesic-weighted-loss} of Lemma~\ref{initial-speed} with $x=t-s$ and $z=t$ to estimate
\begin{align*}
 d_2\big(x_{s/2},\gamma_s(t-s/2)\big)^2
 &\le \tfrac12 d_2(x_s,x_{s/2})^2+\tfrac12 d_2(x_{s/2},\varphi(t))^2\\
 &\quad-\tfrac14 d_2(x_s,\varphi(t))^2\\
 &\le\frac{s}{4}\int_{t-s}^t E(r)\,dr
                  -\frac{s^2}{4}\|v_s\|_{2,\nu_{\varphi(t-s)}}^2\\
 &=\frac{s^2}{4}\left(\frac1s\int_{t-s}^t E(r)\,dr
                        -\|v_s\|_{2,\nu_{\varphi(t-s)}}^2\right)
 \le\frac{s^2}{4}I_s(t).
\end{align*}
The restriction of $\gamma_h$ to $[t-s,t]$ is a constant-speed
segment from $p_s$ to $\varphi(t)$ by \eqref{geodesic-distance}.
Its midpoint is $p_{s/2}$. When traversed in reverse, this segment and $\gamma_s$ both start at $\varphi(t)$.
In the Euclidean comparison triangle the segment joining the midpoints
has half the length of the opposite side. Thus, by triangle comparison,
$d_2(\gamma_s(t-s/2),p_{s/2})\le d_2(x_s,p_s)/2$.
By the triangle inequality,
\[
 \delta_{s/2}\le \frac2s\big(d_2(x_{s/2},\gamma_s(t-s/2))
             +d_2(\gamma_s(t-s/2),p_{s/2})\big)
 \le \sqrt{I_s(t)}+\delta_s .
\]
For $s=2^j\ell$ this reads
$\delta_{2^{j-1}\ell}-\delta_{2^j\ell}\le\sqrt{I_{2^j\ell}(t)}$.
Summing the left sides for $1\le j\le k$ and cancelling consecutive terms, we obtain
$\delta_\ell-\delta_{2^k\ell}=\delta_\ell-\delta_h$. Hence
\begin{equation}\label{point-comparison}
 \delta_\ell\le \delta_h+\sum_{j=1}^k\sqrt{I_{2^j\ell}(t)}
          =\sum_{j=1}^k\sqrt{I_{2^j\ell}(t)} .
\end{equation}
For $k=0$ the sum is empty and $\delta_\ell=0$.

\paragraph{Step 2.}
The reversed segment $r\mapsto\gamma_h(t-rh)$ on $[0,1]$ joins
$\varphi(t)$ to $x_h$ and equals $p_\ell$ at $r=\ell/h$.
At this parameter, \eqref{pub:barrier} reads
\[
 -\frac{\ell}{h}\|x_h-\varphi(t)\|_\infty
 \le p_\ell-\varphi(t)\le\frac{\ell}{h}(x_h-\varphi(t))
 \le\frac{\ell}{h}\|x_h-\varphi(t)\|_\infty .
\]
Since $0<h\le1/2$ and $t-h\ge0$, we have by Proposition~\ref{mod}
\[
 \frac{\|x_h-\varphi(t)\|_\infty}{h}
 \le\frac{C_1\sqrt{h\log(e/h)}}{h}
 =C_1\sqrt{\frac{\log(e/h)}{h}}\le m .
\]
After multiplication by $\ell$, we conclude from the two inequalities above that
$\varphi(t)-m\ell\le p_\ell\le\varphi(t)+m\ell$.

Let $\sigma$ be the weak geodesic on $[0,1]$ from $x_\ell$ to
$p_\ell$. By Lemma~\ref{geodesic-comparison} the segment from
$x_\ell$ to $\varphi(t)$ is $r\mapsto\gamma_\ell(t-\ell+r\ell)$.
If we add either affine function $\pm rm\ell$, the initial point
remains fixed and the final point shifts by $\pm m\ell$.
By monotonicity in the final endpoint, for $0<r\le1$ we have
\[
 \gamma_\ell(t-\ell+r\ell)-rm\ell
 \le \sigma(r)\le
 \gamma_\ell(t-\ell+r\ell)+rm\ell .
\]
In particular,
$|\gamma_\ell(t-\ell+r\ell)-\sigma(r)|\le rm\ell$ pointwise.
We add and subtract $\sigma(r)$, divide by $r\ell>0$ and take the positive part. Then
\[
 \left(\left|\frac{\gamma_\ell(t-\ell+r\ell)-x_\ell}{r\ell}\right|
             -m\right)_+
       \le \frac{|\sigma(r)-x_\ell|}{r\ell}.
\]
The potential $p_\ell$ is a bounded slice of $\gamma_h$, so
$\sigma(r)$ is bounded as well by \eqref{pub:barrier}.
The norm with respect to $\nu_{\varphi(t-\ell)}$ is bounded by
the norm with respect to the sum of the two endpoint measures.
We apply Lemma~\ref{lem:darvas-endpoint} to $x_\ell,\sigma(r)$ and then use \eqref{geodesic-distance} on $\sigma$ to obtain
\[
 \frac{\|\sigma(r)-x_\ell\|_{2,\nu_{\varphi(t-\ell)}}}{r\ell}
 \le C\frac{d_2(x_\ell,\sigma(r))}{r\ell}
 =C\frac{d_2(x_\ell,p_\ell)}{\ell}=C \delta_\ell .
\]
The endpoints of $\gamma_\ell$ are smooth. Its time derivative is
continuous up to the boundary by Lemma~\ref{geodesic-comparison}.
By the fundamental theorem of calculus,
\begin{align*}
 &\left\|\frac{\gamma_\ell(t-\ell+r\ell)-x_\ell}{r\ell}
                -v_\ell\right\|_\infty\\
 &\quad\le\frac1{r\ell}\int_0^{r\ell}
      \|\dot\gamma_\ell(t-\ell+y)-v_\ell\|_\infty\,dy\\
 &\quad\le\sup_{0\le y\le r\ell}
      \|\dot\gamma_\ell(t-\ell+y)-v_\ell\|_\infty
       \longrightarrow0\qquad(r\downarrow0).
\end{align*}
The map $a\mapsto(|a|-m)_+$ is $1$-Lipschitz, so the same holds
after truncating both the difference quotient and its limit.
The $L^2(\nu_{\varphi(t-\ell)})$ error is bounded by the uniform error
because $\nu_{\varphi(t-\ell)}(M)=1$. We may therefore pass to the limit on the left alone and conclude that
\begin{equation}\label{initial-excess}
 \|(|v_\ell|-m)_+\|_{2,\nu_{\varphi(t-\ell)}}\le C \delta_\ell .
\end{equation}
In particular we never differentiate $\sigma$. Its terminal
potential $p_\ell$ need not be smooth.

\paragraph{Step 3.}
For $s=\ell$ in \eqref{geodesic-weighted-loss}, we may discard the nonnegative difference between the mean energy and the squared geodesic speed. Thus
\[
 \|f(t-\ell)-v_\ell\|_{2,\nu_{\varphi(t-\ell)}}^2\le I_\ell(t).
\]
Since $|a|\le|a-b|+|b|$, we have
$(|a|-m)_+\le|a-b|+(|b|-m)_+$ pointwise. Here we take
$a=f(t-\ell)$ and $b=v_\ell$. By the triangle inequality in the initial measure, together with \eqref{initial-excess} and \eqref{point-comparison}, we obtain
\begin{align*}
 b_m(t-\ell)
 &\le \|f(t-\ell)-v_\ell\|_{2,\nu_{\varphi(t-\ell)}}
       +\|(|v_\ell|-m)_+\|_{2,\nu_{\varphi(t-\ell)}}\\
 &\le \sqrt{I_\ell(t)}+C \delta_\ell
 \le \sqrt{I_\ell(t)}+C\sum_{j=1}^k\sqrt{I_{2^j\ell}(t)} .
\end{align*}
The first term corresponds to $j=0$. We apply Cauchy--Schwarz to the coefficients $(1,C,\ldots,C)$ and the $k+1$ square roots of the weighted losses to obtain
\[
 b_m(t-\ell)^2
 \le (1+kC^2)\sum_{j=0}^k I_{2^j\ell}(t)
 \le \max(1,C^2)(k+1)\sum_{j=0}^k I_{2^j\ell}(t).
\]
This proves \eqref{gt-time}.
\end{proof}

\subsection{Decay of the curvature tail and logarithmic moments}\label{sec:iter}

In this subsection we prove decay of the curvature tail and deduce
the logarithmic moment bounds. We average the estimates of
Propositions~\ref{interval-tail} and~\ref{excess} over intervals
with a common final time. The key point is that the integral of
the weighted loss over all shorter scales is controlled by the
energy lost on the longest interval.

\begin{auxlemma}\label{loss-average}
For $0<b\le t<T$, the weighted loss in \eqref{loss-weight} satisfies
\begin{equation}\label{loss-average-id}
 \int_0^b I_s(t)\,\frac{ds}{s}
 =2\int_{t-b}^t\left(1-\sqrt{\frac{t-r}{b}}\right)\mathcal S(r)\,dr
 \le 2\Lambda(t-b,t).
\end{equation}
In particular, for $0<a\le b$ and any integer $j\ge0$ with
$2^jb\le t$,
\begin{equation}\label{loss-average-dyadic}
 \int_a^b I_{2^j\ell}(t)\,\frac{d\ell}{\ell}
 \le 2\Lambda(t-2^jb,t).
\end{equation}
\end{auxlemma}
\begin{proof}
The integrand in the expansion of \eqref{loss-weight} is nonnegative.
For fixed $r<t$, the conditions $0<s\le b$ and $t-s\le r\le t$
are equivalent to $t-b\le r<t$ and $t-r\le s\le b$.
The endpoint $r=t$ has measure zero. We may therefore use Tonelli's theorem to write
\begin{align*}
 \int_0^b I_s(t)\,\frac{ds}{s}
 &=\int_0^b\int_{t-s}^t
      \frac{\sqrt{t-r}}{s^{3/2}}\mathcal S(r)\,dr\,ds\\
 &=\int_{t-b}^t\mathcal S(r)\sqrt{t-r}
                   \left(\int_{t-r}^b s^{-3/2}\,ds\right)dr .
\end{align*}
For $t-b\le r<t$ the inner factor is
\[
 \sqrt{t-r}\int_{t-r}^b s^{-3/2}\,ds
 =2\sqrt{t-r}\big((t-r)^{-1/2}-b^{-1/2}\big)
 =2\left(1-\sqrt{\frac{t-r}{b}}\right).
\]
This factor lies between zero and two. We therefore obtain \eqref{loss-average-id} by integration against $\mathcal S(r)$, with convergence even at $s=0$. Finally, for $s=2^j\ell$ we have $ds/s=d\ell/\ell$,
so by nonnegativity and \eqref{loss-average-id} we have
\[
 \int_a^b I_{2^j\ell}(t)\,\frac{d\ell}{\ell}
 =\int_{2^ja}^{2^jb}I_s(t)\,\frac{ds}{s}
 \le\int_0^{2^jb}I_s(t)\,\frac{ds}{s}
 \le2\Lambda(t-2^jb,t).
\]
\end{proof}

At each scale we estimate the curvature tail at the final time together with the energy lost immediately before that time. For $n\ge1$ we write $r_n=e^{-n^3}$. Whenever $r_n\le t<T$ we set
\begin{equation}\label{tail-def}
 H_n(t)=\Lambda(t-r_n,t)+Q(e^{n^3},t).
\end{equation}
We choose the interval lengths so that even after repeated doubling the intervals fit inside the preceding time scale. By averaging over these lengths, we absorb the errors from the midpoint comparisons and obtain a contraction. The tail then decays exponentially in the level index, fast enough to sum the polynomial logarithmic weights.

\begin{proposition}\label{gt-decay}
Let $\varphi$ solve \eqref{flow-pot} on a compact K\"ahler surface
for $0\le t<T<\infty$. There are constants $C,c>0$ such that
\begin{equation}\label{gt-decay-est}
 \sup_{0\le t<T} Q(e^{n^3},t)\le C e^{-cn}\qquad(n=1,2,\ldots).
\end{equation}
In particular, for every $q>0$,
\begin{equation}\label{gt-log}
 \sup_{0\le t<T}\frac{1}{V}\int_M R^2\log^q(e+|R|)\,\omega_\varphi^2<\infty .
\end{equation}
\end{proposition}
\begin{proof}
We first prove that there are $c,C>0$ and $n_0\ge2$ such that
for every integer $n\ge n_0$ and $r_{n-1}\le t<T$,
\begin{equation}\label{gt-contract}
 H_n(t)\le\tfrac12 H_{n-1}(t)+Ce^{-cn}.
\end{equation}
We then iterate this estimate and sum over the curvature levels.

\paragraph{Step 1.}
We fix $0<\epsilon<1$ and put $k=\lfloor\epsilon n\rfloor$.
For $\ell\in[r_n,e^{n^2}r_n]$ we take
\[
 h=2^k\ell,\qquad A=\ell^{-1/2},\qquad
 m=C_1\sqrt{\log(e/h)/h}
\]
with $C_1$ from Proposition~\ref{excess}. Let $C_0$ be the
constant in Proposition~\ref{interval-tail}. We check that both
propositions apply simultaneously for every length in this range.
Since $k\le n$ and $\ell\le e^{n^2}r_n$,
\begin{align*}
 \log\frac{h}{r_{n-1}}
 &\le k\log 2+n^2-n^3+(n-1)^3\\
 &=k\log 2-2n^2+3n-1\\
 &\le-2n^2+(3+\log 2)n-1 .
\end{align*}
The last expression is negative for all sufficiently large $n$,
independently of $\epsilon$. As $r_{n-1}\le t$ and
$r_{n-1}\le e^{-1}<1/2$ for $n\ge2$, we have
\[
 0<r_n\le\ell\le 2^j\ell\le h\le r_{n-1}\le\min(t,1/2)
 \qquad(0\le j\le k).
\]
In particular $A\ge1$. Since $\ell\ge r_n$, we also have
\[
 C_0A\le C_0r_n^{-1/2}=C_0 e^{n^3/2}\le e^{n^3}
 \qquad\text{as soon as } n^3\ge2\log C_0 .
\]
Here we take the smallest $m$ allowed by \eqref{gt-time}.
Since $\ell/h=2^{-k}$ and $\log(e/h)\le\log(e/r_n)=1+n^3$,
\[
 \frac{m^2}{A^2}
   = C_1^2\frac{\ell}{h}\log(e/h)
   \le C_1^2\,2^{-k}(1+n^3).
\]
The loss and the tail can be compared separately. First,
\[
 \Lambda(t-\ell,t)-\Lambda(t-r_n,t)
 =\int_{t-\ell}^{t-r_n}\mathcal S(r)\,dr\ge0 .
\]
Second, $\{|f(t)|>e^{n^3}\}\subseteq\{|f(t)|>C_0A\}$, and
both integrals defining the tails use the same nonnegative
integrand and the same measure at time $t$. Hence
$Q(e^{n^3},t)\le Q(C_0A,t)$. For the larger quantities we have by \eqref{interval-tail-est}
\begin{align*}
 H_n(t)
 &\le \Lambda(t-\ell,t)+Q(C_0 A,t)\\
 &\le C\big(b_m(t-\ell)^2+\ell\mathcal S(t-\ell)
                         +\ell m^2+I_\ell(t)\big)
\end{align*}
Here we used \eqref{tail-def} and $\ell m^2=m^2/A^2$.
By Proposition~\ref{excess} and the fact
that $I_\ell(t)$ is the summand for $j=0$,
\[
 b_m(t-\ell)^2+I_\ell(t)
 \le C(k+1)\sum_{j=0}^k I_{2^j\ell}(t)+I_\ell(t)
 \le (C+1)(k+1)\sum_{j=0}^k I_{2^j\ell}(t).
\]
Since $1+n^3\le2n^3$, we conclude from these estimates that
\begin{equation}\label{length-bound}
 H_n(t)\le C\left(\ell\mathcal S(t-\ell)
       +(k+1)\sum_{j=0}^k I_{2^j\ell}(t)+n^3 2^{-k}\right).
\end{equation}

\paragraph{Step 2.}
We keep $t,n,k$ fixed and integrate \eqref{length-bound} against
$d\ell/\ell$ on $[r_n,e^{n^2}r_n]$. The length in this measure is
\[
 \int_{r_n}^{e^{n^2}r_n}\frac{d\ell}{\ell}
 =\log(e^{n^2}r_n)-\log r_n=n^2 .
\]
Although the truncation level varies with $\ell$, it no longer
appears in \eqref{length-bound}. Thus the left side integrates to
$n^2H_n(t)$ and the last term inside the parentheses to $n^5 2^{-k}$.

For the first term we cancel $\ell$ and substitute $r=t-\ell$.
Since $e^{n^2}r_n\le r_{n-1}$, it follows that
\begin{align*}
 \int_{r_n}^{e^{n^2}r_n}\ell\mathcal S(t-\ell)\,\frac{d\ell}{\ell}
 &=\int_{t-e^{n^2}r_n}^{t-r_n}\mathcal S(r)\,dr\\
 &\le\int_{t-r_{n-1}}^t\mathcal S(r)\,dr
 =\Lambda(t-r_{n-1},t).
\end{align*}
For $0\le j\le k$ we have $2^je^{n^2}r_n\le r_{n-1}$ by Step~1.
We now apply \eqref{loss-average-dyadic} of Lemma~\ref{loss-average} with $a=r_n$ and $b=e^{n^2}r_n$ to obtain
\begin{align*}
 \int_{r_n}^{e^{n^2}r_n} I_{2^j\ell}(t)\,\frac{d\ell}{\ell}
 &\le 2\Lambda(t-2^je^{n^2}r_n,t)\\
 &\le 2\Lambda(t-r_{n-1},t).
\end{align*}
The sum has $k+1$ terms and carries a further factor $k+1$.
Since $\Lambda(t-r_{n-1},t)\le H_{n-1}(t)$, we conclude that
\begin{align*}
 n^2H_n(t)
 &\le C\big((1+2(k+1)^2)\Lambda(t-r_{n-1},t)+n^5 2^{-k}\big)\\
 &\le 3C(k+1)^2H_{n-1}(t)+Cn^5 2^{-k}.
\end{align*}
Dividing by $n^2$, we obtain
\[
 H_n(t)\le C_2\frac{(k+1)^2}{n^2}H_{n-1}(t)+C_2n^3 2^{-k},
\]
where $C_2$ is independent of $\epsilon,n,t$. We may now fix
$0<\epsilon<1$ so that $4C_2\epsilon^2\le1/2$.
For $n\ge1/\epsilon$ we have $k+1\le\epsilon n+1\le2\epsilon n$, so
\[
 C_2\frac{(k+1)^2}{n^2}\le4C_2\epsilon^2\le\tfrac12 .
\]
On the other hand $k\ge\epsilon n-1$. With $c=\epsilon(\log 2)/2$
we obtain
\[
 n^3 2^{-k}\le 2n^3e^{-2cn}
 \le 2\left(\frac{3}{ce}\right)^3 e^{-cn},
\]
since $x^3e^{-cx}$ attains its maximum on $[0,\infty)$ at $x=3/c$.
Thus \eqref{gt-contract} holds once $n_0$ satisfies the bounds in Steps~1 and~2.

\paragraph{Step 3.}
We take $\tau=T/2$ and increase $n_0$ if necessary so that
$r_{n_0-1}\le\tau$. If $\tau\le t<T$ and $n\ge n_0$, then
$r_{n-1}\le r_{n_0-1}\le t$. Hence we may apply \eqref{gt-contract}
at every index from $n_0$ through $n$ with the same endpoint $t$.
The starting value is uniformly bounded because
\begin{align*}
 H_{n_0-1}(t)
 &=E(t-r_{n_0-1})-E(t)+Q(e^{(n_0-1)^3},t)\\
 &\le E(t-r_{n_0-1})-E(t)+E(t)\le E(0).
\end{align*}
Here $Q(s,t)\le E(t)$ for every $s>0$, since the tail integral
is taken over a subset of $M$.

We choose $0<c'<\min(c,\log 2)$. Multiplying \eqref{gt-contract} by $e^{c'n}$, we obtain
\[
 e^{c'n}H_n(t)
 \le \frac{e^{c'}}2\,e^{c'(n-1)}H_{n-1}(t)+Ce^{-(c-c')n}.
\]
At each substitution the preceding terms acquire a factor
$e^{c'}/2$. Thus the starting value acquires $n-n_0+1$ factors,
and the error at index $j$ acquires $n-j$ factors. We obtain
\begin{align*}
 e^{c'n}H_n(t)
 &\le \left(\frac{e^{c'}}2\right)^{n-n_0+1}
       e^{c'(n_0-1)}H_{n_0-1}(t)\\
 &\quad+C\sum_{j=n_0}^n\left(\frac{e^{c'}}2\right)^{n-j}e^{-(c-c')j}\\
 &\le e^{c'(n_0-1)}E(0)+C\sum_{i=0}^{n-n_0}\left(\frac{e^{c'}}2\right)^i\\
 &\le e^{c'(n_0-1)}E(0)+\frac{C}{1-e^{c'}/2}.
\end{align*}
We used $e^{-(c-c')j}\le1$ and $e^{c'}/2<1$. It follows that
$Q(e^{n^3},t)\le H_n(t)\le Ce^{-c'n}$ for $t\ge\tau$ and $n\ge n_0$.

For the remaining times, we use smoothness on the compact set $M\times[0,\tau]$ to choose an integer $N\ge n_0$ with
$e^{N^3}\ge\sup_{M\times[0,\tau]}|f|$. Then
$Q(e^{n^3},t)=0$ for $n\ge N$ and $0\le t\le\tau$.
For every $1\le n<N$ and every $0\le t<T$ we have
\[
 Q(e^{n^3},t)\le E(0)\le E(0)e^{c'(N-1)}e^{-c'n}.
\]
After increasing the constant and renaming $c'$ as $c$, we obtain \eqref{gt-decay-est} without assuming any regularity at $T$.

\paragraph{Step 4.}
We fix $q>0$ and a time $t<T$. On $\{|f|\le e\}$ the contribution
to the logarithmic moment is bounded by
\[
 \frac1V\int_{\{|f|\le e\}} f^2\log^q(e+|f|)\,\omega_\varphi^2
 \le \log^q(2e)\,E(0).
\]
The remaining set is the disjoint union of the sets
$\{e^{n^3}<|f|\le e^{(n+1)^3}\}$ for $n\ge1$. On each such set,
\[
 \log(e+|f|)\le \log\!\big(2e^{(n+1)^3}\big)
 =(n+1)^3+\log 2\le(1+\log 2)(n+1)^3 .
\]
By the definition of the tail at the lower threshold,
\begin{align*}
 &\frac1V\int_{\{e^{n^3}<|f|\le e^{(n+1)^3}\}}
              f^2\log^q(e+|f|)\,\omega_\varphi^2\\
 &\qquad\le C_q(n+1)^{3q}\frac1V
         \int_{\{|f|>e^{n^3}\}} f^2\,\omega_\varphi^2\\
 &\qquad=C_q(n+1)^{3q}Q(e^{n^3},t).
\end{align*}
Summing the nonnegative contributions and using \eqref{gt-decay-est},
we obtain
\[
 \frac1V\int_M f^2\log^q(e+|f|)\,\omega_\varphi^2
 \le C_q E(0)+C_q C\sum_{n=1}^\infty(n+1)^{3q}e^{-cn}.
\]
The bound is uniform in $t$, since the ratio of successive terms is
$e^{-c}((n+2)/(n+1))^{3q}\to e^{-c}<1$.

Finally $R=f+\underline R$ and
$e+|R|\le(e+|f|)(1+|\underline R|)$. Since $\log(e+|f|)\ge1$,
\begin{align*}
 \log(e+|R|)
 &\le \log(e+|f|)+\log(1+|\underline R|)\\
 &\le \big(1+\log(1+|\underline R|)\big)\log(e+|f|).
\end{align*}
For $|f|\ge1$ we also have $R^2\le(1+|\underline R|)^2f^2$.
For $|f|<1$ we have $|R|\le1+|\underline R|$. Since $\nu_\varphi(M)=1$, we conclude from the two cases that
\[
 \frac1V\int_M R^2\log^q(e+|R|)\,\omega_\varphi^2
 \le C_{q,\underline R}\left(1+
 \frac1V\int_M f^2\log^q(e+|f|)\,\omega_\varphi^2\right).
\]
The bound is uniform in $0\le t<T$, as required in \eqref{gt-log}.
\end{proof}

\section{Pointwise bounds for the metric}\label{sec:metric}

In this section we prove uniform equivalence of the evolving and
background metrics. We first bound the volume density from both
sides and then bound the trace of the background metric with
respect to the evolving metric. Both arguments use the same
iteration on superlevel sets.

We begin by collecting the identities on a single time slice and
the uniform integral bounds supplied by the flow. Following Chen--Cheng~\cite{CC} and Li--Zhang--Zheng~\cite{LZZ}, we work with the coupled equations for the potential and the logarithm of the volume density.

\begin{lemma}\label{slice-data}
Let $(M,g)$ be a compact K\"ahler surface and let
$\varphi\in\mathcal H_{\omega_g}$. We use the notation
\[
 \rho=\frac{\omega_\varphi^2}{\omega_g^2},\qquad
 F=\log\rho,\qquad \Xi=\operatorname{tr}_\varphi\omega_g .
\]
Then
\begin{equation}\label{slice-identities}
 \begin{aligned}
 \Ric_\varphi&=\Ric_g-\sqrt{-1}\partial\bar\partial F,\\
 \Delta_\varphi F&=\operatorname{tr}_\varphi\Ric_g-R,\qquad
 \Delta_\varphi\varphi=2-\Xi .
 \end{aligned}
\end{equation}
Moreover, with $K_g$ depending only on the background metric,
\begin{equation}\label{slice-trace}
 \frac1V\int_M\Xi\,\omega_\varphi^2=2,\qquad
 |\omega_g|_\varphi\le\Xi,\qquad
 |\Ric_g|_\varphi+|\operatorname{tr}_\varphi\Ric_g|\le K_g\Xi .
\end{equation}
We also choose $K_g$ so that $-K_g\omega_g\le\Ric_g\le K_g\omega_g$.
If $\varphi(t)$ solves \eqref{flow-pot} for $0\le t<T<\infty$,
then for each $1<p_0<4/3$ there is a constant
$C_0=C_0(M,g,\varphi_0,T,p_0)$ such that every slice satisfies
\begin{equation}\label{static}
  \|\rho\|_{p_0,\nu_g}+\operatorname{osc}\varphi
     +\frac{1}{V}\int_M R^2\log^{12}(e+|R|)\,\omega_\varphi^2\le C_0 .
\end{equation}
\end{lemma}
\begin{proof}
In holomorphic coordinates the volume ratio is the quotient of the
Hermitian determinants. Thus
\[
 \sqrt{-1}\partial\bar\partial F
 =\sqrt{-1}\partial\bar\partial
   \big(\log\det((g_\varphi)_{i\bar j})-\log\det(g_{i\bar j})\big)
 =\Ric_g-\Ric_\varphi .
\]
Taking the trace with respect to $g_\varphi$, we obtain the equation for $F$. For $\varphi$, we take the same trace in $\sqrt{-1}\partial\bar\partial\varphi=\omega_\varphi-\omega_g$ and use $\operatorname{tr}_\varphi\omega_\varphi=2$. Upon integration we obtain the first identity in \eqref{slice-trace}, since $\int_M\Delta_\varphi\varphi\,\omega_\varphi^2=0$.

In a $g_\varphi$-unitary frame diagonalizing $\omega_g$ with eigenvalues $\lambda_1,\lambda_2>0$, we have
$|\omega_g|_\varphi^2=\lambda_1^2+\lambda_2^2\le\Xi^2$.
The background norm of $\Ric_g$ is bounded on $M$. Since the
background lengths of the two frame vectors are $\sqrt{\lambda_i}$,
the components in this frame satisfy
$|(\Ric_g)_{i\bar j}|\le C\sqrt{\lambda_i\lambda_j}$. Hence
\[
 |\Ric_g|_\varphi^2\le C^2\sum_{i,j}\lambda_i\lambda_j=C^2\Xi^2,
 \qquad |\operatorname{tr}_\varphi\Ric_g|
 \le C\sum_i\lambda_i=C\Xi .
\]
We may enlarge $K_g$ so that also
$-K_g\omega_g\le\Ric_g\le K_g\omega_g$.
Along the flow we take $a=p_0-1\in(0,1/3)$ in Proposition~\ref{pos}.
Since
\[
 \|\rho\|_{p_0,\nu_g}
 =\left(\frac1V\int_M\rho^{1+a}\,\omega_g^2\right)^{1/p_0},
 \qquad \operatorname{osc}_M\varphi\le2\|\varphi\|_\infty ,
\]
the first two terms in \eqref{static} are uniformly bounded.
For the last term we apply Proposition~\ref{gt-decay} with $q=12$.
\end{proof}

In the rest of this section we work on a single smooth slice
satisfying \eqref{static} for some $p_0>1$. The restriction
$p_0<4/3$ was used only to obtain this hypothesis along the flow.
Unless otherwise indicated, constants depend only on
$M,\omega_g,p_0,C_0$. Subtracting $\sup_M\varphi$ preserves the
metric and all terms in \eqref{static}, so we may assume
$-C_0\le\varphi\le0$. We use the Hermitian norm for Ricci forms
and the real norm for gradients and Hessians. In particular,
$|\Ric^{\mathrm R}_\varphi|_\varphi^2=2|\Ric_\varphi|_\varphi^2$.

\subsection{Two-sided bounds for the volume density}\label{sec:levels}

In this subsection we bound the volume density from above and below.
We apply a superlevel set iteration to the logarithm of the density
and its negative, correcting each by a multiple of the potential.
In the next subsection we use the same iteration to bound the trace.

For functions supported on sets of small volume, we first derive a Dirichlet inequality using the barrier from Lemma~\ref{small-barrier}. To track the dependence on the volume of the support, we integrate by parts and complete a square. With the logarithmic moment bound we can then sum the successive level increments.

\begin{auxlemma}\label{level-iteration}
Let $\omega_\varphi$ be a smooth K\"ahler metric in $[\omega_g]$ with
$\|\rho\|_{p_0,\nu_g}+\operatorname{osc}\varphi\le K$, $p_0>1$.
There are $C,m_0>0$ depending only on $M,\omega_g,p_0,K$ such that
for every open set $\Omega\subset M$ of measure $0<m=\nu_\varphi(\Omega)\le m_0$
and every $v\in W^{1,2}_0(\Omega)$ one has
\begin{equation}\label{gt-FK}
 \int_\Omega v^2\,\omega_\varphi^2\le C\sqrt m\log(e/m)
                  \int_\Omega|\nabla v|_\varphi^2\,\omega_\varphi^2 .
\end{equation}
Suppose in addition that
$G\ge0$ is measurable, $U$ is smooth and real, and
\[
 \frac{1}{V}\int_M G^2\log^{12}(e+G)\,\omega_\varphi^2\le A .
\]
Assume that for $k\ge k_*$ and $0<h\le1$, the test
$v=\min(h,(U-k)_+)$ satisfies
\begin{equation}\label{level-test}
 \frac{1}{V}\int_M |\nabla v|_\varphi^2\,\omega_\varphi^2
 \le\frac{A}{V}\int_{\{U>k\}}(1+G)\,\omega_\varphi^2 .
\end{equation}
There exist $B>0$ and an integer $j_*\ge1$, depending only on
$M,\omega_g,p_0,K,A$, such that for every integer $j_0\ge j_*$
and every $k_{j_0}\ge k_*$,
\begin{equation}\label{level-bound}
 \nu_\varphi\{U>k_{j_0}\}\le e^{-j_0}\quad\Longrightarrow\quad
 \sup_M U\le k_{j_0}+B\sum_{j=j_0}^\infty j^{-5/2}.
\end{equation}
\end{auxlemma}
\begin{proof}
We first prove \eqref{gt-FK}, then use it to compare the volumes
of two successive superlevel sets.

\paragraph{Step 1.}
We may take $m_0=1/8$. For $v\in C^\infty_c(\Omega)$ we apply
Lemma~\ref{small-barrier} with $S=\operatorname{supp} v$ and
the metric $\omega_\varphi$. The resulting
barrier satisfies
\[
 \frac{-\Delta_\varphi B_\Omega}{B_\Omega}\ge\frac{1}{C\sqrt{2m}\log(e/m)}
                 \qquad\text{on }\operatorname{supp}v .
\]
Since $B_\Omega\ge1$, the function $v^2/B_\Omega$ is a smooth
compactly supported test on $\Omega$. Its derivative is
\[
 \partial(v^2/B_\Omega)=
 \frac{2v}{B_\Omega}\partial v-\frac{v^2}{B_\Omega^2}\partial B_\Omega .
\]
We integrate by parts with respect to the complex Laplacian to obtain
\begin{align*}
 &\frac{1}{V}\int_\Omega\frac{-\Delta_\varphi B_\Omega}{B_\Omega}v^2\,\omega_\varphi^2\\
 &\qquad=\frac{1}{V}\int_\Omega\left(2\operatorname{Re}\left\langle
      \frac{v\partial B_\Omega}{B_\Omega},\partial v\right\rangle_\varphi
          -\left|\frac{v\partial B_\Omega}{B_\Omega}\right|_\varphi^2\right)\,\omega_\varphi^2\\
 &\qquad=\frac1V\int_\Omega\left(
 |\partial v|_\varphi^2-
 \left|\partial v-\frac{v\partial B_\Omega}{B_\Omega}\right|_\varphi^2
 \right)\omega_\varphi^2\\
 &\qquad\le\frac{1}{V}\int_\Omega|\partial v|_\varphi^2\,\omega_\varphi^2 .
\end{align*}
The left side dominates
$c\|v\|_{2,\nu_\varphi}^2/(\sqrt m\log(e/m))$. We recover \eqref{gt-FK} after using $2|\partial v|_\varphi^2=|\nabla v|_\varphi^2$ and multiplying by $V$. The constants are independent of the support
and cutoff. Approximation by compactly supported smooth functions
in $W^{1,2}_0(\Omega)$ passes both quadratic integrals to the limit.
For $\Omega=\{U>k\}$, the truncation
$v_\delta=\min(h,(U-k-\delta)_+)$ has support in the compact
subset $\{U\ge k+\delta\}$ of $\Omega$ for every $\delta>0$.
It is Lipschitz and can be approximated in $W^{1,2}$ by smooth
functions supported in $\Omega$. By the chain rule,
\[
 \nabla v_\delta=\mathbf1_{\{k+\delta<U<k+h+\delta\}}\nabla U,
 \qquad \nabla v=\mathbf1_{\{k<U<k+h\}}\nabla U
 \quad\text{almost everywhere}.
\]
On any level set the points where $\nabla U\ne0$ lie locally
on smooth hypersurfaces and have zero volume. Thus the gradients
converge almost everywhere as $\delta\downarrow0$. Since
$|v_\delta-v|\le\delta$ and $|\nabla v_\delta|_\varphi\le|\nabla U|_\varphi$,
$v_\delta\to v$ in $W^{1,2}$ by dominated convergence.
In particular $v\in W^{1,2}_0(\Omega)$ even for a critical level.

\paragraph{Step 2.}
We fix $k\ge k_*$ and suppose $\Omega=\{U>k\}$ has measure
$m\le e^{-j}$, where $j\ge1$ and $e^{-j}\le m_0$.
The claim is immediate if $m=0$. Otherwise set
$S_j=\Omega\cap\{G>e^{j/4}\}$. On $S_j$ we have
$\log(e+G)\ge j/4$, so
\begin{align*}
 \frac1V\int_{S_j}G\,\omega_\varphi^2
 &\le\left(\frac1V\int_{S_j}G^2\log^{12}(e+G)\,\omega_\varphi^2\right)^{1/2}
       \left(\frac1V\int_{S_j}\frac{\omega_\varphi^2}{\log^{12}(e+G)}\right)^{1/2}\\
 &\le \sqrt{A}\,(4/j)^6\sqrt m .
\end{align*}
On the complementary set $G\le e^{j/4}$. Therefore
\[
 \nu_\varphi(\Omega)+\frac1V\int_{\Omega\setminus S_j}G\,\omega_\varphi^2
 \le (1+e^{j/4})m\le 2e^{-3j/4}.
\]
Combining the two estimates and using $\sqrt m\le e^{-j/2}$, we obtain
\[
 \frac1V\int_\Omega(1+G)\,\omega_\varphi^2
 \le 2e^{-3j/4}+4^6\sqrt A\,j^{-6}e^{-j/2}
 \le C e^{-j/2}j^{-6},
\]
since $\sup_{j\ge1}j^6e^{-j/4}<\infty$.
The derivative of $\sqrt m\log(e/m)$ is
$(\log(e/m)-2)/(2\sqrt m)\ge0$ for $m\le e^{-1}$, so this function is
bounded by $(1+j)e^{-j/2}$. The test belongs to $W^{1,2}_0(\Omega)$
by the approximation in Step~1 and equals $h$ on
$\{U>k+h\}$. By \eqref{gt-FK} and \eqref{level-test},
\begin{align*}
 h^2\nu_\varphi\{U>k+h\}
 &\le\frac{1}{V}\int_\Omega v^2\,\omega_\varphi^2\\
 &\le C\sqrt m\log(e/m)\frac1V
           \int_\Omega|\nabla v|_\varphi^2\,\omega_\varphi^2\\
 &\le CA(1+j)e^{-j/2}\frac1V\int_\Omega(1+G)\,\omega_\varphi^2\\
 &\le C'e^{-j}j^{-5}.
\end{align*}
Here we used $1+j\le2j$ in the last line. In particular, $C'$
is independent of $k,h,j$ and of the starting level.

\paragraph{Step 3.}
Once $B>0$ satisfies $B^2\ge eC'$, we can choose an integer $j_*\ge1$
such that $e^{-j_*}\le m_0$ and $Bj_*^{-5/2}\le1$. Both
inequalities persist for $j\ge j_*$, so every increment below
is an admissible test height. For any $j_0\ge j_*$ and
$k_{j_0}\ge k_*$ as in \eqref{level-bound}, the levels are defined recursively by
$k_{j+1}=k_j+Bj^{-5/2}$. If $\nu_\varphi\{U>k_j\}\le e^{-j}$, we apply the preceding estimate with $h=Bj^{-5/2}$ to obtain
\[
 \nu_\varphi\{U>k_{j+1}\}\le \frac{C'e^{-j}j^{-5}}{(Bj^{-5/2})^2}
      = (C'/B^2)e^{-j}\le e^{-(j+1)} .
\]
This proves the volume bound at every level by induction.
The levels converge to $k_\infty=k_{j_0}+B\sum_{j\ge j_0}j^{-5/2}$.
For $j_0\ge2$ we compare the series with an integral to obtain
\begin{equation}\label{level-tail-sum}
 B\sum_{j=j_0}^\infty j^{-5/2}
 \le B\int_{j_0-1}^{\infty}x^{-5/2}\,dx
 =\frac{2B}{3(j_0-1)^{3/2}} .
\end{equation}
The open set $\{U>k_\infty\}$ has measure at most $e^{-j}$
for every $j\ge j_0$. It must be empty, since the smooth volume
form is positive on every nonempty open set. This proves
\eqref{level-bound}.
\end{proof}

To bound the volume density from above and below, we apply the preceding
iteration to both signs of its logarithm. In each case, we subtract a
large multiple of the potential to control the background Ricci term.

\begin{proposition}\label{gt-density}
Let $(M,\omega_g)$ be a compact K\"ahler surface and let
$\omega_\varphi$ be a smooth K\"ahler metric in $[\omega_g]$.
Under \eqref{static},
$\|F\|_\infty\le C$, or equivalently
$e^{-C}\omega_g^2\le\omega_\varphi^2\le e^C\omega_g^2$, where
$C=C(M,\omega_g,p_0,C_0)$.
\end{proposition}
\begin{proof}
We apply Lemma~\ref{level-iteration} once for each sign. The two iterations can start at the same level. After choosing this level, we verify the energy inequality for the truncations.

\paragraph{Step 1.}
We normalize the potential by $\sup_M\varphi=0$. For each choice of sign we consider
$U=\pm F-K_g\varphi$, where $K_g$ is as in Lemma~\ref{slice-data}.
By \eqref{slice-identities},
\[
 \Delta_\varphi U=\operatorname{tr}_\varphi(K_g\omega_g\pm \Ric_g)
                      \mp R-2K_g\ge-|R|-2K_g .
\]
Indeed $K_g\omega_g\pm\Ric_g$ is semipositive, so its trace
is nonnegative. Let $\alpha=\min(1,p_0-1)>0$. For either sign,
$e^{\alpha U}=\rho^{\pm\alpha}e^{-\alpha K_g\varphi}$.
Since $-C_0\le\varphi\le0$ and $\nu_\varphi=\rho\,\nu_g$, we have
\[
 \frac{1}{V}\int_M e^{\alpha U}\,\omega_\varphi^2
 \le e^{\alpha K_g C_0}\frac{1}{V}\int_M \rho^{1\pm\alpha}\omega_g^2
 \le e^{\alpha K_g C_0}(1+C_0^{p_0}).
\]
For the plus sign $1+\alpha\le p_0$, whereas for the minus sign
$0\le1-\alpha<1$. In both cases $x^{1\pm\alpha}\le1+x^{p_0}$
for $x>0$, and by \eqref{static} we have
$\frac1V\int_M\rho^{p_0}\,\omega_g^2\le C_0^{p_0}$.
In particular, to obtain the lower bound we need no negative moment of
$\rho$ with respect to $\nu_g$. On $\{U>k\}$ the exponential
exceeds $e^{\alpha k}$, and therefore
\[
 \nu_\varphi\{U>k\}
 \le\frac{e^{-\alpha k}}V\int_M e^{\alpha U}\,\omega_\varphi^2
 \le C e^{-\alpha k},
 \qquad C=e^{\alpha K_g C_0}(1+C_0^{p_0}).
\]

\paragraph{Step 2.}
For $k\ge0$ and $0<h\le1$ we test with $v=\min(h,(U-k)_+)$.
As in the proof of Lemma~\ref{level-iteration},
$\partial v=\mathbf 1_{\{k<U<k+h\}}\partial U$ almost everywhere.
Thus $\operatorname{Re}\langle\partial v,\partial U\rangle_\varphi
=|\partial v|_\varphi^2$. We test with $v$ and use $0\le v\le h$ to obtain
\begin{align*}
 \frac1V\int_M|\partial v|_\varphi^2\,\omega_\varphi^2
 =-\frac1V\int_M v\Delta_\varphi U\,\omega_\varphi^2
 \le\frac{h}{V}\int_{\{U>k\}}(|R|+2K_g)\,\omega_\varphi^2 .
\end{align*}
Since $|\nabla v|_\varphi^2=2|\partial v|_\varphi^2$ and $h\le1$,
we obtain \eqref{level-test} with $G=|R|$ and $k_*=0$.
Both this estimate and the moment bound in \eqref{static} hold
with $A=\max\{C_0,2,4K_g\}$. The constants $B,j_*$ of
Lemma~\ref{level-iteration} are thus the same for both signs.
We start the iteration at $j_0=\max\{2,j_*\}$ and $k_{j_0}=(j_0+\log C)/\alpha$.
Then $k_{j_0}\ge0$ and $Ce^{-\alpha k_{j_0}}=e^{-j_0}$.
From \eqref{level-bound} and \eqref{level-tail-sum} we conclude that
\[
 \pm F=U+K_g\varphi\le U
 \le k_{j_0}+\frac{2B}{3(j_0-1)^{3/2}} .
\]
Exponentiating both bounds for $F=\log\rho$, we obtain the desired conclusion.
\end{proof}

\subsection{The trace bound and uniform equivalence of the metrics}\label{sec:weighted}

In this subsection we prove that the metrics are uniformly equivalent.
Since we already have bounds for the determinant, it suffices to
bound the trace. To this end, we first establish a logarithmic moment
bound for the trace and then apply the level iteration to the trace
divided by its maximum.

We apply the Bochner formula to the holomorphic identity map. For the weighted integral estimates we need an inequality for the logarithm of the trace. Later, when estimating the trace itself, we retain the Ricci term in a form suitable for integration by parts.

\begin{auxlemma}\label{chernlu}
For any smooth K\"ahler metric $\omega_\varphi$ on $(M,\omega_g)$ we have,
with $C$ depending only on the reference metric,
\begin{equation}\label{gt-bochner}
 \Delta_\varphi\Xi\ge\langle\omega_g,\Ric_\varphi\rangle_\varphi-C\Xi^2,
 \qquad
 \Delta_\varphi\log\Xi\ge-|\Ric_\varphi|_\varphi-C\Xi .
\end{equation}
\end{auxlemma}
\begin{proof}
Let $A$ be the differential of the identity $(M,\omega_\varphi)\to(M,\omega_g)$.
It is a holomorphic section of the homomorphism bundle with
$\Xi=|A|_{\rm Hom}^2$, where the bundle norm uses $g_\varphi$ on
the domain and $g$ on the target. We give the pointwise computation
in the Chern--Lu formula following Chern~\cite{Chern} and Lu~\cite{Lu}.
See also Rubinstein~\cite{Rub}. We work in a
$g_\varphi$-unitary frame $e_1,e_2$ normal at the point and
diagonalizing $A^*A$ there. Since $\nabla''A=0$, we have
\[
 \partial_i\Xi=\langle\nabla'_i A,A\rangle_{\rm Hom},\qquad
 \partial_{\bar i}\partial_i\Xi
 =|\nabla'_i A|_{\rm Hom}^2+
   \langle\nabla''_{\bar i}\nabla'_i A,A\rangle_{\rm Hom}.
\]
With the curvature convention
$\mathrm{Rm}_{i\bar i}=[\nabla'_i,\nabla''_{\bar i}]$ at the
point, we have for the induced connection on the homomorphism bundle
\[
 (\nabla''_{\bar i}\nabla'_i A)e_j
 = A\big(\mathrm{Rm}_\varphi(e_i,\bar e_i)e_j\big)
   -\mathrm{Rm}_g(Ae_i,\overline{Ae_i})Ae_j .
\]
Indeed the connection differentiates the target vector and
subtracts the derivative of the domain argument. We contract against $Ae_j$ and sum over $i,j$ to obtain
\begin{align*}
 \Delta_\varphi\Xi&=|\nabla'A|_{\rm Hom}^2+\operatorname{tr}(A^*A(\Ric_\varphi)^\#)\\
 &\quad-\sum_{i,j}\mathrm{Rm}_g
                  (Ae_i,\overline{Ae_i},Ae_j,\overline{Ae_j}).
\end{align*}
We write $\lambda_j=|Ae_j|_g^2$. Since
$\langle Ae_i,Ae_j\rangle_g=\lambda_i\delta_{ij}$, the domain
contribution is
\begin{align*}
 \sum_{i,j}\langle A(\mathrm{Rm}_\varphi(e_i,\bar e_i)e_j),Ae_j\rangle_g
 &=\sum_{i,j}\lambda_j(\mathrm{Rm}_\varphi)_{i\bar i j\bar j}\\
 &=\sum_j\lambda_j(\Ric_\varphi)_{j\bar j}
 =\langle\omega_g,\Ric_\varphi\rangle_\varphi .
\end{align*}
Here we used the K\"ahler curvature symmetries in taking the
Ricci contraction. The absolute value of the target term is
bounded by $C\sum_{i,j}\lambda_i\lambda_j=C\Xi^2$ because the
background curvature is bounded. By omitting the nonnegative derivative term, we obtain the first inequality in \eqref{gt-bochner}.

For the second inequality we retain that term. By Cauchy--Schwarz,
\[
 |\partial\Xi|_\varphi^2
 =\sum_i|\langle\nabla'_i A,A\rangle_{\rm Hom}|^2
 \le\Xi\sum_i|\nabla'_i A|_{\rm Hom}^2
 =\Xi|\nabla'A|_{\rm Hom}^2 .
\]
Hence, by the chain rule for $\log\Xi$,
\begin{align*}
 \Delta_\varphi\log\Xi
 &=\frac{\Delta_\varphi\Xi}{\Xi}-\frac{|\partial\Xi|_\varphi^2}{\Xi^2}\\
 &\ge\frac{\Xi|\nabla'A|_{\rm Hom}^2-|\partial\Xi|_\varphi^2}{\Xi^2}
      -\frac{|\omega_g|_\varphi}{\Xi}|\Ric_\varphi|_\varphi-C\Xi
\\
 &\ge-|\Ric_\varphi|_\varphi-C\Xi ,
\end{align*}
where the last line uses $|\omega_g|_\varphi\le\Xi$ from
\eqref{slice-trace}.
\end{proof}

We next transfer the logarithmic moment bound for the scalar
curvature to the trace and the squared gradient of the logarithmic
volume density. We estimate these quantities together, using a
common weight to absorb the terms that arise when we differentiate
the weight.

\begin{auxlemma}\label{gt-elliptic}
Under \eqref{static} we have
\begin{equation}\label{gt-elliptic-est}
 \frac1V\int_M(\Xi+|\nabla F|_\varphi^2)^2
    \log^{12}(e+\Xi+|\nabla F|_\varphi^2)\,\omega_\varphi^2
 \le C(M,\omega_g,p_0,C_0).
\end{equation}
\end{auxlemma}
\begin{proof}
We normalize $\sup_M\varphi=0$ and use Proposition~\ref{gt-density}
to bound $\|F\|_\infty$. Our first goal is a weighted integral
estimate in which the constants do not depend on the shift in the
logarithmic weight. We will choose this shift only after combining
the estimates.

By \eqref{slice-identities} and Lemma~\ref{chernlu},
\begin{align*}
 \Delta_\varphi(\log\Xi-K\varphi)
 &\ge-|\Ric_\varphi|_\varphi-C\Xi-K(2-\Xi)\\
 &=(K-C)\Xi-|\Ric_\varphi|_\varphi-2K .
\end{align*}
We take $K=C+1$ and put $W=e^{-K\varphi}\Xi$. Since
$1\le e^{-K\varphi}\le e^{KC_0}$, we have
\begin{equation}\label{shifted-trace}
 \Xi\le W\le e^{KC_0}\Xi,\qquad
 \Delta_\varphi\log W\ge\Xi-|\Ric_\varphi|_\varphi-2K .
\end{equation}

\paragraph{Step 1.}
For $N\ge12$ we use the logarithmic weight
\[
 P=1+W+|\nabla F|_\varphi^2,\qquad w=(N+\log P)^{12},\qquad
 \mathcal J(B)=\frac1V\int_M wB\,\omega_\varphi^2 .
\]
We shall estimate the sum
\[
 \mathcal A=\mathcal J\big(|\Ric_\varphi|_\varphi^2+\Xi^2+
  W|\nabla\log W|_\varphi^2+|\nabla^2F|_\varphi^2+|\nabla F|_\varphi^4\big)
\]
in terms of $\mathcal J(1+R^2)$ with constants independent of $N$.
We defer the estimate of $\mathcal J(1+R^2)$ to Step~4. For the derivatives of the weight and its argument we have
\[
 \nabla\log w=\frac{12}{N+\log P}\frac{\nabla P}{P},\qquad
 \nabla P=W\nabla\log W+2\nabla^2F(\nabla F,\cdot)^\sharp .
\]
Since $\sqrt W+|\nabla F|_\varphi\le\sqrt{2P}$ and
$\max(\sqrt W,|\nabla F|_\varphi)\le\sqrt P$,
\begin{align*}
 (\sqrt W+|\nabla F|_\varphi)|\nabla\log w|_\varphi
 &\le\frac{12\sqrt2}{N\sqrt P}
   \big(W|\nabla\log W|_\varphi+2|\nabla F|_\varphi\,|\nabla^2F|_\varphi\big)\\
 &\le\frac C N\big(\sqrt W|\nabla\log W|_\varphi+|\nabla^2F|_\varphi\big).
\end{align*}
Since $W+|\nabla F|_\varphi^2\le(\sqrt W+|\nabla F|_\varphi)^2$,
we may square the last estimate to obtain
\begin{align*}
 &(W+|\nabla F|_\varphi^2)|\nabla\log w|_\varphi^2\\
 &\qquad\le\frac{C}{N^2}
  \big(W|\nabla\log W|_\varphi^2+|\nabla^2F|_\varphi^2\big).
\end{align*}
For any real function $B$, we have by Cauchy--Schwarz with respect to $w\omega_\varphi^2/V$
\begin{align*}
 &\mathcal J\big(|\nabla F|_\varphi\,|\nabla\log w|_\varphi\,|B|\big)\\
 &\qquad\le\mathcal J\big(|\nabla F|_\varphi^2
                  |\nabla\log w|_\varphi^2\big)^{1/2}\mathcal J(B^2)^{1/2}.
\end{align*}
We will use these estimates in the following form, with constants
independent of $N$.
\begin{equation}\label{weight-error}
 \begin{aligned}
 \mathcal J\big((W+|\nabla F|_\varphi^2)|\nabla\log w|_\varphi^2\big)
       &\le\frac{C}{N^2}\mathcal A,\\
 \mathcal J\big(|\nabla F|_\varphi\,|\nabla\log w|_\varphi\,|B|\big)
       &\le\frac C N\mathcal A
          \quad\text{if }\mathcal J(B^2)\le C\mathcal A .
 \end{aligned}
\end{equation}

\paragraph{Step 2.}
In complex dimension two we have by \eqref{wedge-trace}
\[
 |\Ric_\varphi|_\varphi^2\omega_\varphi^2=R^2\omega_\varphi^2-2\Ric_\varphi\wedge\Ric_\varphi.
\]
The difference of the two Ricci forms is $-\sqrt{-1}\partial\bar\partial F$, so
\begin{align*}
 \Ric_\varphi\wedge\Ric_\varphi
 &=\Ric_g\wedge\Ric_g\\
 &\quad-\sqrt{-1}\partial\bar\partial F\wedge\big(\Ric_\varphi+\Ric_g\big).
\end{align*}
We multiply the first identity by $w/V$ and substitute the second to obtain
\begin{align*}
 \mathcal J(|\Ric_\varphi|_\varphi^2)
 &=\mathcal J(R^2)-\frac2V\int_M w\,\Ric_g\wedge\Ric_g\\
 &\quad+\frac2V\int_M w\sqrt{-1}\partial\bar\partial F
                        \wedge(\Ric_\varphi+\Ric_g).
\end{align*}
The background form $\Ric_g\wedge\Ric_g$ has bounded density
relative to $\omega_g^2$. By Proposition~\ref{gt-density},
$\omega_g^2=e^{-F}\omega_\varphi^2\le C\omega_\varphi^2$, so
\[
 \frac2V\left|\int_M w\,\Ric_g\wedge\Ric_g\right|
 \le\frac C V\int_M w\,\omega_\varphi^2=C\mathcal J(1).
\]
Both Ricci forms are closed, so by \eqref{closed-parts},
\begin{align*}
 &\int_M w\,\sqrt{-1}\partial\bar\partial F\wedge\big(\Ric_\varphi+\Ric_g\big)\\
 &\qquad=-\int_M \sqrt{-1}\partial w\wedge\bar\partial F\wedge
                                            \big(\Ric_\varphi+\Ric_g\big).
\end{align*}
In particular, by \eqref{wedge-gradient}, $\partial w=w\partial\log w$ and $|\Ric_g|_\varphi\le C\Xi$, we have
\begin{align*}
 &\frac2V\left|\int_M \sqrt{-1}\partial w\wedge\bar\partial F\wedge
                                     \big(\Ric_\varphi+\Ric_g\big)\right|\\
 &\qquad\le\mathcal J\big(|\partial\log w|_\varphi\,|\partial F|_\varphi
                                      |\Ric_\varphi+\Ric_g|_\varphi\big)\\
 &\qquad\le C\mathcal J\big(|\nabla F|_\varphi\,|\nabla\log w|_\varphi
                                            (|\Ric_\varphi|_\varphi+\Xi)\big).
\end{align*}
Since $\mathcal J((|\Ric_\varphi|_\varphi+\Xi)^2)\le2\mathcal A$,
it follows from \eqref{weight-error} that
\[
 \mathcal J(|\Ric_\varphi|_\varphi^2)
 \le C\mathcal J(1+R^2)+\frac C N\mathcal A .
\]
We now test \eqref{shifted-trace} against $wW$ and use $\partial W=W\partial\log W$.
Indeed, after integration by parts,
\[
 \mathcal J(W\Delta_\varphi\log W)
 =-\mathcal J(W|\partial\log W|_\varphi^2)
  -\mathcal J\big(W\operatorname{Re}
       \langle\partial\log w,\partial\log W\rangle_\varphi\big).
\]
With the lower bound for $\Delta_\varphi\log W$, we can rearrange the inequality as follows.
\[
 \mathcal J(W\Xi+W|\partial\log W|_\varphi^2)
 \le\mathcal J\big(W(|\Ric_\varphi|_\varphi+2K)+
                       W|\partial\log w|_\varphi|\partial\log W|_\varphi\big).
\]
For the two terms on the right we use
\begin{align*}
 W(|\Ric_\varphi|_\varphi+2K)&\le\tfrac12 W\Xi+
                      \tfrac{W}{2\Xi}(|\Ric_\varphi|_\varphi+2K)^2,\\
 W|\partial\log w|_\varphi|\partial\log W|_\varphi
 &\le\tfrac12 W|\partial\log W|_\varphi^2+\tfrac12 W|\partial\log w|_\varphi^2 .
\end{align*}
After moving the two half terms to the left and multiplying
by two, we obtain
\begin{align*}
 &\mathcal J(W\Xi+W|\partial\log W|_\varphi^2)\\
 &\qquad\le\mathcal J\left(\frac W\Xi(|\Ric_\varphi|_\varphi+2K)^2\right)
       +\mathcal J(W|\partial\log w|_\varphi^2).
\end{align*}
The first term is at most
$e^{KC_0}\mathcal J(2|\Ric_\varphi|_\varphi^2+8K^2)$.
The second equals $\tfrac12\mathcal J(W|\nabla\log w|_\varphi^2)$
and is bounded by $C\mathcal A/N^2$ by \eqref{weight-error}.
Since $W\Xi\ge\Xi^2$ and
$|\nabla\log W|_\varphi^2=2|\partial\log W|_\varphi^2$, we obtain
\[
 \mathcal J(\Xi^2+W|\nabla\log W|_\varphi^2)
 \le C\mathcal J(1+|\Ric_\varphi|_\varphi^2)+\frac C{N^2}\mathcal A .
\]
Combining this with the estimate for $\Ric_\varphi$ and using $N^{-2}\le N^{-1}$, we arrive at
\begin{equation}\label{weighted-pair}
 \mathcal J\big(|\Ric_\varphi|_\varphi^2+\Xi^2+W|\nabla\log W|_\varphi^2\big)
          \le C\mathcal J(1+R^2)+\frac C N\mathcal A .
\end{equation}

\paragraph{Step 3.}
By the product rule,
\begin{align*}
 &\operatorname{div}_\varphi(w|\nabla F|_\varphi^2\nabla F)\\
 &\quad=w|\nabla F|_\varphi^2\Delta^{\mathrm R}_\varphi F
       +2w\nabla^2F(\nabla F,\nabla F)
       +w|\nabla F|_\varphi^2\langle\nabla\log w,\nabla F\rangle_\varphi .
\end{align*}
We multiply by $-F$ and integrate by parts on the closed manifold to obtain
\begin{align*}
 \mathcal J(|\nabla F|_\varphi^4)
 &=-\mathcal J\big(F|\nabla F|_\varphi^2\Delta^{\mathrm R}_\varphi F\big)
    -2\mathcal J\big(F\nabla^2F(\nabla F,\nabla F)\big)\\
 &\quad-\mathcal J\big(F|\nabla F|_\varphi^2
                 \langle\nabla\log w,\nabla F\rangle_\varphi\big).
\end{align*}
Here $\nabla|\nabla F|_\varphi^2=2\nabla^2F(\nabla F,\cdot)^\sharp$
also at the zeros of $\nabla F$. Since
$|\Delta^{\mathrm R}_\varphi F|\le2|\nabla^2F|_\varphi$ in real dimension four
and $F$ is bounded, the first two terms cost at most
$C\mathcal J(|\nabla F|_\varphi^2|\nabla^2F|_\varphi)$. For the last term,
\begin{align*}
 \mathcal J(|\nabla F|_\varphi^3|\nabla\log w|_\varphi)
 &\le\mathcal J(|\nabla F|_\varphi^4)^{1/2}
        \mathcal J(|\nabla F|_\varphi^2|\nabla\log w|_\varphi^2)^{1/2}
 \le\frac C N\mathcal A .
\end{align*}
We use $C|\nabla F|_\varphi^2|\nabla^2F|_\varphi \le|\nabla F|_\varphi^4/2+C^2|\nabla^2F|_\varphi^2/2$ and absorb the fourth power term. Thus
\[
 \mathcal J(|\nabla F|_\varphi^4)
 \le C_1\mathcal J(|\nabla^2F|_\varphi^2)+\frac{C_1}N\mathcal A .
\]

To estimate the Hessian, we use the real Bochner formula
\[
 \tfrac12\Delta^{\mathrm R}_\varphi|\nabla F|_\varphi^2
  =|\nabla^2F|_\varphi^2+\langle\nabla F,\nabla\Delta^{\mathrm R}_\varphi F\rangle_\varphi
               +\Ric^{\mathrm R}_\varphi(\nabla F,\nabla F).
\]
Here the real Riemannian volume form differs from
$\omega_\varphi^2$ by a constant factor, so the real divergence
theorem applies with the same normalization. Using
$\operatorname{div}_\varphi(w\nabla F)
=w\Delta^{\mathrm R}_\varphi F+
 w\langle\nabla\log w,\nabla F\rangle_\varphi$, we obtain
\begin{align*}
 \tfrac12\mathcal J(\Delta^{\mathrm R}_\varphi|\nabla F|_\varphi^2)
  &=-\tfrac12\mathcal J(\langle\nabla\log w,\nabla|\nabla F|_\varphi^2\rangle_\varphi),\\
 \mathcal J(\langle\nabla F,\nabla\Delta^{\mathrm R}_\varphi F\rangle_\varphi)
  &=-\frac1V\int_M(\Delta^{\mathrm R}_\varphi F)
           \operatorname{div}_\varphi(w\nabla F)\,\omega_\varphi^2\\
  &=-\mathcal J((\Delta^{\mathrm R}_\varphi F)^2)
    -\mathcal J\big((\Delta^{\mathrm R}_\varphi F)\langle\nabla\log w,\nabla F\rangle_\varphi\big).
\end{align*}
The Bochner identity now takes the form
\begin{align*}
 \mathcal J(|\nabla^2F|_\varphi^2)
 &=\mathcal J\big((\Delta^{\mathrm R}_\varphi F)^2-\Ric^{\mathrm R}_\varphi(\nabla F,\nabla F)\big)\\
 &\quad+\mathcal J\big(\langle\nabla\log w,\,
             (\Delta^{\mathrm R}_\varphi F)\nabla F-\tfrac12\nabla|\nabla F|_\varphi^2\rangle_\varphi\big).
\end{align*}
For the last term we use the trace inequality and the product rule to obtain
\begin{align*}
 \left|(\Delta^{\mathrm R}_\varphi F)\nabla F
            -\tfrac12\nabla|\nabla F|_\varphi^2\right|_\varphi
 &\le (|\Delta^{\mathrm R}_\varphi F|+|\nabla^2F|_\varphi)
          |\nabla F|_\varphi\\
 &\le 3|\nabla^2F|_\varphi|\nabla F|_\varphi .
\end{align*}
We may take $B=|\nabla^2F|_\varphi$ in \eqref{weight-error}
since $\mathcal J(B^2)\le\mathcal A$. Thus this error
is bounded in absolute value by $C\mathcal A/N$.
For the first term we use \eqref{slice-identities},
\eqref{slice-trace}, $\Delta^{\mathrm R}_\varphi=2\Delta_\varphi$
and $|\Ric^{\mathrm R}_\varphi|_\varphi=\sqrt2|\Ric_\varphi|_\varphi$
to obtain
\begin{align*}
 (\Delta^{\mathrm R}_\varphi F)^2
 &=4\big(\tr_\varphi\Ric_g-R\big)^2\\
 &\le8\big((\tr_\varphi\Ric_g)^2+R^2\big)\le C(\Xi^2+R^2),\\
 |\Ric^{\mathrm R}_\varphi(\nabla F,\nabla F)|
 &\le\sqrt2|\Ric_\varphi|_\varphi|\nabla F|_\varphi^2
 \le(2\eta)^{-1}|\Ric_\varphi|_\varphi^2+\eta|\nabla F|_\varphi^4 .
\end{align*}
By \eqref{weighted-pair}, for every $\eta>0$ we get
\[
 \mathcal J(|\nabla^2F|_\varphi^2)
 \le C_\eta\big(\mathcal J(1+R^2)+\mathcal A/N\big)
                           +\eta\mathcal J(|\nabla F|_\varphi^4).
\]
Using the preceding fourth power estimate, we obtain
\[
 (1-\eta C_1)\mathcal J(|\nabla^2F|_\varphi^2)
 \le C_\eta\mathcal J(1+R^2)+(C_\eta+\eta C_1)\mathcal A/N .
\]
Enlarge $C_1$ to be at least one and take $\eta=1/(2C_1)$.
This choice is independent of $N$. We divide by $1-\eta C_1=1/2$ and substitute back into the fourth power estimate to obtain
\begin{align*}
 \mathcal J(|\nabla^2F|_\varphi^2)
 &\le 2C_\eta\mathcal J(1+R^2)+(2C_\eta+1)\mathcal A/N,\\
 \mathcal J(|\nabla F|_\varphi^4)
 &\le 2C_1C_\eta\mathcal J(1+R^2)+2C_1(C_\eta+1)\mathcal A/N .
\end{align*}
These are precisely the two terms of $\mathcal A$ not included
in \eqref{weighted-pair}. Adding the three bounds, we obtain
\[
 \mathcal A\le C_2\big(\mathcal J(1+R^2)+\mathcal A/N\big)
\]
with $C_2$ independent of $N$.

\paragraph{Step 4.}
For each fixed smooth metric and finite $N$, all the integrals in
$\mathcal A$ are finite since $M$ is compact and $P\ge1$, $W>0$.
Thus we can absorb the error before taking any supremum over
metrics. We now fix $N\ge\max(12,2C_2)$. Since
$(1-C_2/N)\mathcal A\le C_2\mathcal J(1+R^2)$, we have
$\mathcal A\le2C_2\mathcal J(1+R^2)$. It remains to control the
weight in this last integral, which itself depends on the unknown
trace and gradient.

On $\{P\le(e+|R|)^2\}$ we have
\[
 N+\log P\le N+2\log(e+|R|)\le(N+2)\log(e+|R|).
\]
For $|R|\le1$ we bound the integrand by
$2(N+2)^{12}\log^{12}(e+1)$. For $|R|>1$ we use $1+R^2\le2R^2$.
Since $\nu_\varphi(M)=1$, we have by \eqref{static}
\begin{align*}
 &\frac1V\int_{\{P\le(e+|R|)^2\}}w(1+R^2)\,\omega_\varphi^2\\
 &\qquad\le2(N+2)^{12}\left(\log^{12}(e+1)
   +\frac1V\int_M R^2\log^{12}(e+|R|)\,\omega_\varphi^2\right)\\
 &\qquad\le 2(N+2)^{12}\big(\log^{12}(e+1)+C_0\big).
\end{align*}
On $\{P>(e+|R|)^2\}$ we have $1+R^2\le P$ and $P>2$. Hence
\[
 P^2\le4(W+|\nabla F|_\varphi^2)^2\le8(e^{2KC_0}\Xi^2+|\nabla F|_\varphi^4)\le C_3(\Xi^2+|\nabla F|_\varphi^4).
\]
We split this second region at $P=1/\delta$, with $0<\delta<1$.
On $P\ge1/\delta$ we have $wP\le\delta wP^2$. Where $P<1/\delta$
we have $wP\le\delta^{-1}(N+\log(1/\delta))^{12}$. Consequently
\begin{align*}
 &\frac1V\int_{\{P>(e+|R|)^2\}}w(1+R^2)\,\omega_\varphi^2\\
 &\qquad\le\delta^{-1}(N+\log(1/\delta))^{12}
            +C_3\delta\,\mathcal J(\Xi^2+|\nabla F|_\varphi^4)\\
 &\qquad\le\delta^{-1}(N+\log(1/\delta))^{12}
            +C_3\delta\,\mathcal A .
\end{align*}
Combining the estimates on the two regions, we obtain
\[
 \mathcal J(1+R^2)\le C_{\delta,N}+C_3\delta\mathcal A,
 \qquad
 (1-2C_2C_3\delta)\mathcal A\le2C_2 C_{\delta,N}.
\]
We choose $\delta>0$ small enough that $2C_2C_3\delta\le1/2$.
Then $\mathcal A\le4C_2 C_{\delta,N}$, where all parameters
have been chosen in terms of the data in \eqref{static} and
the background metric. Finally, since $W\ge\Xi$, we have
$e+\Xi+|\nabla F|_\varphi^2\le eP$. Hence
\begin{align*}
 &\frac1V\int_M(\Xi+|\nabla F|_\varphi^2)^2
           \log^{12}(e+\Xi+|\nabla F|_\varphi^2)\,\omega_\varphi^2\\
 &\qquad\le 2\mathcal J(\Xi^2+|\nabla F|_\varphi^4)\le2\mathcal A,
\end{align*}
where we used $1+\log P\le N+\log P$. This proves
\eqref{gt-elliptic-est}.
\end{proof}

We next show by level iteration that the normalized trace exceeds one half on a set of uniformly positive volume. Since the integral of the original trace depends only on the K\"ahler class, its maximum must be uniformly bounded.

\begin{proposition}\label{gt-metric}
Let $(M,\omega_g)$ be a compact K\"ahler surface and let
$\omega_\varphi=\omega_g+\sqrt{-1}\partial\bar \partial\varphi$ be a smooth
K\"ahler metric on $M$.
Suppose \eqref{static} holds with $p_0>1$ and constant $C_0$.
Then for $C=C(M,\omega_g,p_0,C_0)$,
\begin{equation}\label{static-equivalence}
 \sup_M\operatorname{tr}_\varphi\omega_g\le C,\qquad
 C^{-1}\omega_g\le\omega_\varphi\le C\omega_g .
\end{equation}
\end{proposition}
\begin{proof}
We first verify the truncation inequality for the normalized trace.
We then use the level iteration to bound its maximum before
normalization and recover the two metric bounds.

\paragraph{Step 1.}
We set $u=\Xi/(\max_M\Xi)$. Since $\Xi>0$, we have $0<u\le1$
and $\sup_M u=1$. From \eqref{wedge-trace},
\[
 2\omega_g\wedge\Ric_\varphi
 =\big(\Xi R-\langle\omega_g,\Ric_\varphi\rangle_\varphi\big)
        \omega_\varphi^2 .
\]
By the first equation of \eqref{slice-identities}, we can rewrite this as
\[
 \langle\omega_g,\Ric_\varphi\rangle_\varphi\,\omega_\varphi^2
 =\Xi R\,\omega_\varphi^2-2\omega_g\wedge \Ric_g+
                         2\omega_g\wedge \sqrt{-1}\partial\bar\partial F.
\]
By \eqref{wedge-trace} and \eqref{slice-trace},
\begin{align*}
 2|\omega_g\wedge\Ric_g|
 &\le\big(\Xi|\operatorname{tr}_\varphi\Ric_g|
               +|\omega_g|_\varphi|\Ric_g|_\varphi\big)\omega_\varphi^2\\
 &\le C\Xi^2\omega_\varphi^2 .
\end{align*}
In the first inequality of \eqref{gt-bochner} we divide by
$\max_M\Xi$. This factor is constant in space, so no derivative terms arise.
Using $\Xi R/(\max_M\Xi)=uR\ge-|R|$ and
$\Xi^2/(\max_M\Xi)=u\Xi\le\Xi$, we obtain
\[
 (\Delta_\varphi u)\omega_\varphi^2\ge -C(\Xi+|R|)\omega_\varphi^2+
                   \frac{2}{\max_M\Xi}\omega_g\wedge \sqrt{-1}\partial\bar\partial F .
\]
For $k\ge0$ we take $\Omega=\{u>k\}$ and $v=\min(h,(u-k)_+)$
with $0<h\le1$. Then $\partial v=\mathbf1_{\{k<u<k+h\}}\partial u$
almost everywhere. Integrating by parts, we find
\[
 \int_M|\partial v|_\varphi^2\,\omega_\varphi^2
 =-\int_M v\Delta_\varphi u\,\omega_\varphi^2 .
\]
For the last term of the lower bound we use
\[
 -\int_M v\,\omega_g\wedge\sqrt{-1}\partial\bar\partial F
 =\int_M\sqrt{-1}\partial v\wedge\bar\partial F\wedge\omega_g .
\]
Both identities follow first for smooth tests and then by
$W^{1,2}$ approximation. Since $v$ vanishes off $\Omega$
and $0\le v\le1$, we obtain
\begin{align*}
 \frac{1}{V}\int_M |\partial v|_\varphi^2\,\omega_\varphi^2
 &\le \frac{C}{V}\int_\Omega(\Xi+|R|)\,\omega_\varphi^2+
       \frac{2}{V\max_M\Xi}\left|\int_M \sqrt{-1}\partial v\wedge\bar\partial F
                                                  \wedge\omega_g\right|\\
 &\le \frac{C}{V}\int_\Omega(\Xi+|R|)\,\omega_\varphi^2+
       \frac{C}{V}\int_\Omega|\partial v|_\varphi |\nabla F|_\varphi\,\omega_\varphi^2 .
\end{align*}
For the last inequality we used \eqref{wedge-gradient} and
$|\omega_g|_\varphi/(\max_M\Xi)\le u\le1$. In particular the
coefficient does not depend on $\max_M\Xi$. By Young's inequality,
\[
 C|\partial v|_\varphi|\nabla F|_\varphi
 \le \tfrac12|\partial v|_\varphi^2+\tfrac{C^2}{2}|\nabla F|_\varphi^2 .
\]
We move the first term to the left and use
$|\nabla v|_\varphi^2=2|\partial v|_\varphi^2$ to get
\[
 \frac1V\int_M|\nabla v|_\varphi^2\,\omega_\varphi^2
 \le\frac C V\int_{\{u>k\}}
       \big(\Xi+|R|+|\nabla F|_\varphi^2\big)\,\omega_\varphi^2 .
\]
This is \eqref{level-test} for $U=u$, $k_*=0$ and
$G=\Xi+|R|+|\nabla F|_\varphi^2$.

\paragraph{Step 2.}
Where $\Xi+|\nabla F|_\varphi^2\ge|R|$, we have
$G\le2(\Xi+|\nabla F|_\varphi^2)$. On the rest of $M$ we have $G\le2|R|$.
Since $\log(e+2x)\le(1+\log2)\log(e+x)$ for $x\ge0$, it follows that
\begin{align*}
 G^2\log^{12}(e+G)
 &\le C(\Xi+|\nabla F|_\varphi^2)^2\log^{12}(e+\Xi+|\nabla F|_\varphi^2)\\
 &\quad+CR^2\log^{12}(e+|R|).
\end{align*}
After integration, we conclude from Lemma~\ref{gt-elliptic} and \eqref{static} that
\[
 \frac1V\int_M G^2\log^{12}(e+G)\,\omega_\varphi^2\le C .
\]
We take $A$ in Lemma~\ref{level-iteration} to dominate this
constant and the one in Step~1. The resulting $B$ and $j_*$
are independent of $\max_M\Xi$.

We can therefore choose $j_0\ge\max\{2,j_*\}$ large enough that
$2B/(3(j_0-1)^{3/2})<1/2$. If
$\nu_\varphi\{u>1/2\}\le e^{-j_0}$, we can start the iteration
at $k_{j_0}=1/2$. By \eqref{level-bound} and \eqref{level-tail-sum},
\[
 1=\sup_M u\le\tfrac12+B\sum_{j=j_0}^\infty j^{-5/2}
 \le\tfrac12+\frac{2B}{3(j_0-1)^{3/2}}<1,
\]
a contradiction. Hence $\nu_\varphi\{u>1/2\}>e^{-j_0}$.
Using the integral identity in Lemma~\ref{slice-data} we obtain
\[
 2=\frac1V\int_M\Xi\,\omega_\varphi^2
 \ge\frac1V\int_{\{u>1/2\}}\Xi\,\omega_\varphi^2
 \ge\frac{\max_M\Xi}{2}\nu_\varphi\{u>1/2\}
 >\frac{\max_M\Xi}{2}e^{-j_0}.
\]
Hence $\max_M\Xi<4e^{j_0}$.

\paragraph{Step 3.}
At any point we may choose a $g$-unitary frame in which $g_\varphi$
has eigenvalues $\lambda_1,\lambda_2>0$. Then
\[
 \rho=\lambda_1\lambda_2,\qquad
 \Xi=\lambda_1^{-1}+\lambda_2^{-1}.
\]
For each $i=1,2$ we have $\lambda_i^{-1}\le\Xi$, so
$\lambda_i\ge(4e^{j_0})^{-1}$. On the other hand, by
Proposition~\ref{gt-density},
\[
 \lambda_i=\rho\,\lambda_{3-i}^{-1}
 \le \rho\,\Xi\le4e^{j_0}\sup_M\rho\le C .
\]
These inequalities in the diagonal frame are precisely the
two bounds for the metric in \eqref{static-equivalence}.
\end{proof}

\section{Exclusion of finite-time singularities}\label{finiteproof}

In this section we complete the proof of Theorem~\ref{main}.
By the estimates in Sections~\ref{sec:potential}--\ref{sec:metric},
the evolving metrics remain uniformly equivalent to the initial
metric on every finite interval of existence. We can therefore
apply the extension theorem of He~\cite[Theorem~3.1]{He2013}.
We also give a direct argument on a K\"ahler surface. If a singularity
formed, we would obtain a nonflat scalar-flat limit by rescaling.
We use the volume density bounds to prove that this limit is
Ricci-flat and the metric comparison to determine its geometry
at infinity.

\begin{proof}[Proof of Theorem~\ref{main}]
By Chen--He~\cite[Theorems~3.2 and~3.3]{CH}, there is a unique
maximal smooth solution on $[0,T)$. Suppose that $T<\infty$.
We take $\omega_g=\omega_0$ and write $g(t)=g_{\varphi(t)}$.

\paragraph{Step 1.}
By Lemma~\ref{slice-data} with $p_0=5/4$, we have
\[
 \sup_{0\le t<T}\left(\|\rho\|_{5/4,\nu_g}
 +\operatorname{osc}_M\varphi
 +\int_M R^2\log^{12}(e+|R|)\,d\nu_t\right)<\infty .
\]
We may thus apply Proposition~\ref{gt-metric} on every time slice
with the same constant to obtain
\[
 C^{-1}g\le g(t)\le Cg,\qquad 0\le t<T .
\]
In particular, by comparing the volume forms and Dirichlet
integrals with those of $g$, we obtain a uniform Sobolev inequality.

If the curvature were bounded, we could extend the flow past $T$
by Chen--He~\cite[Theorem~1.5]{CH}. We can therefore choose
$x_i\in M$ and $t_i\uparrow T$ such that
\[
 Q_i=|\Rm(g(t_i))|_{g(t_i)}(x_i)
 =\max_{0\le t\le t_i}\max_M|\Rm(g(t))|_{g(t)}
 \longrightarrow\infty .
\]
By the maximal bubble theorem of Chen--He~\cite[Section~4, proof of Theorem~1.1]{CHsurf},
after passing to a subsequence we have smooth pointed convergence
\[
 (M,Q_i g(t_i),J,x_i)\longrightarrow (X,h,J_X,x),
\]
where $(X,h,J_X)$ is a complete scalar-flat asymptotically locally
Euclidean (ALE) K\"ahler surface of finite curvature energy.
By our choice of scale, $|\Rm(h)|_h(x)=1$.

\paragraph{Step 2.}
We show that the Ricci form of the limit vanishes. For this
purpose we use the logarithm of the volume density at time $t_i$,
\[
 F_i=\log\frac{\omega(t_i)^2}{\omega_g^2},\qquad
 \sqrt{-1}\partial\bar\partial F_i=\Ric_g-\Ric_{\varphi(t_i)} .
\]
By Step~1 the functions $F_i$ are uniformly bounded. After pulling
them back by the convergence maps and passing to a diagonal
subsequence, we obtain a bounded function $F$ on $X$ as a weak-star
limit in $L^\infty$ on compact sets. The Ricci form is unchanged
by constant rescaling, whereas
$|\Ric_g|_{Q_i g(t_i)}\le C Q_i^{-1}$.
Since the pulled-back complex structures converge smoothly, we can
transfer the derivatives to compactly supported test forms and pass
to the limit to obtain
\[
 \sqrt{-1}\partial\bar\partial F=-\Ric(h)
\]
in the sense of distributions. Taking the trace with respect to
$h$, we find that $\Delta_h F=0$. In particular, $F$ is smooth.

Set $\alpha=\Ric(h)$. Since $h$ is scalar-flat, $\alpha$ is a
primitive real $(1,1)$-form. In complex dimension two we thus have
$*_h\alpha=-\alpha$. Let $r$ denote the radius on the ALE end.
For $L$ sufficiently large we choose a cutoff $0\le\chi_L\le1$
equal to one on the compact core and for $r\le L$, and zero for
$r\ge2L$, with $|\partial\bar\partial\chi_L|_h\le CL^{-2}$.
Using $d\alpha=0$ and integrating by parts, we obtain
\begin{align*}
 \int_X\chi_L|\alpha|_h^2\,dV_h
 &=-\int_X\chi_L\alpha\wedge\alpha
 =\int_X F\sqrt{-1}\partial\bar\partial\chi_L\wedge\alpha\\
 &\le C L^{-2}\|F\|_\infty
 \operatorname{Vol}_h(\{L<r<2L\})^{1/2}
 \left(\int_{\{L<r<2L\}}|\alpha|_h^2\,dV_h\right)^{1/2}.
\end{align*}
Here we use the Riemannian norm of two-forms and the Riemannian
volume form $dV_h$. The annulus has volume at most $CL^4$.
Since $\alpha$ is square integrable by finite curvature energy,
we conclude on letting $L\to\infty$ that $\alpha=0$.

\paragraph{Step 3.}
We now compare the pointed limits of $Q_i g(t_i)$ and $Q_i g$
at $x_i$. In normal coordinates for the fixed metric $g$, the
second sequence converges to Euclidean $\mathbb R^4$. By Step~1,
the identity maps between the two rescaled spaces are uniformly
bi-Lipschitz. On each bounded ball their images lie in a ball
of uniformly bounded radius, and the same holds for their inverses.
Applying Arzel\`a--Ascoli on an exhaustion and passing to the limit
in both compositions, we obtain a bi-Lipschitz homeomorphism
between $X$ and $\mathbb R^4$.

In particular, $X$ is simply connected at infinity. On the ALE end,
the inclusion of the region $r>2L$ into $r>L$ induces an isomorphism on fundamental groups, since
the end is a product with cross section $S^3/\Gamma$. Hence
$\Gamma$ is trivial and the asymptotic volume ratio is one.
By Step~2 and Bishop--Gromov rigidity, $(X,h)$ is Euclidean.
This contradicts $|\Rm(h)|_h(x)=1$ and proves that $T=\infty$.
\end{proof}

\section{Further discussion}\label{further}

In this section we study the long-time behavior of the Calabi flow
on a compact K\"ahler surface. We first consider a class containing
an extremal metric on the original surface. We then allow the complex
structure to vary and give a criterion for smooth convergence that
depends only on the class. In the polarized case we describe the
smooth limit as the central fiber of a test configuration.

\subsection{Convergence on the original K\"ahler surface}

In this subsection we consider the first two cases in the description
of Donaldson~\cite{DonConj}. To apply the convergence theorem of
Li--Wang--Zheng~\cite{LWZscale}, we need to connect the initial
metric to an extremal metric through initial data for which the
flow exists for all time. By Theorem~\ref{main} we can use the
straight line segment between the two forms.

\begin{corollary}\label{origconv}
Let $(M,J)$ be a compact K\"ahler surface and suppose that the
K\"ahler class $\Omega$ contains an extremal form $\omega_*$.
For every smooth initial form in $\Omega$, the modified Calabi
flow associated with $\omega_*$ converges smoothly to
$\sigma^*\omega_*$ for some $\sigma\in\Aut_0(M,J)$.
If $\omega_*$ is cscK, the ordinary Calabi flow converges to
$\sigma^*\omega_*$ exponentially in each $C^k$ norm.
\end{corollary}

\begin{proof}
We define the modified flow by $\widetilde\omega(t)=(\exp(-tY_*))^*\omega(t)$,
where $\omega(t)$ is the ordinary Calabi flow and
$Y_*=\tfrac12\nabla_{g_*}R(\omega_*)$ is the real part of $X$ in
Li--Wang--Zheng~\cite[(3.1)]{LWZscale}. Differentiating the pullback, we obtain
\[
 \partial_t\widetilde\omega
 =\sqrt{-1}\partial\bar\partial R(\widetilde\omega)
  -\mathcal L_{Y_*}\widetilde\omega .
\]
Thus we read the plus sign before the Lie derivative in
Li--Wang--Zheng~\cite[(3.3)]{LWZscale} as a minus sign, in agreement
with Li--Zheng~\cite[(3.3)]{LiZheng}. Since
$\mathcal L_{Y_*}\omega_*=\sqrt{-1}\partial\bar\partial R(\omega_*)$,
the modified flow fixes $\omega_*$.
For an initial form $\omega_{\rm in}\in\Omega$ we consider
\[
 \omega_s=(1-s)\omega_*+s\omega_{\rm in},\qquad 0\le s\le1 .
\]
Each $\omega_s$ is positive and represents $\Omega$. By
Theorem~\ref{main} the solution starting at $\omega_s$ exists
for all time. Thus $\omega_{\rm in}$ lies in the path component
of $\omega_*$ in the space of global initial data. By
Li--Wang--Zheng~\cite[Theorem~1.2]{LWZscale}, the modified flow
converges smoothly to $\sigma^*\omega_*$ as asserted.

When $\omega_*$ is cscK, the modifying vector field vanishes.
Restarting the flow sufficiently close to its limit, we obtain
exponential convergence of the potentials by
Li--Wang--Zheng~\cite[Theorem~3.7]{LWZscale}. For convergence of
the forms in $C^k$ we use the estimate of order $k+2$ for the
potentials and enlarge the constant on the initial compact interval.
\end{proof}

\subsection{Convergence with varying complex structure}\label{localconv}

In this subsection we keep the symplectic form fixed and allow the
complex structure to vary. We show that it suffices to control the
curvature and diameter of a single flow along a sequence of times
to obtain smooth convergence for every initial metric in the class.

Chen--Sun~\cite[Theorems~5.3 and~1.6]{CS} studied local convergence
near a cscK structure and proved uniqueness of the adjacent cscK
structure for an integral class. For integral classes,
Li--Wang--Zheng~\cite[Theorem~1.3]{LWZscale} proved convergence
for a family of global flows along a deformation with cscK central
fiber and mutually isomorphic noncentral fibers. They also discussed
the corresponding question for minimizing extremal metrics in a
general class in Section~5 of the same paper. Here we work with
real classes and prove both convergence and uniqueness of the
smooth minimizing limit.

Let $\Omega$ be a real K\"ahler class on a connected compact
K\"ahler surface $(M,J)$. As before, we write
\[
 V=\int_M\omega^2,\qquad
 E(\omega)=\frac1V\int_M(R(\omega)-\underline R)^2\,\omega^2,
 \qquad e=\inf_{\omega\in\Omega}E(\omega),
\]
where the infimum is over smooth K\"ahler forms in $\Omega$.
Following Chen--Sun~\cite{CS}, we call a K\"ahler structure
$(\omega_*,J_*)$ \emph{adjacent} to $\Omega$ if
\begin{equation}\label{adj}
 (F_i^*\omega_i,F_i^*J)\longrightarrow(\omega_*,J_*)\quad
 \text{smoothly}
\end{equation}
for some $\omega_i\in\Omega$ and diffeomorphisms $F_i$ onto $M$.
We call it \emph{minimizing} if $E(\omega_*)=e$, where we compute
the energy of the limit with respect to $J_*$.

For the flow starting at $\omega_{\rm in}$, we use the same
pullback as in Proposition~\ref{material}. More precisely, we set
\begin{equation}\label{symp}
 Y_t=\tfrac12\nabla_{g(t)}R(t),\qquad
 \dot\Phi_t=-Y_t\circ\Phi_t,\qquad \Phi_0=\mathrm{id},\qquad
 \widehat J(t)=\Phi_t^*J .
\end{equation}
Since $\mathcal L_{Y_t}\omega(t)=\sqrt{-1}\partial\bar\partial R(t)$,
we have
\[
 \frac{d}{dt}\Phi_t^*\omega(t)
 =\Phi_t^*(\partial_t\omega(t)-\mathcal L_{Y_t}\omega(t))=0 .
\]
Thus $\Phi_t^*\omega(t)=\omega_{\rm in}$. To express the geometric
bounds in the convergence criterion, we write
$B(g)=\|\Rm(g)\|_\infty+\diam(g)$.

We first state the criterion. To pass from a bound along a sequence
to convergence for all initial metrics, we join the initial forms
by a path and compare the corresponding flows at equal times.
Near a minimizing limit we estimate the remaining length of the
flow by the difference of the Calabi energies.

\begin{theorem}\label{thmA}
For a real K\"ahler class $\Omega$ on a connected compact K\"ahler
surface, the following conditions are equivalent.
\begin{itemize}
\item[(i)] There is a smooth minimizing structure adjacent to $\Omega$.
\item[(ii)] For some flow in $\Omega$ and some sequence $t_i\to\infty$,
the quantities $B(g(t_i))$ are uniformly bounded.
\item[(iii)] For every smooth initial form in $\Omega$, the complex
structures $\widehat J(t)$ in \eqref{symp} converge smoothly as
$t\to\infty$.
\end{itemize}
When these conditions hold, the limits are extremal and are
K\"ahler isomorphic to every smooth minimizing adjacent structure.
Convergence is at least polynomial in each $C^k$ norm.
Otherwise $B(g(t))\to\infty$ along every flow in $\Omega$.
\end{theorem}

We cannot omit the minimizing condition. In the example of
Chen--Sun~\cite[Section~9(3)]{CS}, one blows up $\mathbb{CP}^2$
at three points with equal, sufficiently small blow-up sizes.
For three noncollinear points the class contains a cscK metric,
whereas the adjacent extremal metric obtained by specializing
the points to three collinear points has positive Calabi energy.

We first prove the local convergence result needed below.
Near a cscK metric the Calabi energy is automatically bounded
below by its value at the limit. Near a general extremal metric
we impose this lower bound along the flows under consideration.
It allows us to integrate a gradient inequality up to the first
possible exit time from a neighborhood of the limit.

\begin{lemma}\label{trap14}
Let $J_i$ and $J_*$ be complex structures compatible with a fixed
symplectic form $\omega$ on a compact four-manifold. Suppose that
$J_i\to J_*$ smoothly and that $g_*=\omega(\cdot,J_*\cdot)$ is
extremal. Denote by $E_i(t)$ the Calabi energy of the flow starting
at $(\omega,J_i)$. If $E_i(t)\ge E(g_*)$ for every $i$ and all
$t\ge0$, then for all sufficiently large $i$ the flows in
\eqref{symp} converge smoothly to extremal structures, at least
polynomially in each $C^k$ norm. These limits converge smoothly
to $(\omega,J_*)$ as $i\to\infty$.
\end{lemma}

\begin{proof}
We adapt the gradient inequality and length estimate of Chen--Sun~\cite[Theorems~5.6 and~5.3]{CS} to an extremal metric $g_*$.
In \eqref{symp} we suppress hats and write $d\nu=\omega^2/V$.
All $\omega$-compatible complex structures are homotopic, so the
average scalar curvature $\underline R$ is the same at all K\"ahler
points. For a symmetric tensor $u$ we write
$u^-(X,Y)=(u(X,Y)-u(JX,JY))/2$. By Proposition~\ref{material} and its proof,
\[
 \dot g=-(\nabla^2R)^-,\qquad
 h(g):=\sqrt2\|\nabla^{2,0}R\|_{2,\nu}=\|\dot g\|_{2,\nu},
 \qquad -E'=h(g)^2 .
\]

We first choose local coordinates modulo symplectomorphisms and
prove a gradient inequality. We then use the energy lower bound
to estimate the length of the flow in the fixed symplectic
coordinates of \eqref{symp}.

\paragraph{Step 1.}
Our aim is to prove that for every compatible K\"ahler metric $g$ sufficiently
close to $g_*$ in $C^6$,
\[
 h(g)\ge c\,|E(g)-E(g_*)|^\alpha,\qquad 1/2\le\alpha<1 .
\]
To work on an open set of a Banach space, we first allow almost
complex structures. We write $g_A=g_*(\cdot,e^A\cdot)$, $J_A=J_*e^A$, where $A$ is
symmetric and anticommutes with $J_*$. These are coordinates on
metrics compatible with $\omega$. Indeed, for $S=g_*^{-1}g$,
compatibility implies $J_*^{-1}SJ_*=S^{-1}$. Hence $A=\log S$
is symmetric and anticommutes with $J_*$. We set
$Pq=g_*^{-1}\mathcal L_{X_q}g_*$ with $\iota_{X_q}\omega=dq$,
using $g_*$ for adjoints and Sobolev norms. We can impose $P^*A=0$
by a small symplectomorphism. To see this, we write
$\Psi(x)=\exp_x^{g_*}Z(x)$ with $\iota_Z\omega=\beta+dq$,
$\beta$ coexact in $H^5$ and $q\in H^6\cap(\ker P)^\perp$.
The equations
\[
 \Psi^*\omega=\omega,\qquad
 P^*\pi\log(g_*^{-1}\Psi^*g)=0
\]
use the orthogonal projection $\pi$ onto symmetric endomorphisms
anticommuting with $J_*$. At $(0,0,g_*)$ the variation of the first equation is
$d(\beta+dq)=d\beta$. In the second equation the variation in
$q$ is $P^*Pq$, since Hamiltonian vector fields preserve $\omega$.
We thus have a triangular system. By Hodge theory, $d$ maps
coexact $H^5$ one-forms isomorphically onto exact $H^4$ two-forms.
At $v^\flat\ne0$ the symbol of $P$ is a nonzero multiple of the
symmetric product of $v$ and $J_*v$. Hence $P^*P$ is elliptic and
maps $H^6\cap(\ker P)^\perp$ isomorphically onto
$H^2\cap(\ker P)^\perp$.

For $g$ in $H^5$ the pullback map is $C^1$ with values in $H^4$.
The first equation takes values in exact forms after subtraction
of $\omega$, since $\Psi$ is isotopic to the identity. We may
therefore apply the implicit function theorem to obtain a small
$H^4$ representative satisfying $P^*A=0$. In this construction
we use only the kernel of $P$ at $g_*$.

\paragraph{Step 2.}
We extend the energy to the above chart and add two squared norms
to obtain an elliptic linearization. On the K\"ahler metrics in
the chosen gauge we will recover both the energy and its first
variation.

We write $R_A=\operatorname{Scal}(g_A)/2$, so $R_0=R(g_*)=:R_*$.
We define $E(g_A)=\int_M(R_A-\underline R)^2\,d\nu$ with the same
constant $\underline R$ throughout the chart. For
$C_A=\Rm(g_A)-\Rm(g_A)(J_A\cdot,J_A\cdot,\cdot,\cdot)$ we set
\[
 \mathcal F(A)=E(g_A)+\tfrac12\|C_A\|_{2,*}^2+\tfrac12\|P^*A\|_{2,*}^2 ,
\]
where the norms use $g_*$ and $d\nu$. At a K\"ahler point in our
gauge both penalties and their first variations vanish. For any
variation $U$ in the chart, $u=Dg_A[U]$ is $J_A$-anti-invariant.
Thus $\tr_{g_A}u=\langle\Ric^{\mathrm R}(g_A),u\rangle_{g_A}=0$ even when the
variation leaves the integrable locus. Using the scalar curvature variation formula of
Besse~\cite[(1.174e)]{Besse}, we obtain
$2DR_A[U]=\operatorname{div}_{g_A}\operatorname{div}_{g_A}u$.
Integrating twice by parts and using the anti-invariance of $u$,
we find
\[
 D\mathcal F_A[U]=\int_M
 \langle(\nabla^2 R_A)^-,u\rangle_{g_A}\,d\nu .
\]
Consequently the fixed $L^2$ gradient $\mathcal G$ vanishes at zero
by extremality, and $\|\mathcal G(A)\|_{2,*}\le C h(g_A)$ at these
points since $Dg_A$ is pointwise bounded.

For a non-cscK extremal metric the second variation contains an
additional term. In the above coordinates,
\[
 D^2 E_0[U,U]=2\|DR_0[U]\|_{2,\nu}^2
 +2\int_M (R_*-\underline R)D^2R_0[U,U]\,d\nu .
\]
Since scalar curvature is quasilinear of order two, the last term
has at most two derivatives in total on the variations. Hence the
fourth-order symbol of $D\mathcal G_0$ has quadratic form equal to
the sum of the squared symbols of $\sqrt2\,DR_0,DC_0,P^*$. At a unit
covector dual to $v$, the curvature symbol on $(v,X,v,Y)$ for
$X\perp v,J_*v$ and $Y\perp v$ is $\pm u(X,Y)/2$, and vanishes
on $(J_*v,J_*X,v,Y)$. If the $DC_0$ symbol vanishes, then
$u(X,Y)=0$ and $u(X,v)=-u(J_*X,J_*v)=0$ as well. Only a trace-free
block on the plane spanned by $v,J_*v$ remains. The scalar and
gauge symbols detect its diagonal and off-diagonal entries,
respectively. Thus the three symbols have trivial common kernel.
By compactness of the unit cotangent bundle we obtain strong
ellipticity.

In the chart, the coefficients of the gradient depend analytically
on $A$ through the matrix exponential and inversion. To see that
$\mathcal G:H^4\to L^2$ is analytic, we use the algebra property
of $H^4$ and the embeddings $H^4\subset C^1$ and $H^2\subset L^4$
in real dimension four. In particular, we can estimate the products $\nabla_*^3 A\,\nabla_* A$ and $(\nabla_*^2 A)^2$ in $L^2$. Since the linearization is self-adjoint and elliptic, it is
Fredholm of index zero. By Feehan--Maridakis~\cite[Theorem~2]{FM}
with $H^4\subset L^2\subset H^{-4}$, we have
\[
 |\mathcal F(A)-\mathcal F(0)|^\alpha
 \le C\|\mathcal G(A)\|_{2,*}.
\]
On the chosen K\"ahler representatives, $\mathcal F(A)=E(g_A)$
and $\|\mathcal G(A)\|_{2,*}\le C h(g_A)$. This proves the desired
gradient inequality. We impose the gauge separately on each
time slice. Both $E$ and the intrinsic quantity $h$ are invariant
under symplectic pullback, so no time derivative of the gauge enters
the estimate.

\paragraph{Step 3.}
We next estimate the length of the flow while the metric remains
in a fixed neighborhood of $g_*$.
Since $Y_*=\nabla R_*/2$ is real holomorphic, the ordinary flow
from $g_*$ is given by $(\exp tY_*)^*\omega$. The pullback in
\eqref{symp} cancels this motion. Hence on a common short interval
$[0,\tau]$ the pulled-back solutions converge smoothly to the
stationary solution $g_*$. To see continuous dependence for varying
$J_i$, write \eqref{flow-pot} with zero initial potential in a fixed
real atlas. The coefficients depend smoothly on the data. The
linearization at the limiting solution has principal part
$\partial_t+\Delta^2$ and is invertible on parabolic H\"older
spaces with zero initial trace by Schauder theory. The implicit
function theorem, higher order estimates and \eqref{symp} give the
asserted convergence.

Until first exit from a small $C^6(g_*)$ ball write $a=E-E(g_*)\ge0$.
The curvature is uniformly bounded there. For $t\ge\tau$ we apply
Li--Wang--Zheng~\cite[Theorem~2.3]{LWZscale} to the ordinary flow on $[t-\tau,t]$
and pull back at time $t$. This bounds all intrinsic curvature
derivatives, hence all covariant derivatives of $\dot g$.
We fix $\max\{0,2-1/\alpha\}<\beta<1$ and write
$I_j=\|\nabla^j\dot g\|_{2,\nu}$, with covariant derivatives
taken in $g(t)$. Integrating by parts and applying Cauchy--Schwarz,
we have
\[
 I_j^2\le C_j I_{j-1}I_{j+1},\qquad
 I_j\le C_N h^{1-j/N}I_N^{j/N}\quad(0<j<N),
\]
where we obtain the second inequality by interpolation with $I_0=h$.
For a fixed $m$ we take $N$ so large that $1-(m+3)/N>\beta$.
By the uniform bound on $I_N$, the Sobolev embedding of $H^3$
into $C^0$ in real dimension four and the bounded geometry on
these slices, we obtain
\[
 \|\dot g\|_{C^m(g(t))}\le C_m\sum_{j=0}^{m+3}I_j\le C'_m h^\beta .
\]
Putting $\gamma=1-\alpha(2-\beta)>0$, we obtain wherever $a>0$
\[
 -\frac{d}{dt}a^\gamma=\gamma h^2a^{-\alpha(2-\beta)}
 \ge\gamma c^{2-\beta} h^\beta .
\]
If $a$ reaches zero, the assumed lower bound and monotonicity force
$a$ and $h$ to vanish thereafter. Thus
$\int_b^t h^\beta\,dr\le C a(b)^\gamma$ for $\tau\le b\le t$.

\paragraph{Step 4.}
We now rule out a first exit and pass to the limit. For $m=6$,
the fixed and evolving $C^m$ norms are uniformly equivalent inside
the ball. Thus the distance in $C^6(g_*)$ from $g_i(t)$ to $g_*$
is at most
\[
 \|g_i(\tau)-g_*\|_{C^6(g_*)}+C a_i(\tau)^\gamma .
\]
For large $i$ this is less than half the radius, since both terms
tend to zero. The flow therefore remains in the ball for all time.

For $m>6$ we argue by induction. The difference of the two
connections is a contraction of $g^{-1}$ with $\nabla_*g$, where
$\nabla_*$ is the connection of $g_*$. In expressing
$\nabla_*^m\dot g$ in terms of the evolving covariant derivatives,
the highest derivative $\nabla_*^m g$ occurs only linearly,
multiplied by $\dot g$ and bounded coefficients. By Step~3 and the
bounds of lower order we have
\[
 \|\dot g\|_{C^m(g_*)}
 \le C_m h^\beta(1+\|g\|_{C^m(g_*)}).
\]
Since $h^\beta$ is integrable with a uniform bound, we obtain a
uniform $C^m(g_*)$ bound by Gronwall's inequality. Integrating once
more, we find
\[
 \|g_i(t)-g_i(b)\|_{C^m(g_*)}\le C_m a_i(b)^\gamma,
 \qquad t\ge b\ge\tau .
\]
By integrability of $h^\beta$ the metrics converge smoothly.
Taking $b=\tau$ shows that their limits tend smoothly to $g_*$.
Each limit is extremal since $h$ has a limit and $\int_0^\infty h^2\,dt$
is finite.
Finally, integrating $-a'\ge c^2a^{2\alpha}$, we obtain exponential
decay for $\alpha=1/2$ and $a(t)=O(t^{-1/(2\alpha-1)})$ otherwise.
Letting $t\to\infty$ in the preceding length estimate, we obtain
the asserted rate for the metrics and hence for the complex
structures, since $\omega$ is fixed.
\end{proof}

We now prove Theorem~\ref{thmA}. We use the continuity argument
of Chen--Wang~\cite[Theorem~6.4 of the combined preprint]{CWII}
and Li--Wang--Zheng~\cite[Section~3.3, Claim~3.16]{LWZscale}.
The main point is to compare two flows at the same times without
assuming uniform curvature bounds between these times.

\begin{proof}[Proof of Theorem~\ref{thmA}]
We first prove the equivalence of (i) and (ii). We then compare
two flows at equal times to prove (iii) and identify the limit.

\paragraph{Step 1.}
We first show that a smooth minimizing adjacent structure is
extremal and that (i) implies (ii). In \eqref{adj} we may arrange
that $F_i^*\omega_i=\omega_*$ even when $\Omega$ is real. We recall
the argument of Li--Wang--Zheng~\cite[Lemmas~2.12 and~2.13]{LWZcompact}.

For the metrics associated with $\omega_i$, the self-dual harmonic
subspace in cohomology is
\[
 \mathbb R\Omega\oplus(H_J^{2,0}\oplus H_J^{0,2})_{\mathbb R}.
\]
It is independent of $i$. Since the Hodge norm is determined by
this subspace and the intersection form, it is fixed on
$H^2(M,\mathbb R)$. On the limit manifold the Hodge norms for the
pulled-back metrics are uniformly equivalent by smooth convergence.
Each $F_i^*$ is an isometry for the corresponding Hodge norms and
preserves the integral lattice modulo torsion. Its matrix in fixed
integral bases therefore has bounded integer entries. In particular,
$F_i^*\Omega$ takes only finitely many values. Since these classes
converge to $[\omega_*]$, they equal $[\omega_*]$ for large $i$.

For such $i$ we set $\tau_i=F_i^*\omega_i-\omega_*$ and
$\eta_i=d^*G\tau_i$, where $G$ is the Green operator of the limiting
metric. Then $d\eta_i=\tau_i$ and $\eta_i\to0$ smoothly. Along
$\omega_*+s\tau_i$, $0\le s\le1$, we solve
$\iota_{X_{i,s}}(\omega_*+s\tau_i)=-\eta_i$.
By the argument of Moser~\cite{Moser}, the time-one maps tend
smoothly to the identity and pull $F_i^*\omega_i$ back to $\omega_*$.
We compose $F_i$ with these maps and keep the same notation.

For $J_i=F_i^*J$, every fixed potential $\psi$ satisfying
$\omega_*+\sqrt{-1}\partial_{J_*}\bar\partial_{J_*}\psi>0$
satisfies the corresponding inequality for $J_i$ when $i$ is large.
Pushing the resulting forms forward to $M$ and passing to the limit
in their energies, we obtain
\[
 E(\omega_*+\sqrt{-1}\partial_{J_*}\bar\partial_{J_*}\psi)\ge e .
\]
If $E(\omega_*)=e$, the energy along the short-time flow from
$(\omega_*,J_*)$ must therefore be constant. By \eqref{gt-data},
the limiting metric is extremal.

For each $i$ the flow from $(\omega_*,J_i)$ is a pullback of a
flow in $\Omega$, so $E_i(t)\ge e$ for all $t\ge0$. By
Lemma~\ref{trap14}, for all sufficiently large $i$ these flows
converge smoothly in the coordinates of \eqref{symp}, and their
limits approach $(\omega_*,J_*)$ as $i\to\infty$. Taking one such
$i$ gives (ii), since $B$ is invariant under pullback.

\paragraph{Step 2.}
We next prove compactness along a path of initial forms. We join
two forms in $\Omega$ by their straight line segment and denote
the corresponding flows by $g_s(t)$, $0\le s\le1$. By
Theorem~\ref{main} they exist for all time. By
Streets~\cite[Corollary~1.7]{StreetsConsistency}, their energies
satisfy $E_s(t)\downarrow e$ for each $s$. At each integer time the
energy depends continuously on $s$. Applying Dini's theorem at
integer times and using monotonicity between them, we obtain
uniform convergence in $s$.

Suppose $t_i\to\infty$ and $B(g_{s_i}(t_i))$ is bounded.
By the estimate of Cheeger~\cite{Cheeger}, the curvature and
diameter bounds and the fixed Riemannian volume $V/2$ give a
positive lower bound for the injectivity radius at $t_i$.
Moreover,
\[
 0\le E_{s_i}(t_i-1)-E_{s_i}(t_i)
 \le \sup_{0\le s\le1}\big(E_s(t_i-1)-e\big)\longrightarrow0 .
\]
The same holds for the unnormalized energies since the volume is
fixed. Translating $[t_i-1,t_i]$ to $[0,1]$, we can therefore apply
Li--Wang--Zheng~\cite[Theorem~2.22]{LWZscale} with $T=T_0=1$ to
bound all curvature derivatives at $t_i$.

By smooth Cheeger--Gromov compactness we obtain a smoothly
convergent subsequence after pullback. In the convergence charts
we also obtain bounds for all derivatives of the complex structures
by differentiating $\nabla J=0$. Passing to a further subsequence,
we obtain a smooth K\"ahler limit. It is adjacent by construction
and minimizing by uniform convergence of the energies. In particular,
by taking a constant path we obtain (i) from (ii).

\paragraph{Step 3.}
We compare two limits at equal times, following
Chen--Sun--Wang~\cite[Section~4, concluding Remark~(1)]{CSW}.
For orbifold limits in the controlled cone, see
Li--Wang--Zheng~\cite[Theorem~4.3]{LWZcone}. Here we use smooth
convergence only at the times of comparison.

Suppose $g_{s_i}(t_i)$ and $g_{r_i}(t_i)$ converge smoothly after
possibly different pullbacks, where $t_i\to\infty$ and
$s_i,r_i\in[0,1]$. We take affine initial potentials along the
segment relative to a common reference form and evolve them by
\eqref{flow-pot}. Writing $\varphi_i=\varphi_{s_i}(t_i)$ and
$\psi_i=\varphi_{r_i}(t_i)$, we have by Calabi--Chen~\cite{CalChen}
\[
 d_2(\varphi_i,\psi_i)
 \le d_2(\varphi_{s_i}(0),\varphi_{r_i}(0))\le C .
\]
For $w_i=\psi_i-\varphi_i$, the endpoint estimate \eqref{endpoint}
therefore bounds both $\|w_i\|_{2,\nu_{\varphi_i}}$ and
$\|w_i\|_{2,\nu_{\psi_i}}$. Since
\[
 \Delta_{\varphi_i}w_i=\tr_{\varphi_i}\omega_{\psi_i}-2\ge-2,
 \qquad
 \Delta_{\psi_i}(-w_i)=\tr_{\psi_i}\omega_{\varphi_i}-2\ge-2,
\]
we can apply the local subsolution estimate of
Gilbarg--Trudinger~\cite[Chapter~8]{GT} to $w_i$ in the first
geometry and to $-w_i$ in the second. In each case we use a finite
cover by convergence charts, so the constants are uniform.
Consequently $\|w_i\|_\infty\le C$.

Denote the limiting forms by $\omega_1,\omega_2$. By
Chen--Sun~\cite[Lemma~8.3]{CS} there is a biholomorphism $F$
between the limits with $F^*[\omega_2]=[\omega_1]$.
By Steps~1 and~2 both limits are extremal. Applying the uniqueness
theorem of Berman--Berndtsson~\cite{BB} to $\omega_1$ and
$F^*\omega_2$, we can compose $F$ with a holomorphic automorphism
to obtain a K\"ahler isomorphism.

\paragraph{Step 4.}
We prove that (ii) implies (iii). We take the flow in (ii) at
$s=0$ and an arbitrary initial form at $s=1$. Fix
$K>\sup_i B(g_0(t_i))$. If $B(g_1(t_i))\ge K$ for infinitely many
$i$, then by continuity we can choose intermediate parameters
$s_i$ along this subsequence with $B(g_{s_i}(t_i))=K$. By Step~2
we can pass to smooth limits at $s_i$ and at zero along a common
subsequence. By Step~3 they are isomorphic. This is impossible,
since $B$ is continuous under smooth convergence and its limiting
values are respectively $K$ and strictly less than $K$.

Applying Step~2 at $s=1$, we obtain a smooth minimizing limit
$(\omega_*,J_*)$. After the correction in Step~1, the restarted
flows have fixed form $\omega_*$ and energy
$E_1(t_i+t)\ge e=E(\omega_*)$ for every $t\ge0$.
By Lemma~\ref{trap14} we may fix one sufficiently large $i$ for
which the restarted flow converges at the asserted rate.
By uniqueness in the differential equation for $\Phi_t$ in
\eqref{symp}, its complex structure at time $t$ is
\[
 (\Phi_{t_i}^{-1}\circ F_i)^*\widehat J(t_i+t).
\]
Since the diffeomorphism in this formula is independent of $t$,
we obtain (iii) with the same rate. Conversely, under (iii) the
pulled-back metrics converge smoothly, so (ii) follows from
invariance of $B$.

\paragraph{Step 5.}
It remains to identify every minimizing adjacent structure with
the limit of a fixed reference flow. Given such a structure, we
obtain from Step~1 a sequence of initial forms in $\Omega$ whose
flow limits tend to it after pullback. For each fixed index $j$,
we compare the $j$-th flow with the reference flow at equal times
tending to infinity. By Step~3 the two limits are K\"ahler
isomorphic. Here the bound on the initial distance may depend on
$j$, since we first let time tend to infinity.

We now let $j\to\infty$. By Chen--Sun~\cite[Lemma~8.1]{CS},
a subsequence of the isometries converges smoothly to an isometry.
Passing to the limit in the pullback identities, we see that this
isometry preserves both the forms and the complex structures.
Finally, if (ii) fails, no flow has a sequence of times tending to
infinity along which $B$ stays bounded. Thus $B(g(t))\to\infty$
along every flow in the class.
\end{proof}

For a cscK limit we can check the minimizing condition directly,
without computing the infimum in the original class.

\begin{corollary}\label{adjcsc}
If there is a smooth adjacent cscK structure, every flow in
$\Omega$ converges to it in \eqref{symp} up to K\"ahler isomorphism.
\end{corollary}

\begin{proof}
The adjacent cscK structure has energy zero. Since its energy is
the limit of energies in $\Omega$ and $E\ge0$, it is minimizing.
We conclude by Theorem~\ref{thmA}.
\end{proof}

For example, let $E$ be a nonsplit extension of $\mathcal O_C$ by
itself over a curve $C$ of genus at least two. Since $E$ is not
polystable, the ruled surface $\mathbb P(E)$ admits no cscK metric
by Apostolov--Calderbank--Gauduchon--T{\o}nnesen-Friedman~\cite{ACGT}.
To construct an adjacent cscK structure, we multiply the extension
class by $s$. For $s\ne0$ we obtain bundles isomorphic to $E$,
whereas at zero we obtain the trivial bundle. In a fixed smooth
splitting we use the product Hermitian metric and add the real
curvature form of $\mathcal O(1)$ to the pullback of a constant
curvature form on $C$. At $s=0$ we obtain a product cscK form
on $C\times\mathbb{CP}^1$. By smooth dependence the forms remain
positive for small $s$. For $s\ne0$ the bundle isomorphisms preserve
the tautological class and the projection, so the forms represent
one fixed class on $\mathbb P(E)$. By Corollary~\ref{adjcsc}
every flow in this class converges to the product up to
K\"ahler isomorphism in \eqref{symp}.

\subsection{Polarized limits and test configurations}\label{polarconv}

In this subsection we assume that the class is polarized and that
the flow has a smooth limit in the coordinates of \eqref{symp}.
We first identify the limiting holomorphic line bundle by keeping
its unitary connection fixed. We then use the projective arguments
of Chen--Sun--Wang~\cite[Section~2]{CSW} and
Li--Wang--Zheng~\cite[Section~4]{LWZpol} to obtain a test
configuration with the prescribed central fiber.

\begin{theorem}\label{thmB}
Let $(M,L)$ be a polarized compact K\"ahler surface and suppose
that $\Omega=2\pi c_1(L)$ satisfies the equivalent conditions of
Theorem~\ref{thmA}. For each flow in $\Omega$, let $Z=(M,J_\infty)$
be its limit in \eqref{symp} and let $L_\infty$ denote the induced
polarization. For some integer $r\ge1$ there is an ample test
configuration of exponent $r$ for $(M,L)$ with polarized central
fiber $(Z,L_\infty^r)$. With the convention that semistability
requires nonnegativity, the Donaldson--Futaki invariant is negative
if $e>0$ and zero if $e=0$. If $\Omega$ contains no extremal metric,
the test configuration is nonproduct.
\end{theorem}

\begin{proof}
We first construct projective embeddings that converge to a complete
embedding of the limit. We then obtain two successive degenerations
and combine them into a single test configuration. In the last step
we compute the sign of its Donaldson--Futaki invariant.

\paragraph{Step 1.}
By the $\partial\bar\partial$-lemma, we can choose a Hermitian metric
$h_0$ on $L$ with Chern curvature $-\sqrt{-1}\omega_{\rm in}$.
We use \eqref{zero-flow} with $\omega_0=\omega_{\rm in}$ and identify
$(L,h_t)$, where $h_t=e^{-\varphi(t)}h_0$, with $(L,h_0)$ by
multiplication by $e^{-\varphi(t)/2}$. In this identification the
Chern connection is
\[
 \nabla_t=\nabla_0+\tfrac12(\bar\partial-\partial)\varphi(t).
\]
Let $U_t$ be the lift of $\Phi_t$ generated by the
$\nabla_t$-horizontal lift of $-Y_t$. Since
$\partial_t\varphi=f=R-\underline R$ and
$\iota_{Y_t}\omega(t)=\tfrac{\sqrt{-1}}2(\bar\partial-\partial)f$,
we obtain by Cartan's formula
\[
 \frac d{dt}U_t^*\nabla_t
 =U_t^*\big(\tfrac12(\bar\partial-\partial)f
              +\sqrt{-1}\iota_{Y_t}\omega(t)\big)=0 .
\]
Thus $U_t^*\nabla_t=\nabla_0$. At every finite time we recover
the original polarized surface by taking the $(0,1)$ part of
$\nabla_0$ with respect to $\widehat J(t)$. In the limit we define
$L_\infty$ by the same construction with $J_\infty$. This defines
a holomorphic structure because the curvature
$-\sqrt{-1}\omega_{\rm in}$ has type $(1,1)$ for $J_\infty$.
In particular, we have identified the line bundle itself, including
its $\operatorname{Pic}^0$ data.

\paragraph{Step 2.}
We choose $r$ large enough that $L^r$ and $L_\infty^r$ are very
ample and have no higher cohomology. Since the compatible complex
structures are homotopic, we obtain the same Hilbert polynomial by
Riemann--Roch. In particular the spaces of sections have the same
dimension $N$. On the fixed smooth bundle we use the inner product
defined by $h_0^r$ and $\omega_{\rm in}^2/V$.

We claim that for all sufficiently large $t$ we can choose
orthonormal bases $s(t)$ of holomorphic sections such that
$s(t)\to s_\infty$ and $\dot s(t)\to0$ smoothly, where $s_\infty$
is a prescribed orthonormal basis on $Z$. Indeed, by smooth
convergence and extremality of the limit, $\partial_t\widehat J\to0$
smoothly by the metric evolution in Lemma~\ref{trap14}.
For the Dolbeault Laplacian $D_t$ on sections we take a small circle
around zero containing no other eigenvalue of $D_\infty$. On this
circle the resolvents converge by elliptic estimates and the Neumann
series, and
\[
 \partial_t(z-D_t)^{-1}=(z-D_t)^{-1}\dot D_t(z-D_t)^{-1}
 \longrightarrow0
\]
in operator norm from $H^j$ to $H^{j+2}$ for each $j\ge0$.
Integrating around the circle, we obtain convergence of the spectral
projections and decay of their derivatives. For large $t$ these
projections have rank $N$, so their ranges are exactly the kernels.
We project $s_\infty$ and multiply by the inverse square root of
the Gram matrix to obtain the required bases.

\paragraph{Step 3.}
We use hats for pullbacks by $\Phi_t$ and the same notation for the
induced connections and lifts on tensor powers. For a fixed basis
$s^0$ of $H^0(M,L^r)$ we write, in column notation,
\[
 s(t)=G(t)U_t^*(e^{-r\varphi(t)/2}s^0).
\]
We choose $s^0$ so that $G(t_0)=I$ at some large $t_0$.
Differentiating along the horizontal lift and using Step~1, we find
\[
 (\dot G G^{-1})s(t)=\dot s(t)+\nabla_{0,\widehat Y_t}s(t)
                              +\tfrac r2\widehat f_t s(t).
\]
Taking inner products with the basis sections and passing to the
limit, we obtain $\dot G G^{-1}\to A$, where
\[
 As_\infty=\nabla_{0,Y_\infty}s_\infty+\tfrac r2 f_\infty s_\infty,
 \qquad f_\infty=R_\infty-\underline R .
\]
Since the sections are holomorphic, multiplication of this equation
by $\sqrt{-1}$ replaces covariant differentiation along $Y_\infty$
by differentiation along $J_\infty Y_\infty$. The latter vector
field is Killing and the potential term is purely imaginary.
Integration by parts therefore shows that $A$ is Hermitian.
On projectivizing, we see that $A$ induces the field $Y_\infty$.

Let $x$ and $p$ be the Hilbert points of the embeddings defined by
$s^0$ and $s_\infty$. We have $G(t)x\to p$. Indeed, in sufficiently
large degree the homogeneous equations are the kernels of the Gram
matrices of the corresponding monomials. By smooth convergence of
the bases these matrices converge, and by the common Hilbert
polynomial their ranks are constant in that degree. Thus their
kernels converge in the Grassmannian.

\paragraph{Step 4.}
We work in a fixed equivariant projective embedding of the Hilbert
scheme. By continuous dependence for the matrix differential
equation on intervals of length one,
\[
 G(t_0+j+1)G(t_0+j)^{-1}\longrightarrow\exp A .
\]
Thus the sequence satisfies the hypothesis of
Chen--Sun--Wang~\cite[Section~2]{CSW} with identity unitary gauges.
Let $H$ be the centralizer of $A$ in $\GL(N,\mathbb C)$. By
Chen--Sun--Wang~\cite[Proposition~2.10]{CSW}, we can choose
$C\in\GL(N,\mathbb C)$ such that
\[
 y=\lim_{s\to\infty}\exp(sA)Cx,\qquad p\in\overline{H\cdot y}.
\]
Since $A$ induces the extremal field on $Z$, the compact torus
$T=\overline{\{\exp(\sqrt{-1}sA):s\in\mathbb R\}}$ fixes $p$.
It is central in $H$. We choose a rational direction
$\sqrt{-1}B\in\operatorname{Lie}T$ sufficiently close to
$\sqrt{-1}A$ to preserve the ordering of the finitely many weights
in the Hilbert embedding. Equal weights on $\sqrt{-1}A$ agree on
$T$ by density. Thus the same highest weight components survive
in the projective limit. Clearing denominators, we obtain a
one-parameter subgroup $\lambda(z)=z^{-bB}$, $b>0$, central in $H$,
which fixes $p$ and takes $Cx$ to $y$ as $z\to0$.

\paragraph{Step 5.}
We next pass from $y$ to $p$. For this we need reductivity only
of the stabilizer $H_p$ in $H$. Modulo scalars, $H_p$ is the
centralizer of the extremal field in the polarized automorphism
group of $(Z,L_\infty^r)$. Indeed, every polarized automorphism
acts projectively in the complete embedding. If a lift $g$ commutes
with the field projectively on $Z$, then $gAg^{-1}-A$ acts trivially
there. Hence $Z$ lies in the union of its projectivized eigenspaces.
By irreducibility it lies in one of them, and since it spans the
ambient projective space the difference is scalar. It is zero by
its trace. The converse follows by restriction.
By Li--Wang--Zheng~\cite[Lemma~4.4]{LWZpol} the polarized centralizer
is reductive. Here scaling the metric by $r$ only rescales the
extremal field. Since the kernel consists of scalars, $H_p$ is
reductive as well.

We recall the slice argument of Donaldson~\cite[Section~5.2]{DonSlice}
and Li--Wang--Zheng~\cite[Proposition~4.6]{LWZpol}. In the ambient
representation we choose an $H_p$-invariant complement to the line
representing $p$. In the resulting affine chart with origin $p$,
we take an $H_p$-invariant linear complement $S$ to $T_p(H\cdot p)$.
The action map $H\times S\to\mathbb P$ is a submersion at $(1,p)$,
where $\mathbb P$ denotes the ambient projective space. Since
$p\in\overline{H\cdot y}$, we can therefore find points of
$S\cap H\cdot y$ tending to $p$.

Near $p$ this intersection is transverse and has dimension
$\dim H_p-\dim H_y$, where $H_y$ is the stabilizer of $y$.
For any such point its stabilizer in $H_p^\circ$ has dimension
at most $\dim H_y$, since its stabilizer in $H$ is conjugate to
$H_y$. Thus its $H_p^\circ$-orbit has the full dimension of the
intersection and is open in an irreducible component. There are
only finitely many such components. Consequently, for some $g\in H$
the closure of $H_p^\circ\cdot gy$ in $S$ contains $p$. By the
affine Hilbert--Mumford criterion, there is a one-parameter subgroup
$\mu$ of $H_p^\circ$ such that $\mu(z)gy\to p$ as $z\to0$.

\paragraph{Step 6.}
Since $\lambda$ commutes with $g$ and $\mu$, we have
\[
 \lim_{z\to0}\lambda(z)gCx=gy,\qquad
 \lim_{z\to0}\mu(z)gy=p .
\]
By Li--Wang--Zheng~\cite[Lemma~4.5]{LWZpol}, we therefore have
\[
 \lim_{z\to0}\lambda(z)^m\mu(z)gCx=p
\]
for every sufficiently large integer $m$.
We extend the orbit map over zero in the Hilbert scheme and pull
back the universal family with its relatively ample bundle
$\mathcal O(1)$. By flatness under base change and equivariance,
we obtain a test configuration with general fiber $(M,L^r)$ and
central fiber $(Z,L_\infty^r)$.

For a central action $\eta$, we use the convention of
Li--Wang--Zheng~\cite[Section~4.2, equation~(4.9)]{LWZpol} and write
\[
 \theta_\eta=-\frac1r\left.\frac d{ds}\right|_0
       \log\frac{\eta(e^{-s})^*h_0^r}{h_0^r},\qquad
 \DF_Z(\eta)=-\frac{r^2}{4(2\pi)^2}
       \int_Z\theta_\eta f_\infty\,\frac{\omega_{\rm in}^2}{2}.
\]
For the forward motion $\exp(sA)$, the potential is $f_\infty$
up to a constant, since
$\mathcal L_{Y_\infty}\omega_{\rm in}
=\sqrt{-1}\partial\bar\partial f_\infty$.
The constant does not affect the integral, and by Theorem~\ref{thmA}
we have
\[
 \int_Z f_\infty^2\,\frac{\omega_{\rm in}^2}{2}=\frac{Ve}{2}.
\]
If $e>0$, we choose $B$ in Step~4 close enough to $A$ to preserve
the strict positivity of this pairing. Since
$\lambda(e^{-s})=\exp(bsB)$ with $b>0$, we have $\DF_Z(\lambda)<0$.
By additivity on commuting generators,
\[
 \DF_Z(\lambda^m\mu)=m\DF_Z(\lambda)+\DF_Z(\mu)<0
\]
for all sufficiently large $m$. If $e=0$, then $f_\infty=0$ and
the invariant vanishes. Finally, for a product configuration we
could pull the limiting extremal metric back to the original
surface in the class $\Omega$. Thus the configuration is nonproduct
whenever $\Omega$ contains no extremal metric.
\end{proof}

If the equivalent conditions of Theorem~\ref{thmA} fail, the sum
of the maximum curvature norm and the diameter tends to infinity
along every flow in the class. In this case it remains open how
to construct the singular limit envisaged by Donaldson~\cite{DonConj}.

\pdfbookmark[1]{References}{references}

\vskip10pt

\newcommand{\authorcontact}[3]{%
  \par\noindent #1, #2\par\nobreak
  \noindent Email: \href{mailto:#3}{#3}\par\medskip}

\authorcontact{Xiuxiong Chen}
  {C.~N. Yang Institute for Mathematics and Fundamental Physics,
   No.~1899 Shilian South Road, Hefei, Anhui, 230088, China.}
  {xiuxiongchen@cnyanginstitute.org.cn}

\authorcontact{Haozhao Li}
  {Institute of Geometry and Physics, and School of Mathematical Sciences,
   University of Science and Technology of China, No.~96 Jinzhai Road,
   Hefei, Anhui Province, 230026, China.}
  {hzli@ustc.edu.cn}

\authorcontact{Bing Wang}
  {Institute of Geometry and Physics, and School of Mathematical Sciences,
   University of Science and Technology of China, Hefei 230026, China,
   and Hefei National Laboratory, Hefei 230088, China.}
  {topspin@ustc.edu.cn}

\authorcontact{Kai Zheng}
  {University of Chinese Academy of Sciences, Beijing, 100190, China.}
  {KaiZheng@amss.ac.cn}

\end{document}